\documentclass[reqno]{amsart}
\usepackage{amsmath}
\usepackage{amsfonts}
\usepackage{amssymb}
\usepackage{bm}
\usepackage{pdfsync}
\usepackage{color,graphicx,tikz-cd}
\usepackage{a4wide}
\usepackage{amscd,amsthm,latexsym}
\usepackage{hyperref}
\PassOptionsToPackage{no-math}{fontspec}
\usepackage{kotex}
\usepackage{relsize}
\usepackage{subcaption}
\usepackage{tikz}

\usepackage[misc]{ifsym}
\ifXeTeX
\renewcommand{\Letter}{\raisebox{-.1ex}{\tikz[x=1ex,y=1ex,line width=.06ex]{\draw (0,0) rectangle (1.25,.8);\draw (0,.8)--(.625,.32)--(1.25,.8);}}}
\fi
\numberwithin{equation}{section}
\usetikzlibrary{snakes}
\usepackage{cite}
\usetikzlibrary{decorations.pathreplacing,calligraphy}

\usepackage{cleveref}
\crefname{claim}{Claim}{Claims}
\crefname{lem}{Lemma}{Lemmas}
\crefname{thm}{Theorem}{Theorems}
\crefname{prop}{Proposition}{Propositions}
\crefname{question}{Question}{Questions}
\crefname{defn}{Definition}{Definitions}
\crefname{conj}{Conjecture}{Conjectures}
\crefname{figure}{Figure}{Figures}
\crefname{cor}{Corollary}{Corollaries} 
\crefformat{equation}{(#2#1#3)}
\Crefformat{equation}{Equation #2(#1)#3}

\allowdisplaybreaks %

\title[Palindromic linked $q$-hit numbers]{Palindromic linked $q$-hit numbers}
\author{Seung Jin Lee}
\address{
Department of Mathematical Sciences, Research Institute of Mathematics, 
Seoul National University, Seoul 151-747,
South Korea}
\email{lsjin@snu.ac.kr}

\author{Jeong Hyun Sung}
\address{
Department of Mathematical Sciences, Research Institute of Mathematics, 
Seoul National University, Seoul 151-747,
South Korea}
\email{invincible271@snu.ac.kr (\Letter)}



\date{December 16, 2026}

\newtheorem{theorem}{Theorem}[section]
\newtheorem{corollary}[theorem]{Corollary}
\newtheorem{conjecture}[theorem]{Conjecture}
\newtheorem{lemma}[theorem]{Lemma}
\newtheorem{proposition}[theorem]{Proposition}
\theoremstyle{definition}

\newtheorem{remark}[theorem]{Remark}

\theoremstyle{definition}
\newtheorem{definition}[theorem]{Definition}
\theoremstyle{remark}
\newtheorem{example}[theorem]{Example}

\newcommand{\LHit}{\overline{H}}

\newcommand{\succc}{\succcurlyeq_c}     

\newcommand{\qbin}[3]{\genfrac{[}{]}{0pt}{}{#1}{#2}_{#3}}

\newcommand\fc{\operatorname{fc}}
\newcommand\ext{\operatorname{ext}}
\newcommand\LRP{\operatorname{LRP}}
\newcommand\LRRP{\operatorname{LRRP}}

\newcommand{\panelXY}[4]{%
\begin{tikzpicture}[scale=0.40,baseline=(current bounding box.center)]
  \draw[gray!30,very thin] (0.5,0.5) grid (7.5,7.5);
  \draw[gray!55,dashed] (0.5,0.5) -- (7.5,7.5);
  \draw[very thick] (#1,4) -- (4,4) -- (4,#2);
  \fill (#1,4) circle (3.6pt);  \fill (4,#2) circle (3.6pt);
  \ifnum#4=0
    \draw[very thick,densely dashed] (#3,3) -- (3,3) -- (3,8.2);
    \fill (#3,3) circle (3.6pt);
  \else
    \draw[very thick,densely dashed] (#3,3) -- (3,3) -- (3,#4);
    \fill (#3,3) circle (3.6pt);  \fill (3,#4) circle (3.6pt);
  \fi
\end{tikzpicture}}

\definecolor{pink1}{RGB}{219, 48, 122}

\definecolor{dredcolor}{rgb}{0.9,0.3,0.4}

\definecolor{etonblue}{rgb}{0.59, 0.78, 0.64}
\definecolor{canaryyellow}{rgb}{1.0, 0.94, 0.0}
\definecolor{frenchblue}{rgb}{0.0, 0.45, 0.73}
\definecolor{oxfordblue}{rgb}{0.0, 0.13, 0.28}
\definecolor{cerulean}{rgb}{0.0, 0.48, 0.65}
\definecolor{asparagus}{rgb}{0.53, 0.66, 0.42}

\begin{document}
\begin{abstract}
Classical $q$-rook and $q$-hit numbers, introduced by Garsia and
Remmel in 1986, enumerate rook placements and permutations on
Ferrers boards with $q$-weights.
Kim, Lee, and Yoo introduced linked $q$-rook numbers to describe
the Hall--Littlewood expansion of chromatic quasisymmetric functions.
In this paper, we develop a linked analogue of $q$-hit numbers.
To connect this theory with elementary coefficients of chromatic
quasisymmetric functions, we define palindromic linked $q$-hit
numbers as alternating linear combinations of linked $q$-rook numbers.
Assuming that $\lambda$ is contained in the defining square,
we prove that these alternating sums have nonnegative coefficients
in two cases: ordered types with linked rooks of lengths $1$ and $2$
on boards of bounce number at most three, and a single linked rook
of arbitrary length without a bounce-number restriction.
We also prove their palindromicity.
Under suitable square-containment conditions, we express
elementary coefficients of chromatic quasisymmetric functions
as explicit co-palindromic sums of these polynomials, both for
boards of bounce number at most three and for hook-shaped
elementary indices.
\end{abstract}
\maketitle
\tableofcontents

\newpage
\section{Introduction}

The expansion of chromatic symmetric functions in the elementary
basis connects graph colorings with positivity questions in
algebraic combinatorics.  Shareshian and Wachs~\cite{SW} introduced
the chromatic quasisymmetric function $X_G(\mathbf x;q)$ as a
refinement of Stanley's chromatic symmetric function~\cite{S1}.
For graphs arising from natural unit interval orders, they
conjectured that its elementary coefficients are nonnegative
and unimodal polynomials in $q$.
At $q=1$, the positivity assertion is the unit interval case of
the Stanley--Stembridge conjecture~\cite{SS}.  This conjecture
was proved by Hikita~\cite{Hikita:2024aa}, with another proof by
Griffin, Mellit, Romero, Weigl, and Wen~\cite{Griffin2025}.

These questions also have a geometric interpretation.  For a
natural unit interval graph $G$ on $[n]$, let $\mathcal H_G$ be the
corresponding regular semisimple Hessenberg variety, a smooth
projective subvariety of the complete flag variety defined by
incidence conditions involving a regular semisimple operator.
Brosnan and Chow~\cite{BrosnanChow2018} and, independently,
Guay-Paquet~\cite{GuayPaquet2016Hopf} proved that
\[
 \sum_{i\geq0}q^i\operatorname{ch}
 H^{2i}(\mathcal H_G;\mathbb C)
 =\omega X_G(\mathbf x;q).
\]
Here $\operatorname{ch}$ is the Frobenius characteristic for
Tymoczko's dot action of $\mathfrak S_n$, and $\omega(e_\nu)=h_\nu$.
Since $h_\nu$ is the Frobenius characteristic of the permutation
module induced from the trivial representation of the Young
subgroup $\mathfrak S_{\nu_1}\times\cdots\times\mathfrak S_{\nu_\ell}$,
an $e$-positive expansion expresses this graded cohomology as a
sum of such permutation modules.
Poincar\'e duality and equivariant hard Lefschetz give
palindromicity and Schur-unimodality, respectively
\cite[Section~10]{SW}.  Elementary unimodality asks for the
stronger assertion that the multiplicities of these permutation
modules increase weakly toward the middle degree.

For arbitrary natural unit interval graphs $G$, Hwang~\cite{Hwang2024PSymmetric}
proved coefficientwise nonnegativity of the hook-shaped elementary
coefficients $[e_{n-k,1^k}]X_G(\mathbf x;q)$ by giving a positive
formula in terms of heaps.
Blasiak, Eriksson, Pylyavskyy, and Siegl~\cite[Corollary~3.33]{BlasiakEtAl2025Posets}
gave another positive formula for these coefficients in terms
of key $P$-tableaux.
For bounce number three, Wang~\cite{Wang2026InverseKostka} uses
the inverse Kostka matrix to give an elementary expansion and
proves coefficientwise nonnegativity when the last two elementary
indices differ by at most one, together with further positivity
results for graphs containing a clique of size $n-3$.
A September 2026 preprint of OpenAI~\cite{OpenAI2026ElementaryPositivity}
announces a general proof of elementary positivity over
$\mathbb N[q]$ for natural unit interval graphs, with an explicit
permutation formula for the elementary coefficients.
The assertion addressed there is $e$-positivity; $e$-unimodality
is a separate part of the Shareshian--Wachs conjecture.

Alongside general positivity results and expansions, formulas
in terms of other combinatorial polynomials can reveal further
structure in individual elementary coefficients.
Our purpose is to express these coefficients through linked
$q$-hit numbers with their own combinatorial interpretations,
palindromicity, and explicit centers, and to relate their
calculation to independent-set deletion.
The resulting formulas connect elementary coefficients with
classical rook theory and make the common center of their
summands explicit.

Stanley and Stembridge~\cite[Theorem~4.3]{SS} expressed the
elementary coefficients in the abelian case at $q=1$ using hit
numbers, and Abreu
and Nigro~\cite{AN} obtained a $q$-analogue using $q$-hit numbers.
These formulas relate elementary coefficients to weighted
permutations on Ferrers boards.  Kim, Lee, and
Yoo~\cite{Kim:2025aa} introduced linked rook placements and used
them to describe the Hall--Littlewood coefficients of chromatic
quasisymmetric functions.  Their linked $q$-rook numbers refine
ordinary $q$-rook numbers, and they asked for a corresponding
refinement of $q$-hit polynomials~\cite[Section~5.2]{Kim:2025aa}.
The numbers introduced here extend the hit-number description
of elementary coefficients beyond the abelian case in the
families specified below.

Let $\lambda\subseteq\delta_n=(n-1,n-2,\ldots,1)$, let
$G_\lambda$ be its associated unit interval graph, and write
$X_\lambda=X_{G_\lambda}$ and $b(\lambda)$ for its bounce number.
We define the \emph{palindromic linked $q$-hit numbers}
$\overline H^m_{\beta,n}(\lambda;q)$ as finite signed transforms
of linked $q$-rook numbers.  The parameter $m$ is the size of the
square used for the hit placements.  We consider ordered types
$\beta=[a,b]$ when $b(\lambda)\leq3$, and
$\beta=[0^{j-1},1]$ for arbitrary $j\geq1$ without a bounce-number
restriction.  Here $[a,b]$ records $a$ linked rooks of length $1$
and $b$ of length $2$, while $[0^{j-1},1]$ records one linked rook
of length $j$.  The empty ordered type is also defined without a
bounce-number restriction.

Linked rooks arise naturally when independent sets are selected
for deletion.  For $j\geq1$, an independent set and a linked rook
correspond by
\[
 \{a_0<a_1<\cdots<a_j\}\subseteq V(G_\lambda)
 \quad\longleftrightarrow\quad
 \{(a_0,a_1),\ldots,(a_{j-1},a_j)\}\subseteq\lambda.
\]
Thus choosing the vertices of a linked rook selects an independent
set of the graph.  The canonical decomposition of a rook
placement records independent sets on disjoint vertex sets.
Deleting a selected linked rook removes all of its vertices,
and therefore removes an entire independent set.
This correspondence relates the combinatorial definition of
the hit numbers to the deletion relations used later.

Our first main result identifies the algebraic transform with
a cell statistic on ordered linked rectangular rook placements
(Theorem~\ref{thm:bounce3}).  Such a placement consists of a
permutation on the $m\times m$ square together with an ordered
decomposition of its rooks in $\lambda$ into linked rooks of
type $\beta$.  If $\lambda\subseteq m\times m$, then
\[
 \overline H^m_{\beta,n}(\lambda;q)
 =\sum_{(\sigma,\mathcal K)\in\operatorname{OLRRP}_m(\lambda,\beta)}
       q^{\operatorname{stat}(\sigma,\mathcal K)}
 \in\mathbb N[q]
\]
in the stated families.  Thus at $q=1$ these numbers count the
corresponding ordered placements.
For each prime power $Q$, Gagnon's characteristic map identifies
$(Q-1)^nX_\lambda(\mathbf x;Q)$ with an induced permutation
character of $\mathrm{GL}_n(\mathbb F_Q)$
\cite[Theorem~3.1]{Gagnon2024}.
Under this map, the elementary basis corresponds to restrictions
to unipotent elements of parabolically induced products of
Steinberg characters \cite[Proposition~6.6]{Gagnon2024}.
Comparison with the KLY expansion identifies
$u_{\alpha,n}(\lambda;Q)$ with normalized counts of nilpotent
matrices of a specified Jordan type supported on $\lambda$.
In Appendix~\ref{sec:extraction_proof}, counting these matrices
with selected vectors proves the extraction identity.
After normalization, the exponent of $Q$ is
$\operatorname{stat}_{\mathrm{sub}}$, which counts the remaining
free field parameters.  This connects the cell statistic with
the $\mathrm{GL}_n$ interpretation of the elementary expansion.
In the abelian case, the resulting numbers reduce to the
classical $q$-hit numbers of Garsia and
Remmel~\cite{Garsia_1986}.  For $k\geq0$, write
$[k]_q=\sum_{i=0}^{k-1}q^i$ and
$[k]_q!=\prod_{i=1}^k[i]_q$, with $[0]_q=0$ and $[0]_q!=1$.
Then
\[
 \overline H^m_{[k],n}(\lambda;q)=[k]_q!\,h_k^m(\lambda,q)
 \qquad\bigl(b(\lambda)\leq2,\ \lambda\subseteq m\times m\bigr)
\]
(Proposition~\ref{prop:classical_hit}).

We next prove palindromicity for every containing square
(Theorem~\ref{thm:palindromicity}):
\[
 \overline H^m_{\beta,n}(\lambda;q)
 =q^{D_{m,\beta}(\lambda)}
       \overline H^m_{\beta,n}(\lambda;q^{-1}),
\]
where $|\beta|$ denotes the total number of rooks and
\[
 D_{m,\beta}(\lambda)
 =|\lambda|+\binom m2-m|\beta|
 +\begin{cases}
   \displaystyle\binom{a+b}{2}+b(a+n-1),&\beta=[a,b],\\[1mm]
   (j-1)(n-1),&\beta=[0^{j-1},1]
  \end{cases}.
\]
The center is therefore $D_{m,\beta}(\lambda)/2$.
The proof combines transpose invariance with a bijection whose
paired cell statistics sum to $D_{m,\beta}(\lambda)$.
Thus the numbers of ordered placements with statistic values
$i$ and $D_{m,\beta}(\lambda)-i$ are equal.
The transform produces palindromic polynomials from linked
$q$-rook polynomials that need not be palindromic, giving
combinatorial polynomials with the symmetry needed for the
elementary coefficients.
We conjecture unimodality in the same families
(Conjecture~\ref{conj:LHit_unimodality}): the number of placements
with a given statistic value should increase weakly toward the
center and decrease weakly thereafter.
For a polynomial in $\mathbb N[q]$, palindromicity and
unimodality are exactly the numerical conditions for it to be
the graded dimension of a finite-dimensional vector space
admitting a Lefschetz operator, equivalently a compatible
$\mathfrak{sl}_2$-action~\cite{Stanley1989Lefschetz}.
Our theorem and conjecture thus suggest seeking such an action
on the vector space spanned by ordered placements, with each
basis element graded by $\operatorname{stat}$.
A natural construction would prove the unimodality conjecture
and explain these hit polynomials through Lefschetz theory,
in parallel with the hard Lefschetz structure on Hessenberg
cohomology described above.
These polynomials also satisfy the inverse modular law
(Corollary~\ref{cor:LHit_modular}) and relations under
independent-set deletion.

Theorem~\ref{thm:e-expansion} gives two applications to elementary
coefficients of $X_\lambda$.
For $n\geq3$, $1\leq k\leq n-2$, and
$\lambda\subseteq(n-2)\times(n-2)$, it expresses
$[e_{n-k,1^k}]X_\lambda$ as a sum of two terms involving
$\overline H^{n-2}_{[0^{k-1},1],n}(\lambda;q)$ and
$\overline H^{n-2}_{[0^k,1],n}(\lambda;q)$.
This formula has no bounce-number restriction and gives
$[e_{n-k,1^k}]X_\lambda\in\mathbb N[q]$.
For $b(\lambda)\leq3$, $n-r-s\geq r\geq s\geq0$, and
$\lambda\subseteq(n-r-1)\times(n-r-1)$, it expresses
$[e_{n-r-s,r,s}]X_\lambda$ as a finite signed sum of
$\overline H^{n-r-1}_{[a,b],n}(\lambda;q)$ with explicit scalar
coefficients.  Both formulas are co-palindromic: their summands
have the common center $\tfrac12(\binom n2-|\lambda|)$ of
$X_\lambda$.  This is half the complex dimension of
$\mathcal H_{G_\lambda}$, so the expansions preserve the
cohomological symmetry term by term.
For the hook formula, the scalar factors are shifted
$q$-integers.  The unimodality conjecture for the one-link hit
numbers would therefore imply unimodality of these hook
coefficients, since products of nonnegative palindromic
unimodal polynomials are unimodal, as are sums with a common
center.  The signed formula for bounce number at most three
still displays the common center, although its signs prevent
the same inference about unimodality.

Hikita's probabilistic construction~\cite{Hikita:2024aa} grows
standard Young tableaux one box at a time, with transition
weights that are rational functions of $q$, and obtains
elementary coefficients from the resulting distributions.
We apply Hwang's independent-set deletion recurrence
\cite{Hwang2023}, expressed by the operators $h_j^\perp$,
to calculate coefficients from those on smaller graphs and
coefficients already computed.  Under the stated containment
assumptions, the known one-part coefficients supply the initial
values for the hook coefficients and the coefficients for
bounce number at most three.
We derive corresponding deletion relations for $\overline H$
from Hall--Littlewood branching and the KLY expansion.
Comparing these relations with Hwang's recurrence proves
the two formulas in Theorem~\ref{thm:e-expansion}.

Section~2 recalls the required background.
Section~\ref{sec:palindromic_hit} develops the linked hit numbers,
their combinatorial interpretation, and palindromicity.
Section~\ref{sec:e_expansion} gives the elementary expansions
and the deletion relations used in their proofs.
Appendix~\ref{sec:extraction_proof} contains the finite-field
enumeration and cell-statistic calculations proving the extraction
identity that connects the algebraic and combinatorial definitions.

\section{Preliminaries}

Throughout, $q$ is an indeterminate, and $\Lambda_q$ is the ring
of symmetric functions over $\mathbb Q(q)$.
For integers $l\geq0$ and $0\leq k\leq l$, the $q$-binomial coefficient is
\[
 \qbin{l}{k}{q}=\frac{[l]_q!}{[k]_q![l-k]_q!}.
\]
We set it equal to $0$ for $k<0$ or $k>l$.


\subsection{Chromatic quasisymmetric functions}
Let $G=(V,E)$ be a simple graph with vertex set $V=[n]$. The chromatic quasisymmetric function of $G$ is defined by \cite{SW}:
\[ X_{G}(x;q)=\sum_{\kappa:V \to \mathbb{N} \text{ proper}} q^{\text{asc}(\kappa)} \prod_{v\in V} x_{\kappa(v)} \]
where $\text{asc}(\kappa) = |\{\{i,j\}\in E : i<j \text{ and } \kappa(i)<\kappa(j)\}|$.

\begin{definition}
	Let $\mathcal{D}_n$ be the set of Dyck paths from $(0,0)$ to $(n,n)$. 
	For a Dyck path $\mathbf{m} \in \mathcal{D}_n$, let $G_\mathbf{m}$ denote the graph whose vertex set is $[n]$,
	and we have edge joining $i$ and $j$ $(i<j)$ if and only if $j \leq \textbf{m}(i)$. Such a graph is called a $\emph{unit interval graph}$.
\end{definition}

Note that there is one-to-one correspondence between $\mathcal{D}_n$ and the set of partitions
$\mathcal{P}_n = \{ \lambda \subseteq \delta_{n}=(n-1, n-2, \ldots, 1) \}$
by $\lambda = (n-\textbf{m}(1),n-\textbf{m}(2), \ldots, n-\textbf{m}(n))'$.
Here $\mathbf m(i)$ denotes the $i$-th column height, and
$\lambda(j)=\lambda_j$ is the length of the $j$-th row counted
from the top.  We pad both $\lambda$ and $\lambda'$ with zeros
to $n$ parts.  Equivalently,
$\lambda(j)=\#\{k\in[n]:\mathbf m(k)\leq n-j\}$.
Throughout, a cell $(i,j)$ has column label $i$ and row label $j$,
with labels increasing to the right and upward, respectively.
Thus row $j$ of $\lambda\subseteq\delta_n$ has length
$\lambda(n+1-j)$.
Denote unit interval graph induced by $\lambda$ by $G_\lambda$
and $X_{G_\lambda}(x;q)$ by $X_{\lambda}(x;q)$.
For these graphs, $X_\lambda(\mathbf x;q)$ is symmetric in
$\mathbf x$ \cite[Theorem~4.5]{SW}.

\begin{figure}[htbp]
    \hspace*{\fill}
    \begin{tikzpicture}[scale=0.6, baseline=(current bounding box.center)]
        \fill[lightgray!40] (0,1) rectangle (1,2); 
        \fill[lightgray!40] (1,2) rectangle (2,4); 
        \fill[lightgray!40] (2,3) rectangle (3,5); 
        \fill[lightgray!40] (3,4) rectangle (4,5); 
      
        \draw[step=1cm,gray,very thin] (0,0) grid (6,6);
        \draw[dashed] (0,0) -- (6,6);
      
        \draw[ultra thick] (0,0) -- (0,2) -- (1,2) -- (1,4) -- (2,4) -- (2,5) -- (5,5) -- (5,6) -- (6,6);
      
        \foreach \x in {1,...,6} \node[anchor=south] at (\x-0.5, 6) {\tiny \x};
        \foreach \y in {1,...,6} \node[anchor=east] at (0, \y-0.5) {\tiny \y};
        
        \node[anchor=north, align=center] at (3, -0.5) {
            \small $\boldsymbol{m}=(2, 4, 5, 5, 5, 6)$ \\[0.5ex]
            \small $\lambda=(5, 2, 1, 1)$
        };
    \end{tikzpicture}%
    \hfill
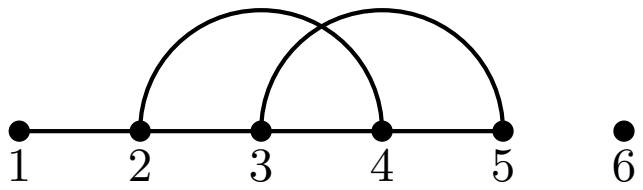
    \begin{tikzpicture}[scale=0.8, baseline=(current bounding box.center)]
        \draw[thick] (1,0) -- (5,0);
        
        \foreach \x in {1,...,6} {
            \fill (\x,0) circle (2.5pt);
            \node[below] at (\x,0) {\small \x};
        }
        
        \draw[thick] (2,0) arc (180:0:1.0);
        \draw[thick] (3,0) arc (180:0:1.0);
        
        \node at (3.5, -1.0) {$G_{\boldsymbol{m}}$};
        
        \node at (3.5, -1.5) {}; 
        \node at (3.5, 4.0) {}; 
    \end{tikzpicture}%
    \hspace*{\fill}
    
\end{figure}

\begin{definition}
	The bounce statistic of a Dyck path $\textbf{m}$, introduced by Haglund, is defined by constructing a bounce path. 
	We start at $(0,0)$ and move north until we hit an east step of $\textbf{m}$, then turn right until we hit the main diagonal $y=x$. 
	We repeat this process—moving north to the path and east to the diagonal—until we reach $(n,n)$. 
	Let $(v_1, v_1), \dots, (v_{k-1}, v_{k-1})$ be the points where this bounce path hits the diagonal strictly between $(0,0)$ and $(n,n)$. 
	The \emph{bounce number} denoted by $b(\textbf{m})$ (or $b(\lambda)$) is defined as $k$.
	We say $\lambda$ (or $\textbf{m}$) is \emph{abelian} if $b(\textbf{m}) \leq 2$.
\end{definition}

\begin{figure}[htbp]
    \centering
    \begin{tikzpicture}[scale=0.6, baseline=(current bounding box.center)]
        \fill[lightgray!40] (0,1) rectangle (1,2); 
        \fill[lightgray!40] (1,2) rectangle (2,4); 
        \fill[lightgray!40] (2,3) rectangle (3,5); 
        \fill[lightgray!40] (3,4) rectangle (4,5); 
      
        \draw[step=1cm,gray,very thin] (0,0) grid (6,6);
        \draw[dashed] (0,0) -- (6,6);
      
        \draw[ultra thick] (0,0) -- (0,2) -- (1,2) -- (1,4) -- (2,4) -- (2,5) -- (5,5) -- (5,6) -- (6,6);

        \draw[red, very thick, densely dotted, ->] (0,0) -- (0,2);
        \draw[red, very thick, densely dotted, ->] (0,2) -- (2,2);
        \draw[red, very thick, densely dotted, ->] (2,2) -- (2,5);
        \draw[red, very thick, densely dotted, ->] (2,5) -- (5,5);
        \draw[red, very thick, densely dotted, ->] (5,5) -- (5,6);
        \draw[red, very thick, densely dotted, ->] (5,6) -- (6,6);

        \fill[red] (0,0) circle (3pt) node[below right, black] {\small $v_0$};
        \fill[red] (2,2) circle (3pt) node[below right, black] {\small $v_1$};
        \fill[red] (5,5) circle (3pt) node[below right, black] {\small $v_2$};
        \fill[red] (6,6) circle (3pt) node[below right, black] {\small $v_3$};
      
        \foreach \x in {1,...,6} \node[anchor=south] at (\x-0.5, 6) {\tiny \x};
        \foreach \y in {1,...,6} \node[anchor=east] at (0, \y-0.5) {\tiny \y};
        
        \node[anchor=north, align=center] at (3, -0.5) {
            \small $b(\textbf{m})=b(\lambda)=3$
        };
    \end{tikzpicture}%
\end{figure}

\begin{conjecture}[Shareshian-Wachs \cite{SW}] \label{conj:SW}
	Let $G$ be a unit interval graph. Then the palindromic polynomial $ X_{G}(x;q)$ is $e$-positive and $e$-unimodal.
\end{conjecture}

Note that when $q=1$, the chromatic quasisymmetric function $X_{G}(x;1)$ reduces to the classical chromatic symmetric function introduced by Stanley \cite{S1}. 
In this case, Conjecture \ref{conj:SW} specializes to the well-known Stanley-Stembridge conjecture \cite{SS}, 
which asserts the $e$-positivity of chromatic symmetric functions for unit interval graphs.
This Stanley-Stembridge conjecture was recently proven through the breakthrough works of Hikita \cite{Hikita:2024aa}(in 2024) and Griffin-Mellit-Romero-Weigl-Wen \cite{Griffin2025}(in 2025).

\subsection{Modular law and palindromicity}

\begin{figure}[ht]
	\centering
	\begin{tikzpicture}[scale=.45]
		\foreach \i in {1,...,7}
		\draw[dotted] (0,\i)--(\i,\i);
		\foreach \i in {0,...,7}
		\draw[dotted] (\i,7)--(\i,\i);
		\draw[dotted] (0,0)--(7,7);
		\draw[very thick] (3,6)--(5,6)
		(1,3)--(1,5)--(2,5);
		\draw[dashed] (2,3.5)--(3.5, 3.5)--(3.5, 6)
		(2,4.5)--(4.5, 4.5)--(4.5, 6);
		\node[] at (4.5, 2.5) {\( \lambda_0 \)};
		\node[] at (-.5,4.5) {\( i \)};
		\node[] at (-.9,3.5) {{\small \( i \)+1}};
	\end{tikzpicture}\quad
  \begin{tikzpicture}[scale=.45]
  \fill[color=cyan!13!white](1,4)--(2,4)--(2,5)--(1,5)--(1,4)--cycle;
  \foreach \i in {1,...,7}
  \draw[dotted] (0,\i)--(\i,\i);
  \foreach \i in {0,...,7}
  \draw[dotted] (\i,7)--(\i,\i);
  \draw[dotted] (0,0)--(7,7);
  \draw[very thick] (3,6)--(5,6)
  (1,3)--(1,4)--(2,4)--(2,5);
  \draw[dashed] (2,3.5)--(3.5, 3.5)--(3.5, 6)
  (2,4.5)--(4.5, 4.5)--(4.5, 6);
  \node[] at (4.5, 2.5) {\( \lambda_1 \)};
  \node[] at (-.5,4.5) {\( i \)};
  \node[] at (-.9,3.5) {{\small \( i \)+1}};
	\end{tikzpicture}\quad
	\begin{tikzpicture}[scale=.45]
		\fill[color=cyan!13!white](1,3)--(2,3)--(2,5)--(1,5)--(1,3)--cycle;
		\foreach \i in {1,...,7}
		\draw[dotted] (0,\i)--(\i,\i);
		\foreach \i in {0,...,7}
		\draw[dotted] (\i,7)--(\i,\i);
		\draw[dotted] (0,0)--(7,7);
		\draw[very thick] (3,6)--(5,6)
		(1,3)--(2,3)--(2,5);
		\draw[dashed] (2,3.5)--(3.5, 3.5)--(3.5, 6)
		(2,4.5)--(4.5, 4.5)--(4.5, 6);
		\node[] at (4.5, 2.5) {\( \lambda_2 \)};
		\node[] at (-.5,4.5) {\( i \)};
		\node[] at (-.9,3.5) {{\small \( i \)+1}};
		  \end{tikzpicture}\\
  \phantom{sdf}\\
  \begin{tikzpicture}[scale=.45]
	\foreach \i in {1,...,7}
	\draw[dotted] (0,\i)--(\i,\i);
	\foreach \i in {0,...,7}
	\draw[dotted] (\i,7)--(\i,\i);
	\draw[dotted] (0,0)--(7,7);
	\draw[very thick] (2,5)--(2,6)--(4,6)
	(1,2)--(1,4);
	\draw[dashed] (1,2.5)--(2.5,2.5)--(2.5,5)
	(1, 3.5)--(3.5, 3.5)--(3.5, 5);
	\node[] at (-.5,5.5) {\( i \)};
	\node[] at (4.5, 2.5) {\( \lambda_0 \)};
	\end{tikzpicture}\quad
	  \begin{tikzpicture}[scale=.45]
  \fill[color=cyan!13!white](2,5)--(3,5)--(3,6)--(2,6)--(2,5)--cycle;
  \foreach \i in {1,...,7}
  \draw[dotted] (0,\i)--(\i,\i);
  \foreach \i in {0,...,7}
  \draw[dotted] (\i,7)--(\i,\i);
  \draw[dotted] (0,0)--(7,7);
  \draw[very thick] (2,5)--(3,5)--(3,6)--(4,6)
  (1,2)--(1,4);
  \draw[dashed] (1,2.5)--(2.5,2.5)--(2.5,5)
  (1, 3.5)--(3.5, 3.5)--(3.5, 5);
  \node[] at (-.5,5.5) {\( i \)};
  \node[] at (4.5, 2.5) {\( \lambda_1 \)};
  \end{tikzpicture}\quad
  \begin{tikzpicture}[scale=.45]
	\fill[color=cyan!13!white](2,5)--(4,5)--(4,6)--(2,6)--(2,5)--cycle;
	\foreach \i in {1,...,7}
	\draw[dotted] (0,\i)--(\i,\i);
	\foreach \i in {0,...,7}
	\draw[dotted] (\i,7)--(\i,\i);
	\draw[dotted] (0,0)--(7,7);
	\draw[very thick] (2,5)--(4,5)--(4,6)
	(1,2)--(1,4);
	\draw[dashed] (1,2.5)--(2.5,2.5)--(2.5,5)
	(1, 3.5)--(3.5, 3.5)--(3.5, 5);
	\node[] at (-.5,5.5) {\( i \)};
	\node[] at (4.5, 2.5) {\( \lambda_2 \)};
	\end{tikzpicture}
	  \caption{Modular triples of type \( (1,i) \) (top) and type \( (2,i) \) (bottom).}
	\label{fig:hs}
  \end{figure}
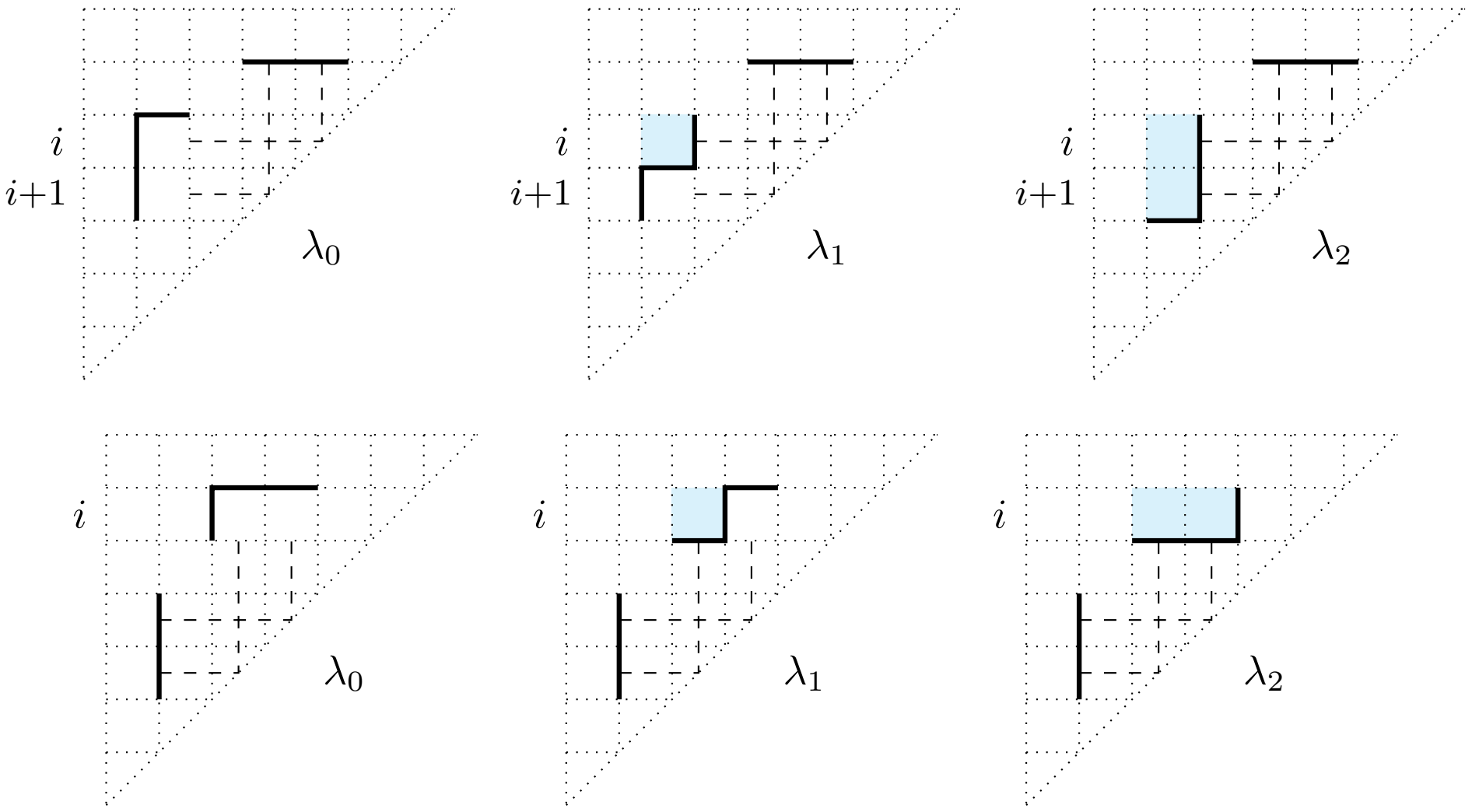

\begin{definition}\label{def:modular_triple}
Let $(\lambda_0,\lambda_1,\lambda_2)\in\mathcal P_n^3$ and
$i\in[n-1]$.  We say that this is a \emph{modular triple of type}
$(1,i)$ if the following conditions hold:
\begin{enumerate}
 \item $\lambda_0(i)+1=\lambda_1(i)=\lambda_2(i)$,
 $\lambda_0(i+1)=\lambda_1(i+1)=\lambda_2(i+1)-1$, and
 $\lambda_1(i)=\lambda_1(i+1)+1$.
 \item $\lambda_0(j)=\lambda_1(j)=\lambda_2(j)$ for all
 $j\in[n]\setminus\{i,i+1\}$.
 \item $(\lambda_1')_{n-i}=(\lambda_1')_{n-i+1}$.
\end{enumerate}
Type $(1,i)$ is illustrated in the top row of Figure~\ref{fig:hs}.
We say that the triple is of \emph{type} $(2,i)$ if:
\begin{enumerate}
 \item $\lambda_0(i)+1=\lambda_1(i)=\lambda_2(i)-1$.
 \item $\lambda_0(j)=\lambda_1(j)=\lambda_2(j)$ for all
 $j\in[n]\setminus\{i\}$.
 \item With $k=\lambda_1(i)$, one has
 $\lambda_1(n-k)=\lambda_1(n-k+1)$.
\end{enumerate}
Type $(2,i)$ is illustrated in the bottom row of Figure~\ref{fig:hs}.
A function $f$ on $\mathcal P_n$ with values in $\mathbb Q(q)$
or $\Lambda_q$ is said to \emph{satisfy the modular law} (resp. \emph{inverse modular law}) if
\[
 f(\lambda_0)-f(\lambda_1)=c\bigl(f(\lambda_1)-f(\lambda_2)\bigr)
\]
for every modular triple, where $c=q$ (resp. $c=q^{-1}$).
Note that $f(\lambda,q)$ satisfies the modular law if and only if
$q^{|\lambda|}f(\lambda,q)$ satisfies the inverse modular law.
\end{definition}

These conditions are the partition form of
\cite[Definition~2.2]{Kim:2025aa}.  Under the path--partition
correspondence, the indices and the order of a Dyck triple satisfy
\[
 (\gamma_0,\gamma_1,\gamma_2)
 \longleftrightarrow(\lambda_2,\lambda_1,\lambda_0),\qquad
 i=n-\gamma_1(k),\qquad k=\lambda_1(i).
\]
The type number is unchanged.  Reversing the endpoints turns
$(1+q)f(\gamma_1)=qf(\gamma_0)+f(\gamma_2)$ into the modular
law displayed above for the corresponding partition function.

Chromatic quasisymmetric functions satisfy the modular law
\cite{LeeSJ,AP}.

\begin{definition}
A nonzero Laurent polynomial $f(q)$ is \emph{palindromic with center}
$c\in\frac12\mathbb Z$ if
\[
 f(q)=q^{2c}f(q^{-1}).
\]
An expansion $f=\sum_\beta f_\beta$ is \emph{co-palindromic}
if all its nonzero summands are palindromic with a common center.
\end{definition}

The chromatic quasisymmetric function $X_\lambda(\mathbf x;q)$ is
palindromic with center $\frac12\bigl(\binom n2-|\lambda|\bigr)$.

\subsection{Classical $q$-rook theory}\label{sec:gr}

A \emph{Ferrers board} $\lambda$ is a subset of the $m \times m$ grid defined by row lengths $\lambda_1 \geq \lambda_2 \geq \cdots \geq \lambda_l$ for $l \leq m$.
A \emph{rook placement} of size $k$ on $\lambda$ is a set of $k$ cells in $\lambda$ such that no two cells share the same row or column.
A placement of $m$ non-attacking rooks on the full $m \times m$ board corresponds to a permutation $\sigma \in S_m$.

\begin{definition}[$q$-rook number {\cite{Garsia_1986}}]\label{def:q-rook}
Let $\mathcal{N}_k(\lambda)$ denote the set of all placements of $k$ non-attacking rooks on $\lambda$.
For a placement $P \in \mathcal{N}_k(\lambda)$, define $\mathrm{inv}(P)$ as the number of cells of $\lambda$ that are not occupied by a rook and not directly west of or north of a rook.
The $k$-th \emph{$q$-rook number} is
\begin{equation*}
r_k(\lambda,q) = \sum_{P \in \mathcal{N}_k(\lambda)} q^{\mathrm{inv}(P)}.
\end{equation*}
\end{definition}

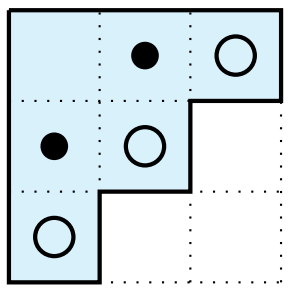
\begin{figure}[ht]
\centering
\begin{tikzpicture}[scale=.6]
\fill[cyan!13!white] (0,2)--(3,2)--(3,3)--(0,3)--cycle;
\fill[cyan!13!white] (0,1)--(2,1)--(2,2)--(0,2)--cycle;
\fill[cyan!13!white] (0,0)--(1,0)--(1,1)--(0,1)--cycle;
\draw[dotted] (0,0) grid (3,3);
\draw[thick] (0,3)--(3,3)--(3,2)--(2,2)--(2,1)--(1,1)--(1,0)--(0,0)--(0,3);
\filldraw[black] (1.5,2.5) circle (4pt);
\filldraw[black] (0.5,1.5) circle (4pt);
\draw[thick] (2.5,2.5) circle (6pt); 
\draw[thick] (1.5,1.5) circle (6pt); 
\draw[thick] (0.5,0.5) circle (6pt); 
\end{tikzpicture}
\caption{A placement $P=\{(2,3),(1,2)\}$ of $2$ non-attacking rooks on $\lambda=(3,2,1)$ (shaded). Filled dots are the rooks; hollow circles are the cells counted by $\mathrm{inv}(P)=3$.}
\label{fig:classical_rook_example}
\end{figure}

\begin{example}\label{ex:classical_rook}
Let $\lambda=(3,2,1)$ on the $3\times 3$ board ($m=3$) and $k=2$. There are $7$ placements of $2$ non-attacking rooks on $\lambda$, and one of them, $P=\{(2,3),(1,2)\}$, is shown in Figure~\ref{fig:classical_rook_example}: the two rooks are the filled dots, and the three hollow circles mark the cells counted by $\mathrm{inv}(P)$, i.e.\ the cells of $\lambda$ that are neither occupied nor directly west or north of a rook. This placement has $\mathrm{inv}(P)=3$. Computing $\mathrm{inv}(P)$ for all $7$ placements in the same way gives
\[ r_2(\lambda,q) = q^3+3q^2+3q. \]
\end{example}

\begin{definition}[$q$-hit number {\cite{Garsia_1986}}]\label{def:q-hit}
The $k$-th \emph{$q$-hit number} $h_k^m(\lambda,q)$ is the $q$-analogue of the number of rook placements on the $m \times m$ board in which exactly $k$ rooks are placed inside $\lambda$.
It is defined by the relation:

\[
	\sum_{i=0}^m h_i^m(\lambda,q)x^i = \sum_{i=0}^m r_i(\lambda,q) [m-i]_q! \prod_{k=m-i+1}^m (x-q^k).
\]
Expanding the product by the $q$-binomial theorem and comparing coefficients
of $x^k$ gives
\begin{equation}\label{eq:q-hit}
h_k^m(\lambda,q) = \sum_{l=k}^{m} (-1)^{l-k} q^{\binom{l-k}{2}+(m-l+1)(l-k)} \qbin{l}{k}{q} [m-l]_q! \, r_l(\lambda,q).
\end{equation}
\end{definition}
Dworkin \cite{Dworkin_1998} and Haglund \cite{Haglund_1998} independently showed that $h_k^m(\lambda,q)$ can be expressed as $\sum_{\sigma} q^{\operatorname{stat}(\sigma)}$ over permutations $\sigma \in S_m$ with exactly $k$ rooks inside $\lambda$, for suitable combinatorial statistics. 
It follows that, $h_k^m(\lambda,q) \in \mathbb{N}[q]$.

Haglund \cite[Theorem~6]{Haglund_1998} also proved palindromicity.
In the normalization of Definition~\ref{def:q-hit}, if
$\lambda\subseteq m\times m$ and $0\leq k\leq m$, then
\[
 h_k^m(\lambda,q)
 =q^{\,|\lambda|+\binom m2-mk}h_k^m(\lambda,q^{-1}).
\]
Thus, whenever $h_k^m(\lambda,q)$ is nonzero, its center is
$\bigl(|\lambda|+\binom m2-mk\bigr)/2$.

\begin{theorem}[Abreu--Nigro {\cite{AN}}]\label{thm:AN}
For $\lambda$ with $b(\lambda) \leq 2$,
\[
X_\lambda(x;q) = \sum_{k \leq n/2} q^{\,k(n-k)-|\lambda|}\,[k]_q! \, b_k(\lambda) \, e_{n-k,k}
\]
where
\[
b_k(\lambda) := \begin{cases}
[n-2k]_q \, h_k^{n-k-1}(\lambda, q) & \text{if } k \leq \lambda_1,\, \ell(\lambda) \leq n-k-1, \\
h_k^{n-k}(\lambda, q) & \text{if } \{\lambda_1, \ell(\lambda)\} = \{k, n-k\}, \\
0 & \text{otherwise.}
\end{cases}
\]
\end{theorem}

Abreu and Nigro state this formula in terms of the $q$-hit numbers
$\widetilde{h}_k^m(\lambda,q)$ obtained from Dworkin's statistic
\cite{Dworkin_1998}, that is, the generating function of the placements of $m$
non-attacking rooks on the $m\times m$ board having exactly $k$ rooks in
$\lambda$, weighted by that statistic.  On the $m\times m$ board the two
normalizations are related by
\[
h_k^m(\lambda,q)=q^{\,|\lambda|-km}\,\widetilde{h}_k^m(\lambda,q),
\]
and Theorem~\ref{thm:AN} is stated above in terms of $h_k^m$; the prefactor
$q^{\,k(n-k)-|\lambda|}$ is exactly what this conversion contributes.

\section{Palindromic linked $q$-hit numbers}\label{sec:palindromic_hit}

\subsection{Linked $q$-rook number}
\label{sec:kly_expansion}
Our main objects are built upon the linked $q$-rook numbers of Kim, Lee, and Yoo \cite{Kim:2025aa}; we briefly recall the relevant definitions here.

\begin{definition}[Linked Rook Placement]\label{def:linked_rook}
Let $\lambda \subseteq \delta_n$.
A \emph{linked rook of length $\ell$} is a set of $\ell$ rooks in $\lambda$, placed on cells
\[ \{ (a_0,a_1),(a_1,a_2),(a_2,a_3),\ldots,(a_{\ell-1},a_{\ell}) \} \]
such that $a_i < a_{i+1}$ for all $0 \leq i \leq \ell-1$.
A \emph{linked rook placement} is a decomposition of a non-attacking
rook placement $P$ on $\lambda$ into disjoint linked rooks.
Two rooks of $P$ are \emph{connected} if some linked rook contained
in $P$ contains both.  Merging connected linked rooks gives the
unique decomposition of $P$ into maximal linked rooks, called its
canonical decomposition.  The \emph{type} of $P$ is
$\alpha=[\alpha_1,\alpha_2,\ldots]$, where $\alpha_r$ is the number
of length-$r$ linked rooks in this decomposition.  Write
\[
 |\alpha|=\sum_{r\geq1}r\alpha_r,\qquad
 \ell(\alpha)=\sum_{r\geq1}\alpha_r.
\]
Thus $|\alpha|$ is the number of rooks and
$\sum_{r\geq1}(r+1)\alpha_r\leq n$.
We denote by $\LRP(\lambda,\alpha,n)$ the set of underlying rook
placements with canonical type $\alpha$.
\end{definition}

Trailing zero entries in types are omitted.

A linked rook on vertices $a_0<\cdots<a_j$ records an independent
set of $G_\lambda$: the cells $(a_{i-1},a_i)$ lie in $\lambda$,
and, since $\lambda$ is a partition, $(a_p,a_q)\in\lambda$ for every
$p<q$.  Conversely an independent set gives these cells.
The maximum independent-set size equals $b(\lambda)$.
Indeed, the increasing greedy independent set starts at $1$ and
replaces a chosen vertex $v$ by $\mathbf m(v)+1$, following the
successive bounce points.  The weak increase of $\mathbf m$ shows
inductively that its $k$th vertex is no larger than the $k$th vertex
of any increasing independent set, so it has maximum size.

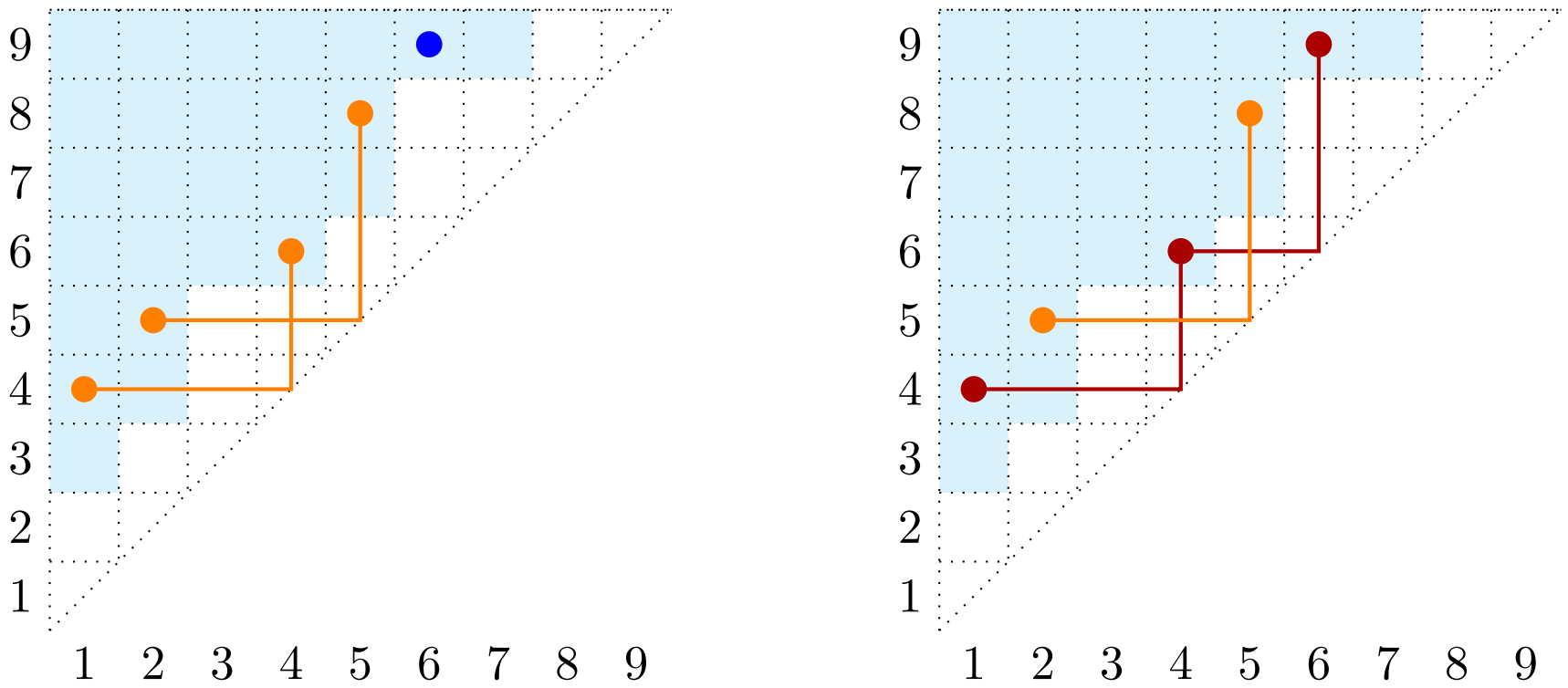
\begin{figure}[ht]
\centering
\definecolor{dredcolor}{RGB}{170,0,0}
\begin{tikzpicture}[scale=.5]
\fill[color=cyan!13!white](0,2)--(1,2)--(1,3)--(2,3)--(2,5)--(4,5)--(4,6)--(5,6)--(5,8)--(7,8)--(7,9)--(0,9)--(0,2)--cycle;
\draw[dotted] (0,0)--(0,9)--(9,9);
\foreach \i in {1,...,9}{
  \node[below] at (\i-0.5,0) {\i};
  \node[left] at (0,\i-0.5) {\i};
  \draw[dotted] (0,\i)--(\i,\i);}
\foreach \i in {1,...,9}
  \draw[dotted] (\i,9)--(\i,\i);
\draw[dotted] (0,0)--(9,9);
\draw[thick, color=orange] (0.5,3.5)--(3.5,3.5)--(3.5,5.5);
\filldraw[orange] (0.5,3.5) circle (5pt) (3.5,5.5) circle (5pt);
\draw[thick, color=orange] (1.5,4.5)--(4.5,4.5)--(4.5,7.5);
\filldraw[orange] (1.5,4.5) circle (5pt) (4.5,7.5) circle (5pt);
\filldraw[blue] (5.5,8.5) circle (5pt);
\end{tikzpicture}
\qquad\qquad
\begin{tikzpicture}[scale=.5]
\fill[color=cyan!13!white](0,2)--(1,2)--(1,3)--(2,3)--(2,5)--(4,5)--(4,6)--(5,6)--(5,8)--(7,8)--(7,9)--(0,9)--(0,2)--cycle;
\draw[dotted] (0,0)--(0,9)--(9,9);
\foreach \i in {1,...,9}{
  \node[below] at (\i-0.5,0) {\i};
  \node[left] at (0,\i-0.5) {\i};
  \draw[dotted] (0,\i)--(\i,\i);}
\foreach \i in {1,...,9}
  \draw[dotted] (\i,9)--(\i,\i);
\draw[dotted] (0,0)--(9,9);
\draw[thick, color=dredcolor] (0.5,3.5)--(3.5,3.5)--(3.5,5.5);
\draw[thick, color=dredcolor] (3.5,5.5)--(5.5,5.5)--(5.5,8.5);
\filldraw[dredcolor] (0.5,3.5) circle (5pt) (3.5,5.5) circle (5pt) (5.5,8.5) circle (5pt);
\draw[thick, color=orange] (1.5,4.5)--(4.5,4.5)--(4.5,7.5);
\filldraw[orange] (1.5,4.5) circle (5pt) (4.5,7.5) circle (5pt);
\end{tikzpicture}
\caption{Left: a linked rook placement $\{L_1',L_2,L_3\}$ on $\lambda=(7,5,5,4,2,2,1)\subseteq\delta_9$,
where $L_1'=\{(1,4),(4,6)\}$, $L_2=\{(2,5),(5,8)\}$, and $L_3=\{(6,9)\}$.
Note that $(1,4)$ and $(6,9)$ are connected yet lie in different linked rooks.
Right: the unique linked rook placement in which every pair of connected rooks belongs to the same linked rook,
consisting of $L_1=\{(1,4),(4,6),(6,9)\}$ and $L_2=\{(2,5),(5,8)\}$.
The type of this placement is $\alpha=[0,1,1]$.}
\label{fig:linked_rook_example}
\end{figure}

\begin{definition}[Extended Linked Rook Placement {\cite{Kim:2025aa}}]\label{def:ext_linked_rook}
The \emph{extended row} of $\lambda$ is the horizontal strip between $y=n$ and $y=n+1$.

For a linked rook $L = \{(a_0,a_1),(a_1,a_2),\ldots,(a_{\ell-1},a_\ell)\}$ on $\lambda$, the \emph{associated extended linked rook} $\tilde{L}$ is the staircase sequence of $2\ell+2$ cells
\[
(a_0,a_0),\ (a_0,a_1),\ (a_1,a_1),\ (a_1,a_2),\ \ldots,\ (a_{\ell-1},a_{\ell-1}),\ (a_{\ell-1},a_\ell),\ (a_\ell,a_\ell),\ (a_\ell,n+1),
\]
where $(a_k,a_k)$ lies on the main diagonal for $0 \leq k \leq \ell$, and $(a_\ell,n+1)$ is the cell in the extended row at column $a_\ell$.
We define the \emph{length} $\ell(\tilde{L})$ of $\tilde{L}$ to be $\ell$.
We assign \emph{rank} $0$ to $(a_0,a_0)$, \emph{rank} $k$ to both the rook $(a_{k-1},a_k)$ and the diagonal cell $(a_k,a_k)$ for $k = 1,\ldots,\ell$, and \emph{rank} $\ell+1$ to $(a_\ell,n+1)$.

Use the canonical decomposition $P=\{L_1,\ldots,L_s\}$.
The \emph{extended linked rook placement} $\ext(P)$ consists of the
associated extended linked rooks together with
$\{(v,v),(v,n+1)\}$ for each unused vertex $v$; these two cells
have ranks $0,1$.  Consequently every diagonal cell is covered
exactly once.
\end{definition}

Our length convention counts the rooks of $L$; the corresponding extended
linked rook has length $\ell+1$ in
\cite[Definition~3.2]{Kim:2025aa}.  Its cell ranks agree with ours.

\begin{figure}[ht]
\centering
\definecolor{dredcolor}{RGB}{170,0,0}
\begin{tikzpicture}[scale=.5]
\fill[color=cyan!13!white](0,2)--(1,2)--(1,3)--(2,3)--(2,5)--(4,5)--(4,6)--(5,6)--(5,8)--(7,8)--(7,9)--(0,9)--(0,2)--cycle;
\draw[dotted] (0,0)--(0,9)--(9,9);
\foreach \i in {1,...,9}{
  \node[below] at (\i-0.5,0) {\i};
  \node[left] at (0,\i-0.5) {\i};
  \draw[dotted] (0,\i)--(\i,\i);}
\foreach \i in {1,...,9}
  \draw[dotted] (\i,9)--(\i,\i);
\draw[dotted] (0,0)--(9,9);
\draw[thick, color=dredcolor] (0.5,3.5)--(3.5,3.5)--(3.5,5.5)--(5.5,5.5)--(5.5,8.5);
\filldraw[dredcolor] (0.5,3.5) circle (5pt) (3.5,5.5) circle (5pt) (5.5,8.5) circle (5pt);
\draw[thick, color=orange] (1.5,4.5)--(4.5,4.5)--(4.5,7.5);
\filldraw[orange] (1.5,4.5) circle (5pt) (4.5,7.5) circle (5pt);
\end{tikzpicture}
\qquad\qquad
\begin{tikzpicture}[scale=.5]
\fill[color=cyan!13!white](0,2)--(1,2)--(1,3)--(2,3)--(2,5)--(4,5)--(4,6)--(5,6)--(5,8)--(7,8)--(7,9)--(0,9)--(0,2)--cycle;
\draw[dotted] (0,0)--(0,9)--(9,9);
\foreach \i in {1,...,9}{
  \node[below] at (\i-0.5,0) {\i};
  \node[left] at (0,\i-0.5) {\i};
  \draw[dotted] (0,\i)--(\i,\i);}
\foreach \i in {1,...,9}
  \draw[dotted] (\i,9)--(\i,\i);
\draw[dotted] (0,0)--(9,9);
\draw[thick, color=dredcolor]
  (0.5,0.5)--(0.5,3.5)--(3.5,3.5)--(3.5,5.5)--(5.5,5.5)--(5.5,8.5)--(8.5,8.5)--(8.5,9.5);
\filldraw[dredcolor]
  (0.5,0.5) circle (5pt)   
  (0.5,3.5) circle (5pt)   
  (3.5,3.5) circle (5pt)   
  (3.5,5.5) circle (5pt)   
  (5.5,5.5) circle (5pt)   
  (5.5,8.5) circle (5pt)   
  (8.5,8.5) circle (5pt)   
  (8.5,9.5) circle (5pt);  
\draw[thick, color=orange]
  (1.5,1.5)--(1.5,4.5)--(4.5,4.5)--(4.5,7.5)--(7.5,7.5)--(7.5,9.5);
\filldraw[orange]
  (1.5,1.5) circle (5pt)   
  (1.5,4.5) circle (5pt)   
  (4.5,4.5) circle (5pt)   
  (4.5,7.5) circle (5pt)   
  (7.5,7.5) circle (5pt)   
  (7.5,9.5) circle (5pt);  
\draw[thick, color=black!50] (2.5,2.5)--(2.5,9.5);
\filldraw[black!50] (2.5,2.5) circle (5pt) (2.5,9.5) circle (5pt);
\draw[thick, color=black!50] (6.5,6.5)--(6.5,9.5);
\filldraw[black!50] (6.5,6.5) circle (5pt) (6.5,9.5) circle (5pt);
\node[] at (0.5,4)  {\tiny $1$};   
\node[] at (3.5,6)  {\tiny $2$};   
\node[] at (5.5,9)  {\tiny $3$};   
\node[] at (8.5,10) {\tiny $4$};   
\node[] at (1.5,5)  {\tiny $1$};   
\node[] at (4.5,8)  {\tiny $2$};   
\node[] at (7.5,10) {\tiny $3$};   
\node[] at (2.5,10) {\tiny $1$};   
\node[] at (6.5,10) {\tiny $1$};   
\end{tikzpicture}
\caption{A linked rook placement (left) and its extended linked rook placement (right).}
\label{fig:ext_linked_rook}
\end{figure}
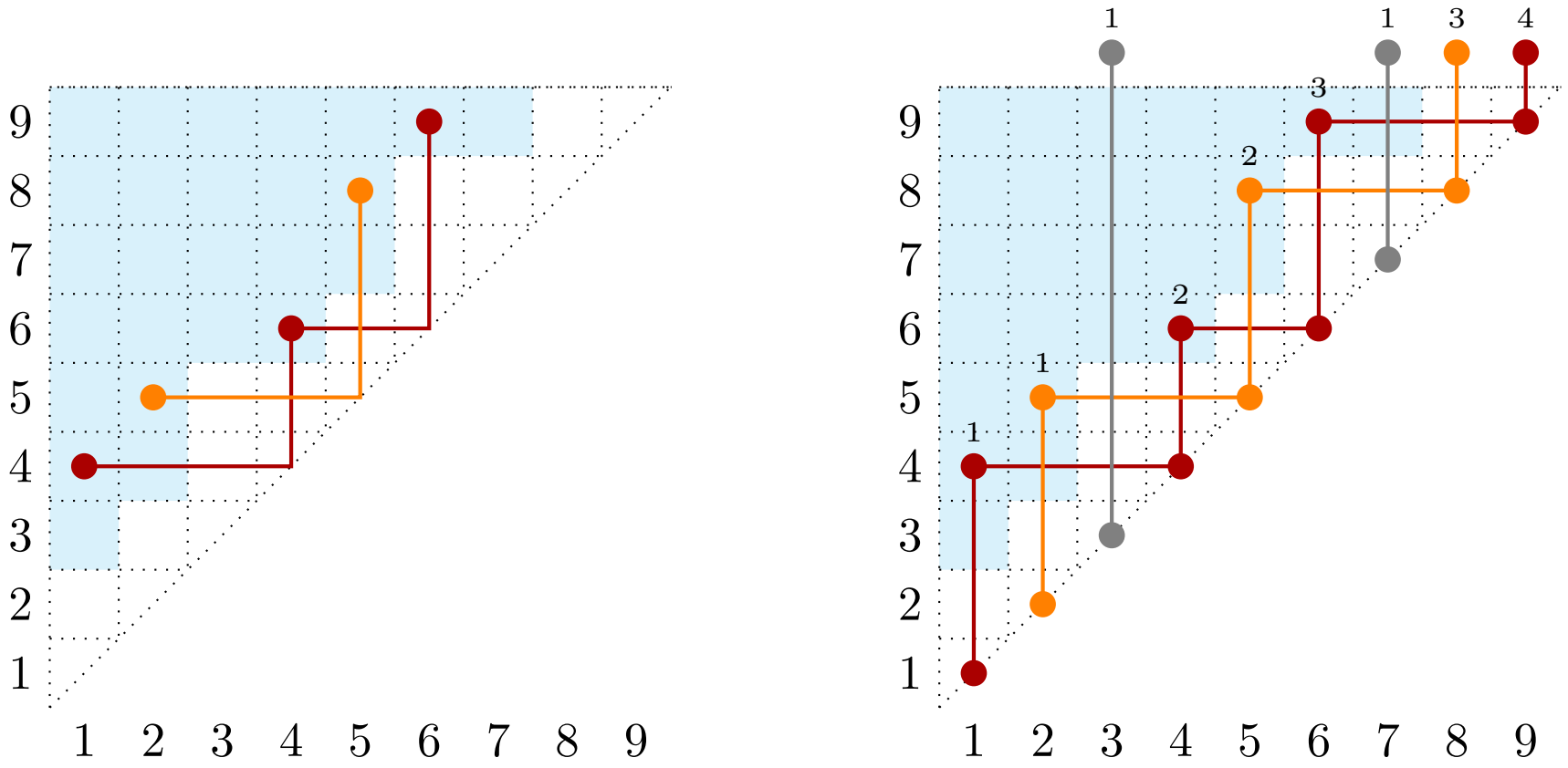

\begin{definition}[Linked $q$-rook number {\cite{Kim:2025aa}}]\label{def:linked_q_rook}
Let $\lambda \subseteq \delta_n$ and $P$ be a linked rook placement on $\lambda$. Consider a cell $(i,j)$ in $\lambda$ not occupied by a rook. Let $(i,j')$ be the extended rook of $\ext(P)$ in column $i$ lying above $(i,j)$, if there is one, and let $(i',j)$ be the leftmost extended rook of $\ext(P)$ in row $j$; write $a$ and $b$ for their ranks. The cell $(i,j)$ is \emph{free} (with respect to $\lambda$) if $(i,j')$ exists and
\[ (i < i' \text{ and } b \leq a) \quad \text{or} \quad (i' < i \text{ and } b < a). \]
Column $i$ meets $\ext(P)$ in the diagonal cell $(i,i)$, which lies below $(i,j)$ because $i<j$, and in one further cell; so there is at most one candidate for $(i,j')$.
We denote by $\fc_\lambda(P)$ the number of free cells of $P$.

For $\lambda \subseteq \delta_n$ and a finite type $\alpha$, the \emph{linked $q$-rook number} is defined by
\[ r_{\alpha,n}(\lambda;q) = \sum_{P \in \LRP(\lambda,\alpha,n)} q^{\fc_\lambda(P)}. \]
\end{definition}

\begin{figure}[ht]
\centering
\definecolor{dredcolor}{RGB}{170,0,0}
\begin{subfigure}{0.30\textwidth}
\centering
\begin{tikzpicture}[scale=.5]
\fill[color=cyan!13!white](0,1)--(1,1)--(1,2)--(2,2)--(2,4)--(4,4)--(4,5)--(0,5)--(0,1)--cycle;
\draw[dotted](0,0)--(0,5)--(5,5);
\foreach \i in {1,...,5}{\draw[dotted](0,\i)--(\i,\i);}
\foreach \i in {1,...,5}{\draw[dotted](\i,5)--(\i,\i);}
\draw[dotted](0,0)--(5,5);
\draw[thick,color=orange](1.5,1.5)--(1.5,3.5)--(3.5,3.5)--(3.5,4.5)--(4.5,4.5)--(4.5,5.5);
\filldraw[orange](1.5,1.5)circle(3pt)(1.5,3.5)circle(3pt)(3.5,3.5)circle(3pt)(3.5,4.5)circle(3pt)(4.5,4.5)circle(3pt)(4.5,5.5)circle(3pt);
\draw[thick,blue](0.5,0.5)--(0.5,2.5)--(2.5,2.5)--(2.5,5.5);
\filldraw[blue](0.5,0.5)circle(3pt)(0.5,2.5)circle(3pt)(2.5,2.5)circle(3pt)(2.5,5.5)circle(3pt);
\draw[black,thick](0.5,1.5)circle(5pt);
\draw[black,thick](2.5,4.5)circle(5pt);
\end{tikzpicture}
\end{subfigure}
\begin{subfigure}{0.30\textwidth}
\centering
\begin{tikzpicture}[scale=.5]
\fill[color=cyan!13!white](0,1)--(1,1)--(1,2)--(2,2)--(2,4)--(4,4)--(4,5)--(0,5)--(0,1)--cycle;
\draw[dotted](0,0)--(0,5)--(5,5);
\foreach \i in {1,...,5}{\draw[dotted](0,\i)--(\i,\i);}
\foreach \i in {1,...,5}{\draw[dotted](\i,5)--(\i,\i);}
\draw[dotted](0,0)--(5,5);
\draw[thick,color=orange](0.5,0.5)--(0.5,3.5)--(3.5,3.5)--(3.5,4.5)--(4.5,4.5)--(4.5,5.5);
\filldraw[orange](0.5,0.5)circle(3pt)(0.5,3.5)circle(3pt)(3.5,3.5)circle(3pt)(3.5,4.5)circle(3pt)(4.5,4.5)circle(3pt)(4.5,5.5)circle(3pt);
\draw[thick,blue](1.5,1.5)--(1.5,2.5)--(2.5,2.5)--(2.5,5.5);
\filldraw[blue](1.5,1.5)circle(3pt)(1.5,2.5)circle(3pt)(2.5,2.5)circle(3pt)(2.5,5.5)circle(3pt);
\draw[black,thick](0.5,1.5)circle(5pt);
\draw[black,thick](0.5,2.5)circle(5pt);
\draw[black,thick](2.5,4.5)circle(5pt);
\end{tikzpicture}
\end{subfigure}
\begin{subfigure}{0.30\textwidth}
\centering
\begin{tikzpicture}[scale=.5]
\fill[color=cyan!13!white](0,1)--(1,1)--(1,2)--(2,2)--(2,4)--(4,4)--(4,5)--(0,5)--(0,1)--cycle;
\draw[dotted](0,0)--(0,5)--(5,5);
\foreach \i in {1,...,5}{\draw[dotted](0,\i)--(\i,\i);}
\foreach \i in {1,...,5}{\draw[dotted](\i,5)--(\i,\i);}
\draw[dotted](0,0)--(5,5);
\draw[thick,color=orange](1.5,1.5)--(1.5,2.5)--(2.5,2.5)--(2.5,4.5)--(4.5,4.5)--(4.5,5.5);
\filldraw[orange](1.5,1.5)circle(3pt)(1.5,2.5)circle(3pt)(2.5,2.5)circle(3pt)(2.5,4.5)circle(3pt)(4.5,4.5)circle(3pt)(4.5,5.5)circle(3pt);
\draw[thick,blue](0.5,0.5)--(0.5,3.5)--(3.5,3.5)--(3.5,5.5);
\filldraw[blue](0.5,0.5)circle(3pt)(0.5,3.5)circle(3pt)(3.5,3.5)circle(3pt)(3.5,5.5)circle(3pt);
\draw[black,thick](0.5,1.5)circle(5pt);
\draw[black,thick](0.5,2.5)circle(5pt);
\end{tikzpicture}
\end{subfigure}

\medskip

\begin{subfigure}{0.30\textwidth}
\centering
\begin{tikzpicture}[scale=.5]
\fill[color=cyan!13!white](0,1)--(1,1)--(1,2)--(2,2)--(2,4)--(4,4)--(4,5)--(0,5)--(0,1)--cycle;
\draw[dotted](0,0)--(0,5)--(5,5);
\foreach \i in {1,...,5}{\draw[dotted](0,\i)--(\i,\i);}
\foreach \i in {1,...,5}{\draw[dotted](\i,5)--(\i,\i);}
\draw[dotted](0,0)--(5,5);
\draw[thick,color=orange](0.5,0.5)--(0.5,2.5)--(2.5,2.5)--(2.5,4.5)--(4.5,4.5)--(4.5,5.5);
\filldraw[orange](0.5,0.5)circle(3pt)(0.5,2.5)circle(3pt)(2.5,2.5)circle(3pt)(2.5,4.5)circle(3pt)(4.5,4.5)circle(3pt)(4.5,5.5)circle(3pt);
\draw[thick,blue](1.5,1.5)--(1.5,3.5)--(3.5,3.5)--(3.5,5.5);
\filldraw[blue](1.5,1.5)circle(3pt)(1.5,3.5)circle(3pt)(3.5,3.5)circle(3pt)(3.5,5.5)circle(3pt);
\draw[black,thick](0.5,1.5)circle(5pt);
\end{tikzpicture}
\end{subfigure}
\begin{subfigure}{0.30\textwidth}
\centering
\begin{tikzpicture}[scale=.5]
\fill[color=cyan!13!white](0,1)--(1,1)--(1,2)--(2,2)--(2,4)--(4,4)--(4,5)--(0,5)--(0,1)--cycle;
\draw[dotted](0,0)--(0,5)--(5,5);
\foreach \i in {1,...,5}{\draw[dotted](0,\i)--(\i,\i);}
\foreach \i in {1,...,5}{\draw[dotted](\i,5)--(\i,\i);}
\draw[dotted](0,0)--(5,5);
\draw[thick,color=orange](0.5,0.5)--(0.5,1.5)--(1.5,1.5)--(1.5,2.5)--(2.5,2.5)--(2.5,5.5);
\filldraw[orange](0.5,0.5)circle(3pt)(0.5,1.5)circle(3pt)(1.5,1.5)circle(3pt)(1.5,2.5)circle(3pt)(2.5,2.5)circle(3pt)(2.5,5.5)circle(3pt);
\draw[thick,blue](3.5,3.5)--(3.5,4.5)--(4.5,4.5)--(4.5,5.5);
\filldraw[blue](3.5,3.5)circle(3pt)(3.5,4.5)circle(3pt)(4.5,4.5)circle(3pt)(4.5,5.5)circle(3pt);
\draw[black,thick](2.5,4.5)circle(5pt);
\end{tikzpicture}
\end{subfigure}
\begin{subfigure}{0.30\textwidth}
\centering
\begin{tikzpicture}[scale=.5]
\fill[color=cyan!13!white](0,1)--(1,1)--(1,2)--(2,2)--(2,4)--(4,4)--(4,5)--(0,5)--(0,1)--cycle;
\draw[dotted](0,0)--(0,5)--(5,5);
\foreach \i in {1,...,5}{\draw[dotted](0,\i)--(\i,\i);}
\foreach \i in {1,...,5}{\draw[dotted](\i,5)--(\i,\i);}
\draw[dotted](0,0)--(5,5);
\draw[thick,color=orange](0.5,0.5)--(0.5,1.5)--(1.5,1.5)--(1.5,3.5)--(3.5,3.5)--(3.5,5.5);
\filldraw[orange](0.5,0.5)circle(3pt)(0.5,1.5)circle(3pt)(1.5,1.5)circle(3pt)(1.5,3.5)circle(3pt)(3.5,3.5)circle(3pt)(3.5,5.5)circle(3pt);
\draw[thick,blue](2.5,2.5)--(2.5,4.5)--(4.5,4.5)--(4.5,5.5);
\filldraw[blue](2.5,2.5)circle(3pt)(2.5,4.5)circle(3pt)(4.5,4.5)circle(3pt)(4.5,5.5)circle(3pt);
\draw[black,thick](1.5,2.5)circle(5pt);
\draw[black,thick](3.5,4.5)circle(5pt);
\end{tikzpicture}
\end{subfigure}

\caption{Extended linked rook placements of type [1,1]}
\label{fig:small_lrp}
\end{figure}
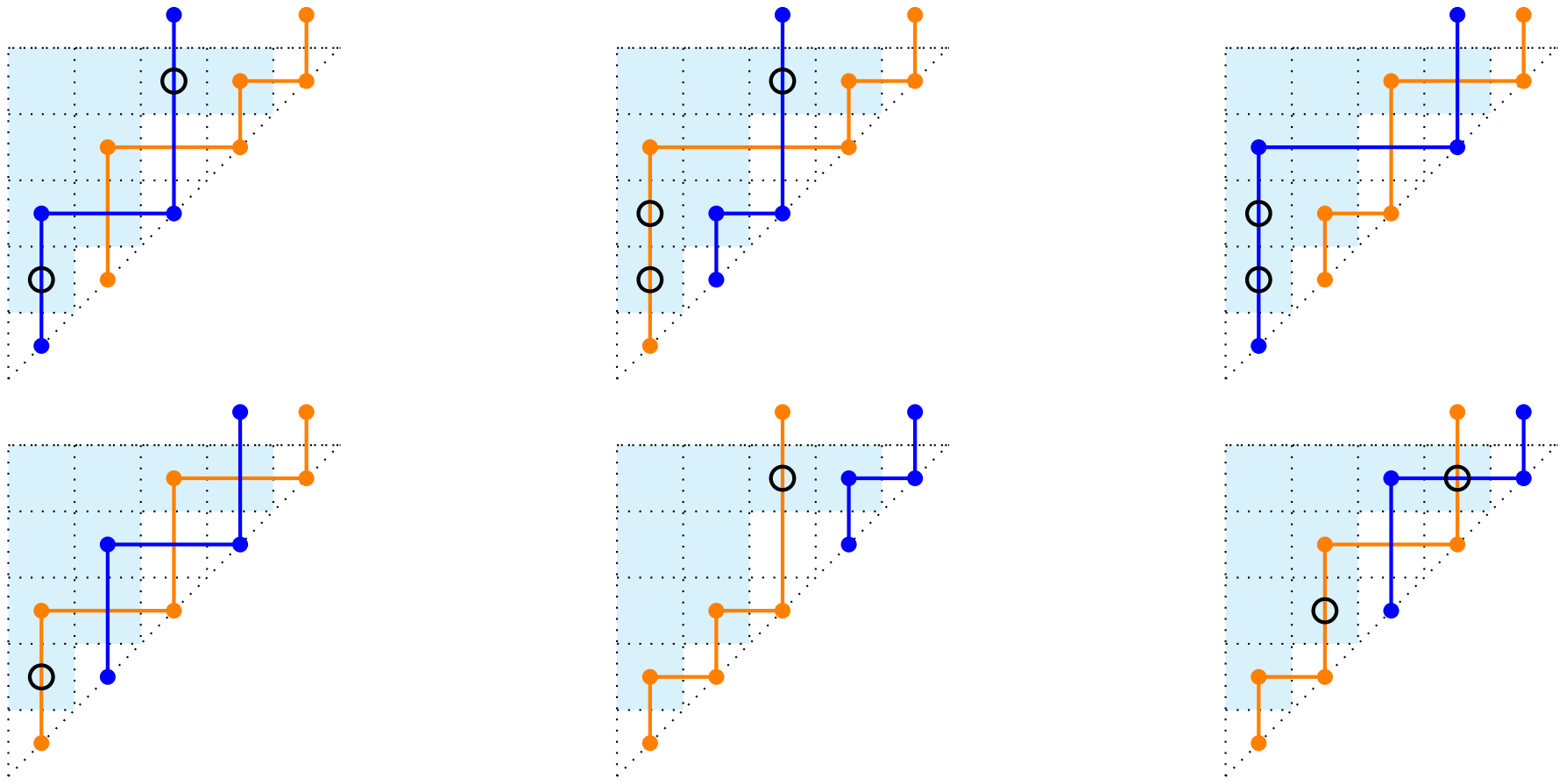

\begin{example}\label{ex:small_lrp}
Let $ n=5, \lambda = (4,2,2,1) \subseteq \delta_5$ and $\alpha = [1,1]$. The six linked rook placements in $\LRP(\lambda,\alpha,5)$ are shown in Figure~\ref{fig:small_lrp} as extended linked rook placements. The orange staircase path is $\ext(L_2)$ for the linked rook $L_2$ of length~$2$, the blue staircase path is $\ext(L_1)$ for the linked rook $L_1$ of length~$1$, and hollow circles indicate the free cells. The resulting linked $q$-rook number is
\[
r_{[1,1],5}(\lambda;q) = q^3 + 3q^2 + 2q.
\]
\end{example}

\begin{remark}\label{rem:rook_refinement}
The linked $q$-rook number is a refinement of the classical $q$-rook number: summing $r_{\alpha,n}(\lambda;q)$ over all types $\alpha = [\alpha_1,\alpha_2,\ldots]$ of total size $k$ (i.e., with $\sum_i i\,\alpha_i = k$) recovers
\[ r_k(\lambda,q) = \sum_{\substack{\alpha = [\alpha_1,\alpha_2,\ldots] \\ \sum_i i\,\alpha_i = k}} r_{\alpha,n}(\lambda;q). \]
This identity is due to Kim, Lee, and Yoo \cite{Kim:2025aa}, obtained by comparing principal specializations of the two Hall--Littlewood expansions of $X_\lambda(x;q)$. In particular, it gives the abelian-case identity, since an abelian board has only length-$1$ linked rooks and the sum reduces to $\alpha=[k]$.
\end{remark}

Put $t=q^{-1}$.  For a type $\alpha=[\alpha_1,\alpha_2,\ldots]$, let
\[
 z(\alpha)=n-\sum_{r\geq1}(r+1)\alpha_r.
\]
When $z(\alpha)\geq0$, define
\[
 \mu(\alpha)=(\ldots,4^{\alpha_3},3^{\alpha_2},
                  2^{\alpha_1},1^{z(\alpha)}).
\]
For a partition $\mu$, write
\[
 n(\mu)=\sum_i\binom{\mu_i'}2,\qquad
 V_\mu(t)=\prod_{r\geq1}[m_r(\mu)]_t!,
\]
where $m_r(\mu)$ is the multiplicity of the part $r$.
We write $P_\mu(\mathbf x;t)$ for the Hall--Littlewood polynomial
in the normalization of \cite[Chapter~III, Section~2]{Macdonald1995}.
In the type convention of Kim, Lee, and Yoo, a length-$r$ linked rook
contributes a part $r+1$, and each
unused vertex contributes a part $1$
\cite[Definitions~3.2 and~3.3]{Kim:2025aa}.
The partition $\mu(\alpha)$ indexes the Hall--Littlewood polynomial corresponding to our type $\alpha$.
For the Dyck path $\gamma$ corresponding to $\lambda$, their
$r_{\gamma,\mu(\alpha)}(t)$ is our $r_{\alpha,n}(\lambda;t)$;
the free-cell statistic is unchanged.

\noindent\begin{minipage}{\linewidth}
\begin{theorem}[Kim--Lee--Yoo {\cite[Theorem~1.3]{Kim:2025aa}}]
\label{thm:kly_expansion}
Let $n\geq1$, $\lambda\subseteq\delta_n$, and $e=\binom n2-|\lambda|$.
Then
\begin{equation}\label{eq:KLY_expansion}
 X_\lambda(\mathbf x;t)=\sum_{\alpha:z(\alpha)\geq0}
 t^{e-n(\mu(\alpha))}V_{\mu(\alpha)}(t)
 r_{\alpha,n}(\lambda;t)P_{\mu(\alpha)}(\mathbf x;t).
\end{equation}
\end{theorem}
\end{minipage}\par

\subsection{Linked rook and hit numbers at $q=1$}

\begin{definition}[LRRP and linked hit number]\label{def:LRRP}
A \emph{Linked Rectangular Rook Placement (LRRP) of size $m$, type $\alpha$ on $\lambda \subseteq \delta_n$} is a placement $\sigma$ of $m$ non-attacking rooks on the $m\times m$ square with columns $1,\ldots,m$ and rows $n-m+1,\ldots,n$, such that $\sigma\cap\lambda\in\LRP(\lambda,\alpha,n)$.
We denote by $\LRRP_m(\lambda,\alpha,n)$ the set of all such placements, and define the \emph{linked hit number}
\[
H^m_{\alpha,n}(\lambda;1) := |\LRRP_m(\lambda,\alpha,n)|.
\]
\end{definition}

Assume $\lambda\subseteq m\times m$ and $|\alpha|\leq m$.
Counting extensions of a fixed rook placement gives

\begin{equation}\label{eq:rook_hit_direct}
r_{\alpha,n}(\lambda;1) \cdot (m-|\alpha|)! = \sum_{\alpha \subseteq \gamma} A_{\gamma,\alpha} \cdot H^m_{\gamma,n}(\lambda;1),
\end{equation}
where the sum is over all types $\gamma$ from which a type-$\alpha$ sub-linked-rook-placement can be extracted, and $A_{\gamma,\alpha}$ counts rook subplacements of canonical type $\alpha$ in a fixed placement of canonical type $\gamma$. Note that the relation $\alpha \subseteq \gamma$ is \emph{not} the componentwise condition $\alpha_i \leq \gamma_i$ for all $i$: one may also extract shorter linked rooks by splitting longer ones (e.g., a type-$[1,1]$ sub-placement can be extracted from a type-$[0,0,0,1]$ placement by removing an interior rook from the length-$4$ linked rook, yielding a length-$1$ and a length-$2$ linked rook).

To see why \eqref{eq:rook_hit_direct} holds, count the following set of pairs in two ways:
\[
  \mathcal{S}_\alpha := \bigl\{ (P,\, \sigma) \mid \sigma \in \bigcup_{\gamma \supseteq \alpha} \LRRP_m(\lambda,\gamma,n),\ P \subseteq \sigma \cap \lambda \text{ is a sub-LRP of type } \alpha \bigr\}.
\]
On one hand, we first choose $P \in \LRP(\lambda,\alpha,n)$ (contributing $r_{\alpha,n}(\lambda;1)$ choices) and then extend to a full non-attacking rook placement $\sigma$ of size $m$ on the $m \times m$ board by placing the remaining $m-|\alpha|$ rooks in the available rows and columns (contributing $(m-|\alpha|)!$ choices). On the other hand, we first choose $\sigma \in \LRRP_m(\lambda,\gamma,n)$ for each type $\gamma \supseteq \alpha$ (contributing $H^m_{\gamma,n}(\lambda;1)$ choices) and then count the number of type-$\alpha$ sub-LRPs of $\sigma \cap \lambda$, which equals $A_{\gamma,\alpha}$ by definition.

For the coefficient $A_{\gamma,\alpha}$, a type-$\alpha$ sub-placement may be formed either by selecting a subset of the linked rooks of $\sigma \cap \lambda$ or by extracting a shorter linked rook from a longer one. Examples:
\begin{itemize}
    \item If $\alpha=[k]$ and $\gamma=[l]$ (with $k \leq l$), then $A_{\gamma,\alpha} = \binom{l}{k}$: choose $k$ of the $l$ length-$1$ linked rooks.
    \item If $\alpha=[0,1]$ and $\gamma=[0,1,1]$, then $A_{\gamma,\alpha} = 3$: either take the length-$2$ linked rook intact ($1$ way), or extract one of the $2$ consecutive pairs from the length-$3$ linked rook ($2$ ways).
    \item If $\alpha=[a,b]$ and $\gamma=[x,y]$, then
    \[
      A_{[x,y],[a,b]}=\binom yb
        \sum_{s\geq0}2^s\binom{y-b}{s}\binom{x}{a-s}.
    \]
    After choosing the $b$ intact length-$2$ linked rooks, select at
    most one rook from each remaining length-$2$ linked rook.
    Selecting both would create another canonical length-$2$ linked
    rook.  Binomial coefficients with an invalid lower index are zero.
\end{itemize}

Apply inclusion--exclusion to the individual rooks outside a fixed
type-$\alpha$ subplacement.  If a completed placement has any further
rooks in $\lambda$, the sum over their subsets is $(1-1)^h=0$;
otherwise it is $1$.  Grouping the selected supersets by their
canonical type gives
\begin{equation}\label{eq:hit_from_rook}
H^m_{\alpha,n}(\lambda;1) = \sum_{\substack{\alpha \subseteq \beta\\|\beta|\leq m}} (-1)^{|\beta|-|\alpha|} A_{\beta,\alpha} \cdot (m-|\beta|)! \cdot r_{\beta,n}(\lambda;1).
\end{equation}

We next order the linked rooks.  This leads to the hit transform used
in the elementary expansions below.

\subsection{Palindromic linked hit numbers at $q=1$}\label{sec:pal_hit_q1}

We first define the palindromic linked hit numbers at $q=1$
for two families: ordered types $[a,b]$ when $b(\lambda)\leq3$,
and a single ordered linked rook of arbitrary length without a
bounce-number restriction.  In these families the numbers count
ordered linked rectangular rook placements on a containing square.
We recall the ordered placements before specifying this range.

\begin{definition}[Ordered Linked Rook Placement (OLRP)]\label{def:OLRP}
An \emph{Ordered Linked Rook Placement (OLRP)} is a pair $(R, \mathcal{K})$, where $R$ is a rook placement (as in Def \ref{def:linked_rook}) and $\mathcal{K}$ is an \emph{ordering function} (or \emph{numbering}) that partitions $R$ into an ordered sequence of non-empty disjoint sets:
\[ R = R_1 \sqcup R_2 \sqcup \ldots \sqcup R_\ell \]
This pair must satisfy the following conditions:
\begin{enumerate}
    \item For each $i \in \{1, \ldots, \ell\}$, the set $R_i$ forms a single linked rook.
    \item Let $a_i = |R_i|$ be its length. Then $|R_1| \le |R_2| \le \ldots \le |R_\ell|$.
\end{enumerate}
We say this OLRP $(R, \mathcal{K})$ has \emph{ordered type} $\beta = [\beta_1, \beta_2, \ldots]$, where $\beta_k$ is the number of sets $R_i$ such that $a_i = k$.
\end{definition}

\begin{definition}[Ordered Linked Rectangular Rook Placement (OLRRP)]\label{def:OLRRP_q1}
An \emph{Ordered Linked Rectangular Rook Placement (OLRRP) of size $m$} of ordered type $\beta$ is a pair 
$(\sigma, \mathcal{K})$, where $\sigma$ is a rectangular rook placement (a permutation in $S_m$) and 
$(\sigma \cap \lambda, \mathcal{K})$ is an Ordered Linked Rook Placement (OLRP) of ordered type $\beta$ (as in Def \ref{def:OLRP}).
\end{definition}

\begin{definition}[Palindromic Linked Hit Number at $q=1$]\label{def:pal_hit_q1}
Let $\lambda\subseteq\delta_n$ and $\lambda\subseteq m\times m$.
Suppose either
\begin{enumerate}
 \item $b(\lambda)\leq3$ and $\beta=[a,b]$ with $a,b\geq0$, or
 \item $\beta=[0^{j-1},1]$ for some $j\geq1$, with no
 bounce-number restriction.
\end{enumerate}
In these cases the \emph{palindromic linked hit number} is
\[
 \overline H^m_{\beta,n}(\lambda;1)
 :=|\operatorname{OLRRP}_m(\lambda,\beta)|.
\]
We also include the empty ordered type $0$, whose OLRRPs are the
rook placements with no rook in $\lambda$, without a bounce-number
restriction.
\end{definition}

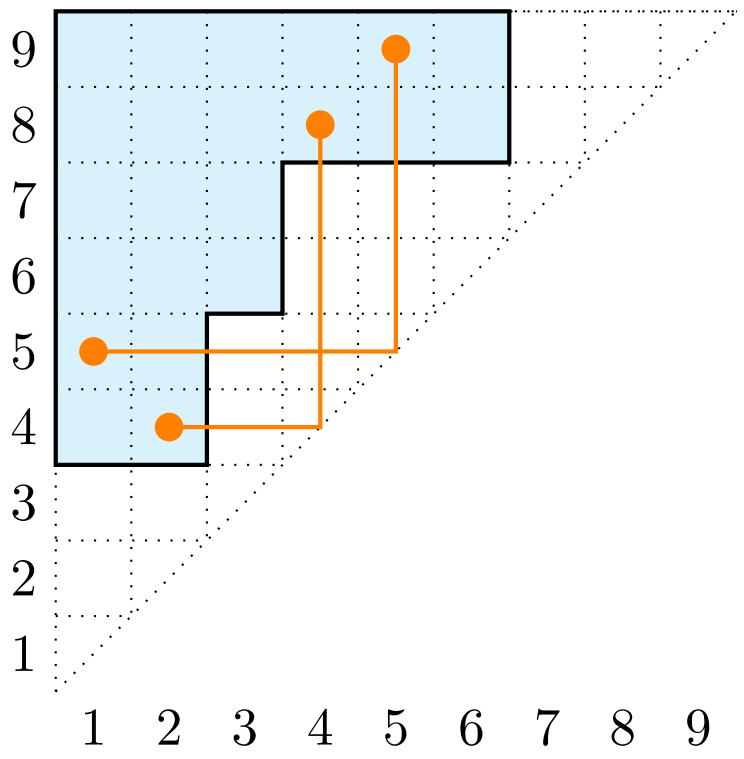
\begin{figure}[ht]
\centering
\definecolor{dredcolor}{RGB}{170,0,0}
\definecolor{darkgreen}{rgb}{0,0.5,0}
\begin{subfigure}{0.46\textwidth}
\centering
\begin{tikzpicture}[scale=.5]
\fill[color=cyan!13!white](0,3)--(2,3)--(2,5)--(3,5)--(3,7)--(6,7)--(6,9)--(0,9)--(0,3)--cycle;
\draw[thick] (0,3)--(2,3)--(2,5)--(3,5)--(3,7)--(6,7)--(6,9)--(0,9)--(0,3)--cycle;
\draw[dotted] (0,0)--(0,9)--(9,9);
\foreach \i in {1,...,9}{
  \node[below] at (\i-0.5,0) {\i};
  \node[left] at (0,\i-0.5) {\i};
  \draw[dotted] (0,\i)--(\i,\i);}
\foreach \i in {1,...,9}
  \draw[dotted] (\i,9)--(\i,\i);
\draw[dotted] (0,0)--(9,9);
\draw[thick, color=orange] (0.5,4.5)--(4.5,4.5)--(4.5,8.5);
\filldraw[orange] (0.5,4.5) circle (5pt) (4.5,8.5) circle (5pt);
\draw[thick, color=orange] (1.5,3.5)--(3.5,3.5)--(3.5,7.5);
\filldraw[orange] (1.5,3.5) circle (5pt) (3.5,7.5) circle (5pt);
\end{tikzpicture}
\caption{A linked rook placement of type $[0,2]$ for a partition $\lambda=(6,6,3,3,2,2)$ and diagonal $n=9$.}
\end{subfigure}
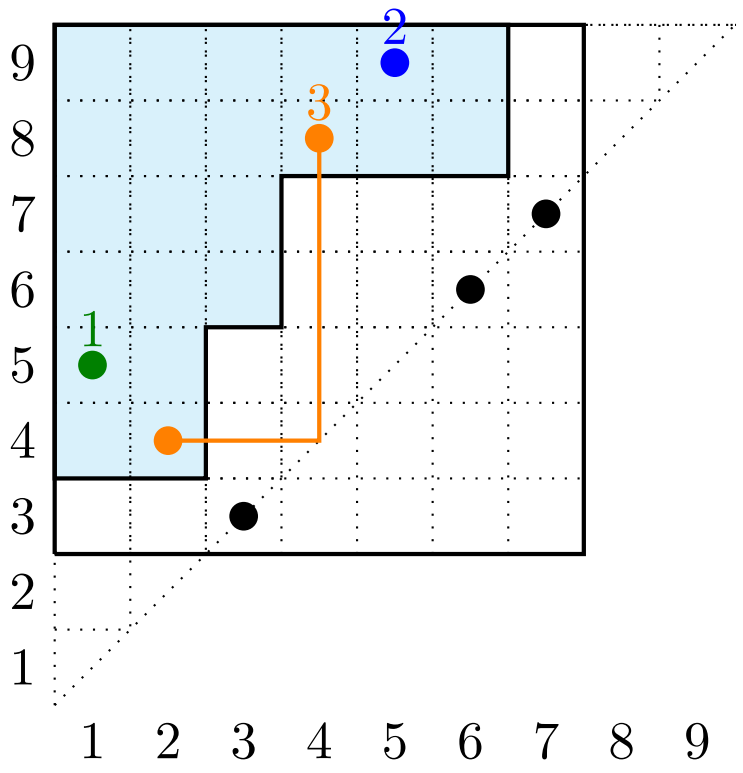
\hfill
\begin{subfigure}{0.48\textwidth}
\centering
\begin{tikzpicture}[scale=.5]
\fill[color=cyan!13!white](0,3)--(2,3)--(2,5)--(3,5)--(3,7)--(6,7)--(6,9)--(0,9)--(0,3)--cycle;
\draw[thick] (0,3)--(2,3)--(2,5)--(3,5)--(3,7)--(6,7)--(6,9)--(0,9)--(0,3)--cycle;
\draw[dotted] (0,0)--(0,9)--(9,9);
\foreach \i in {1,...,9}{
  \node[below] at (\i-0.5,0) {\i};
  \node[left] at (0,\i-0.5) {\i};
  \draw[dotted] (0,\i)--(\i,\i);}
\foreach \i in {1,...,9}
  \draw[dotted] (\i,9)--(\i,\i);
\draw[dotted] (0,0)--(9,9);
\foreach \i in {0,...,7}
  \draw[dotted] (\i,2)--(\i,9);
\foreach \i in {2,...,9}
  \draw[dotted] (0,\i)--(7,\i);
\draw[thick] (0,2)--(0,9)--(7,9)--(7,2)--(0,2);
\draw[thick, color=orange] (1.5,3.5)--(3.5,3.5)--(3.5,7.5);
\filldraw[orange] (1.5,3.5) circle (5pt) (3.5,7.5) circle (5pt) node[above]{3};
\filldraw[darkgreen] (0.5,4.5) circle (5pt) node[above]{1};
\filldraw[blue] (4.5,8.5) circle (5pt) node[above]{2};
\filldraw[black] (2.5,2.5) circle (5pt) (5.5,5.5) circle (5pt) (6.5,6.5) circle (5pt);
\end{tikzpicture}
\caption{OLRRP of type $[0,2]$ and ordered type $[2,1]$ for a partition $\lambda=(6,6,3,3,2,2) \subset 7 \times 7$ board and diagonal $n=9$.}
\end{subfigure}
\label{fig:def38_example}
\end{figure}


\begin{definition}[The Poset Relations]\label{def:posets_q1}
We use the following three relations on types:
\begin{enumerate}
    \item \textbf{Subset Relation ($\supseteq$):} $\alpha \supseteq x$ holds if a rook placement of type $x$ can be obtained from a rook placement of type $\alpha$ by removing some of its rooks. As discussed after \eqref{eq:rook_hit_direct}, this includes splitting a linked rook of $\alpha$ into two or more shorter linked rooks of $x$ by removing an interior rook.
    (e.g., $[0,0,0,1] \supseteq [1,1]$).
    \item \textbf{Connectivity Relation ($\succc$):} $x \succc \beta$ holds if there exists an OLRP with placement type $x$ and ordered type $\beta$. (e.g., $[0,2] \succc [2,1]$).
    \item \textbf{SC Relation ($\succcurlyeq $):} $\alpha \succcurlyeq \beta$ holds if there exists an intermediate type $x$ such that $\alpha \supseteq x$ (subset) and $x \succc \beta$ (connectivity).
\end{enumerate}
\end{definition}

Throughout the rest of this subsection, assume the containment
and type hypotheses of Definition~\ref{def:pal_hit_q1}.
Using the connectivity relation $\succc$ from
Definition~\ref{def:posets_q1}, grouping the OLRRPs by their
underlying placement type gives the following formula.

\begin{remark}\label{rem:pal_closure}
\[ \overline H^m_{\beta,n}(\lambda;1) = \sum_{x \succc \beta} c_{x,\beta} \cdot H^m_{x,n}(\lambda;1) \]
where $x = [x_1, x_2, \ldots]$ is a placement type, and $c_{x,\beta}$ is the number of distinct ordering functions $\mathcal{K}$ (as in Definition~\ref{def:OLRP}) such that for a given rook placement $R$ of type $x$, the pair $(R, \mathcal{K})$ forms an OLRP of ordered type $\beta$. This follows immediately by grouping the OLRRPs of ordered type $\beta$ according to the type $x$ of the underlying (unordered) rook placement $\sigma \cap \lambda$.
\end{remark}

For a canonical placement of type $\alpha$, let
$\overline A_{\alpha,\beta}$ count its ordered subplacements of
ordered type $\beta$.  With the convention for $A$ in
\eqref{eq:rook_hit_direct}, this is
\[
 \overline A_{\alpha,\beta}
 =\sum_{\substack{x:\alpha\supseteq x\\x\succc\beta}}
        A_{\alpha,x}\,c_{x,\beta}.
\]
Here every such $x$ has $|x|=|\beta|$.  Substitution into
\eqref{eq:hit_from_rook}, or the same inclusion--exclusion with
the ordered part fixed, gives
\begin{equation}\label{eq:pal_hit_from_r}
 \overline H^m_{\beta,n}(\lambda;1)
 =\sum_{\substack{\alpha\succcurlyeq\beta\\|\alpha|\leq m}}
   (-1)^{|\alpha|-|\beta|}\overline A_{\alpha,\beta}
   (m-|\alpha|)!\,r_{\alpha,n}(\lambda;1).
\end{equation}
The algebraic definition below has this specialization in the
stated families.  It is also defined for boards outside the
containing square within those families.

\begin{example}\label{ex:pal_hit_from_r_b3}
When $b(\lambda)\leq3$, write $\alpha=[x,y]$ and $\beta=[a,b]$.
First choose and order $b$ of the $y$ canonical length-$2$ linked
rooks.  From the remaining $x+2(y-b)$ individual rooks, choose and
order $a$ as length-$1$ linked rooks.  Thus
\[
 \overline A_{[x,y],[a,b]}
 =\frac{y!}{(y-b)!}
  \frac{(x+2y-2b)!}{(x+2y-2b-a)!}.
\]
Unlike a canonical subplacement counted by $A$, an ordered
subplacement may split a retained length-$2$ linked rook into two
ordered length-$1$ linked rooks.  For instance,
$A_{[0,1],[2]}=0$ but $\overline A_{[0,1],[2]}=2$.
The displayed formula is the $q=1$ specialization of
\eqref{eq:A_coeff_b3}.
\end{example}

For a single ordered linked rook of length $j$, the coefficient is
\[
 \overline A_{\alpha,[0^{j-1},1]}
 =\sum_{r\geq j}(r-j+1)\alpha_r.
\]
Indeed, a canonical linked rook of length $r$ contains $r-j+1$
consecutive linked rooks of length $j$.  For the empty ordered
type the coefficient is $1$.  Together with the preceding example,
these are exactly the $q=1$ values of the coefficients used below.

\subsection{Palindromic linked $q$-hit numbers}\label{sec:pal_hit_q}\label{sec:single_link}

We define the palindromic linked $q$-hit numbers and establish their
combinatorial interpretation, palindromicity, and centers.

For any finite type $\alpha$ and $\lambda\subseteq\delta_n$,
use the normalization
\begin{equation}\label{eq:u_nfc}
 u_{\alpha,n}(\lambda;q)
 :=q^{|\lambda|-|\alpha|}r_{\alpha,n}(\lambda;q^{-1})
 =\sum_{P\in\LRP(\lambda,\alpha,n)}
 q^{|\lambda|-|\alpha|-\fc_\lambda(P)},
\end{equation}
where the exponent counts the unoccupied cells which are not free.

For $j\geq1$, a single linked rook of length $j$ has ordered type
$[0^{j-1},1]$.  Put
\begin{equation}\label{eq:hook_S}
 S_j(\alpha)=\sum_{r\geq j}(r-j+1)\alpha_r.
\end{equation}
The number $S_j(\alpha)$ counts the length-$j$ linked rooks contained
in the canonical linked rooks of a placement of type $\alpha$.
They need not be maximal linked rooks of the underlying placement.
All type sums below satisfy $\sum_{r\geq1}(r+1)\alpha_r\leq n$.

\begin{definition}\label{def:pal_hit_algebraic}
\label{def:LHit_b3}\label{def:hook_single_hit}
Let $\lambda\subseteq\delta_n$ and $m\geq0$.  In the following
three cases, define the \emph{palindromic linked $q$-hit number} by
\begin{equation}\label{eq:LHit_alg}
 \overline H^m_{\beta,n}(\lambda;q)
 :=\sum_{\substack{\alpha\succcurlyeq\beta\\|\alpha|\leq m}}
 (-1)^{|\alpha|-|\beta|}\overline A_{\alpha,\beta}(q^{-1})
 [m-|\alpha|]_q!\,u_{\alpha,n}(\lambda;q),
\end{equation}
with $u_{\alpha,n}$ as in \eqref{eq:u_nfc} and the coefficient
$\overline A$ specified as follows.
\begin{enumerate}
 \item Suppose $b(\lambda)\leq3$ and $\beta=[a,b]$, with $a,b\geq0$.
 The contributing types are $\alpha=[x,y]$ with $2x+3y\leq n$;
 here $|\alpha|=x+2y$ and $|\beta|=a+2b$.  Set
 \begin{equation}\label{eq:A_coeff_b3}
  \overline A_{[x,y],[a,b]}(t)
  =\frac{[y]_t!}{[y-b]_t!}
   \frac{[x+2y-2b]_t!}{[x+2y-2b-a]_t!}
 \end{equation}
 when $y\geq b$ and $x+2y\geq a+2b$, and set it equal to zero
 otherwise.
 \item Suppose $\beta=[0^{j-1},1]$ for some $j\geq1$, with no
 bounce-number restriction.  Set
 \begin{equation*}
  \overline A_{\alpha,[0^{j-1},1]}(t)=[S_j(\alpha)]_t.
 \end{equation*}
 In this case \eqref{eq:LHit_alg} reads
 \begin{equation}\label{eq:hook_H_definition}
  \overline H^m_{[0^{j-1},1],n}(\lambda;q)
  =\sum_{d=j}^{m}(-1)^{d-j}[m-d]_q!
    \sum_{|\alpha|=d}[S_j(\alpha)]_{q^{-1}}u_{\alpha,n}(\lambda;q).
 \end{equation}
 \item For the empty ordered type $\beta=0$, with no bounce-number
 restriction, set $\overline A_{\alpha,0}(t)=1$ for every $\alpha$.
\end{enumerate}
When $\lambda\subseteq m\times m$, setting $q=1$ gives
Definition~\ref{def:pal_hit_q1} by \eqref{eq:pal_hit_from_r}.
\end{definition}

\begin{example}\label{ex:pal_hit_11}
Let $n=9$, $m=6$, and $\lambda=(6,5,2,2,1)$.  Then
$b(\lambda)=3$ and $\lambda\subseteq6\times6$.
For $\beta=[1,1]$, only the canonical types $[1,1]$, $[2,1]$,
and $[0,2]$ give nonzero terms in \eqref{eq:LHit_alg}.
Enumeration of rook placements, together with
\eqref{eq:u_nfc} and \eqref{eq:A_coeff_b3}, gives
\[
\begin{array}{c|c|c}
\alpha&u_{\alpha,9}(\lambda;q)
 &\overline A_{\alpha,[1,1]}(q^{-1})\\ \hline
{[1,1]}&q^7(1+5q+8q^2+6q^3+2q^4)&1\\
{[2,1]}&q^8(1+5q+7q^2+4q^3)&[2]_{q^{-1}}\\
{[0,2]}&q^{12}&[2]_{q^{-1}}^2
\end{array}
\]
Therefore,
\begin{align*}
\overline H^6_{[1,1],9}(\lambda;q)
 ={}&[3]_q!\,u_{[1,1],9}(\lambda;q)\\
 &-[2]_q![2]_{q^{-1}}u_{[2,1],9}(\lambda;q)
   -[2]_q![2]_{q^{-1}}^2u_{[0,2],9}(\lambda;q)\\
 ={}&q^9(2+9q+17q^2+17q^3+9q^4+2q^5).
\end{align*}
Its center is $23/2$, and its value at $q=1$ is $56$.
\end{example}

\begin{corollary}\label{cor:LHit_modular}
Each transform in Definition~\ref{def:pal_hit_algebraic} satisfies
the inverse modular law on its stated domain.
\end{corollary}

\begin{proof}
By \eqref{eq:LHit_alg} and \eqref{eq:hook_H_definition}, $\LHit^m_{\beta,n}(\lambda;q)$ is a linear combination,
with coefficients not depending on $\lambda$, of the functions
\[
\lambda\longmapsto q^{|\lambda|-|\alpha|}\,r_{\alpha,n}(\lambda;q^{-1}),
\qquad \alpha\succcurlyeq\beta,
\]
and the inverse modular law is preserved by such combinations.  It therefore
suffices to treat a single $\alpha$.  The linked $q$-rook number
$r_{\alpha,n}(\lambda;q)$ satisfies the inverse modular law
\cite{Kim:2025aa}, so substituting $q\mapsto q^{-1}$ shows that
$r_{\alpha,n}(\lambda;q^{-1})$ satisfies the modular law, and multiplying by
$q^{|\lambda|-|\alpha|}$ returns it to the inverse modular law by the remark
following Definition~\ref{def:modular_triple}.
\end{proof}

\begin{proposition}[Reduction to the classical $q$-hit number]\label{prop:classical_hit}
Suppose $b(\lambda)\leq2$ and $\lambda\subseteq m\times m$.
For $0\leq k\leq m$, the only contributing ordered types have the
form $[k]$, and
\[
\LHit^m_{[k],n}(\lambda;q) = [k]_q!\, h_k^m(\lambda,q),
\]
where $h_k^m(\lambda,q)$ is the $q$-hit number of Garsia and Remmel
(Definition~\ref{def:q-hit}).
\end{proposition}

\begin{proof}
When $b(\lambda)\leq2$, the only types are $\alpha=[x]$, and
$r_{[x],n}(\lambda;q)=r_x(\lambda,q)$ by
Remark~\ref{rem:rook_refinement}.  Hence \eqref{eq:LHit_alg} becomes
\[
\overline H^m_{[k],n}(\lambda;q)
=\sum_{x=k}^{m}(-1)^{x-k}
 \frac{[x]_{q^{-1}}!}{[x-k]_{q^{-1}}!}[m-x]_q!
 q^{|\lambda|-x}r_x(\lambda,q^{-1}).
\]
Use the factorial identities
\[
 \frac{[x]_{q^{-1}}!}{[x-k]_{q^{-1}}!}
 =q^{-\binom k2}[k]_q!\qbin{x}{k}{q^{-1}},
 \qquad
 [m-x]_q!=q^{\binom{m-x}{2}}[m-x]_{q^{-1}}!,
\]
together with
\[
 |\lambda|-x-\binom k2+\binom{m-x}{2}
 =|\lambda|+\binom m2-mk
  -\binom{x-k}{2}-(m-x+1)(x-k).
\]
Comparison with \eqref{eq:q-hit} at $q^{-1}$ and the classical
palindromicity identity recalled in Section~\ref{sec:gr} give
\[
 \overline H^m_{[k],n}(\lambda;q)
 =[k]_q!\,q^{\,|\lambda|+\binom m2-mk}
   h_k^m(\lambda,q^{-1})
 =[k]_q!\,h_k^m(\lambda,q).\qedhere
\]
\end{proof}

\begin{definition}[The OLRRP statistic]\label{def:stat}
The statistic $\operatorname{stat}(\sigma,\mathcal{K})$ is the total count of cells $c$ on the $m \times m$ board (not containing a rook), calculated as follows.

Let $R_1, \ldots, R_\ell$ be the ordered partition of $\sigma \cap \lambda$ given by $\mathcal{K}$ (from Def \ref{def:OLRP}). For each cell $c$, we first define a value $n(c)$ as the largest index $k$ such that a rook in $R_k$ attacks $c$ (i.e., shares a row or column). If no such rook exists, $n(c)=0$.
\[ n(c) := \max \left( \{0\} \cup \{ k \mid \text{a rook } r \in R_k \text{ attacks } c \} \right) \]
The statistic $\operatorname{stat}(\sigma,\mathcal{K})$ is the number of cells $c$ (not containing a rook) satisfying one of the following conditions:
\begin{itemize}
    \item $n(c)=0$, and $c$ has neither a rook above it in the same
    column nor a rook to its left in the same row.
    \item $n(c)=k > 0$, $c$ is inside $\lambda$, AND $c$ satisfies one of:
    \begin{enumerate}
    \item a rook $r \in R_k$ is in the same column, below $c$;
    \item a rook $r \in R_k$ is in the same row, and is not the rank $1$ rook of its link;
    \item a rook $r \in R_k$ is in the same row, left of $c$.
    \end{enumerate}
\end{itemize}
\end{definition}

\begin{theorem}[Combinatorial interpretation]\label{thm:bounce3}\label{thm:hook-atom}
Let $\lambda\subseteq\delta_n$ and $\lambda\subseteq m\times m$.
Suppose one of the following holds:
\begin{enumerate}
 \item $b(\lambda)\leq3$ and $\beta=[a,b]$;
 \item $\beta=[0^{j-1},1]$ for some $j\geq1$, with no bounce-number restriction;
 \item $\beta=0$, with no bounce-number restriction.
\end{enumerate}
Then the corresponding algebraic definition satisfies
\begin{equation}\label{eq:LHit_comb}
 \overline H^m_{\beta,n}(\lambda;q)
 =\sum_{(\sigma,\mathcal K)\in\operatorname{OLRRP}_m(\lambda,\beta)}
       q^{\operatorname{stat}(\sigma,\mathcal K)}.
\end{equation}
Therefore, it belongs to $\mathbb N[q]$.
\end{theorem}

\begin{figure}[ht]
\centering
\definecolor{darkgreen}{rgb}{0,0.5,0}

\begin{subfigure}{0.24\textwidth}
\centering
\begin{tikzpicture}[scale=.5]
\fill[gray!20] (1,2) rectangle (2,9);
\fill[gray!20] (0,3) rectangle (7,4);
\fill[gray!20] (3,2) rectangle (4,9);
\fill[gray!20] (0,7) rectangle (7,8);
\foreach \i in {0,...,7}
  \draw[dotted] (\i,2)--(\i,9);
\foreach \i in {2,...,9}
  \draw[dotted] (0,\i)--(7,\i);
\draw[dotted] (2,2)--(7,7);
\draw[thick] (0,2)--(0,9)--(7,9)--(7,2)--(0,2);
\draw[thick] (0,3)--(2,3)--(2,5)--(3,5)--(3,7)--(6,7)--(6,9)--(0,9)--(0,3)--cycle;
\draw[thick, color=orange] (1.5,3.5)--(3.5,3.5)--(3.5,7.5);
\filldraw[orange] (1.5,3.5) circle (5pt) (3.5,7.5) circle (5pt) node[above]{3};
\filldraw[darkgreen] (0.5,4.5) circle (5pt) node[above]{1};
\filldraw[blue] (4.5,8.5) circle (5pt) node[above]{2};
\filldraw[black] (2.5,2.5) circle (5pt) (5.5,5.5) circle (5pt) (6.5,6.5) circle (5pt);
\draw[black]
(1.5,4.5) circle (5pt)
(1.5,5.5) circle (5pt)
(1.5,6.5) circle (5pt)
(1.5,7.5) circle (5pt)
(1.5,8.5) circle (5pt)
(0.5,7.5) circle (5pt)
(2.5,7.5) circle (5pt)
(4.5,7.5) circle (5pt)
(5.5,7.5) circle (5pt)
(3.5,8.5) circle (5pt);
\end{tikzpicture}
\caption{Cells with $n(c)=3$}
\end{subfigure}
\hfill
\begin{subfigure}{0.24\textwidth}
\centering
\begin{tikzpicture}[scale=.5]
\fill[gray!20] (4,4) rectangle (5,7);
\fill[gray!20] (4,2) rectangle (5,3);
\fill[gray!20] (0,8) rectangle (1,9);
\fill[gray!20] (2,8) rectangle (3,9);
\fill[gray!20] (4,8) rectangle (7,9);
\foreach \i in {0,...,7}
  \draw[dotted] (\i,2)--(\i,9);
\foreach \i in {2,...,9}
  \draw[dotted] (0,\i)--(7,\i);
\draw[dotted] (2,2)--(7,7);
\draw[thick] (0,2)--(0,9)--(7,9)--(7,2)--(0,2);
\draw[thick] (0,3)--(2,3)--(2,5)--(3,5)--(3,7)--(6,7)--(6,9)--(0,9)--(0,3)--cycle;
\draw[thick, color=orange] (1.5,3.5)--(3.5,3.5)--(3.5,7.5);
\filldraw[orange] (1.5,3.5) circle (5pt) (3.5,7.5) circle (5pt) node[above]{3};
\filldraw[darkgreen] (0.5,4.5) circle (5pt) node[above]{1};
\filldraw[blue] (4.5,8.5) circle (5pt) node[above]{2};
\filldraw[black] (2.5,2.5) circle (5pt) (5.5,5.5) circle (5pt) (6.5,6.5) circle (5pt);
\draw[black]
(5.5,8.5) circle (5pt);
\end{tikzpicture}
\caption{Cells with $n(c)=2$}
\end{subfigure}
\hfill
\begin{subfigure}{0.24\textwidth}
\centering
\begin{tikzpicture}[scale=.5]
\fill[gray!20] (0,4) rectangle (1,7);
\fill[gray!20] (2,4) rectangle (3,5);
\fill[gray!20] (5,4) rectangle (7,5);
\fill[gray!20] (0,2) rectangle (1,3);
\foreach \i in {0,...,7}
  \draw[dotted] (\i,2)--(\i,9);
\foreach \i in {2,...,9}
  \draw[dotted] (0,\i)--(7,\i);
\draw[dotted] (2,2)--(7,7);
\draw[thick] (0,2)--(0,9)--(7,9)--(7,2)--(0,2);
\draw[thick] (0,3)--(2,3)--(2,5)--(3,5)--(3,7)--(6,7)--(6,9)--(0,9)--(0,3)--cycle;
\draw[thick, color=orange] (1.5,3.5)--(3.5,3.5)--(3.5,7.5);
\filldraw[orange] (1.5,3.5) circle (5pt) (3.5,7.5) circle (5pt) node[above]{3};
\filldraw[darkgreen] (0.5,4.5) circle (5pt) node[above]{1};
\filldraw[blue] (4.5,8.5) circle (5pt) node[above]{2};
\filldraw[black] (2.5,2.5) circle (5pt) (5.5,5.5) circle (5pt) (6.5,6.5) circle (5pt);
\draw[black]
(0.5,5.5) circle (5pt)
(0.5,6.5) circle (5pt);
\end{tikzpicture}
\caption{Cells with $n(c)=1$}
\end{subfigure}
\hfill
\begin{subfigure}{0.24\textwidth}
\centering
\begin{tikzpicture}[scale=.5]
\fill[gray!20] (2,5) rectangle (3,7);
\fill[gray!20] (5,6) rectangle (6,7);
\fill[gray!20] (5,5) rectangle (7,7);
\fill[gray!20] (2,2) rectangle (3,3);
\fill[gray!20] (5,2) rectangle (7,3);
\foreach \i in {0,...,7}
  \draw[dotted] (\i,2)--(\i,9);
\foreach \i in {2,...,9}
  \draw[dotted] (0,\i)--(7,\i);
\draw[dotted] (2,2)--(7,7);
\draw[thick] (0,2)--(0,9)--(7,9)--(7,2)--(0,2);
\draw[thick] (0,3)--(2,3)--(2,5)--(3,5)--(3,7)--(6,7)--(6,9)--(0,9)--(0,3)--cycle;
\draw[thick, color=orange] (1.5,3.5)--(3.5,3.5)--(3.5,7.5);
\filldraw[orange] (1.5,3.5) circle (5pt) (3.5,7.5) circle (5pt) node[above]{3};
\filldraw[darkgreen] (0.5,4.5) circle (5pt) node[above]{1};
\filldraw[blue] (4.5,8.5) circle (5pt) node[above]{2};
\filldraw[black] (2.5,2.5) circle (5pt) (5.5,5.5) circle (5pt) (6.5,6.5) circle (5pt);
\draw[black]
(2.5,5.5) circle (5pt)
(2.5,6.5) circle (5pt)
(5.5,6.5) circle (5pt);
\end{tikzpicture}
\caption{Cells with $n(c)=0$}
\end{subfigure}

\caption{The gray cells represent cells with the $n(c)$ value given in each sub-caption. The circles indicate the cells among them that are counted towards the statistic.
So, $\operatorname{stat}(\sigma,\mathcal{K})=10+1+2+3=16$.}
\label{fig:def38_right_nolabels}
\end{figure}
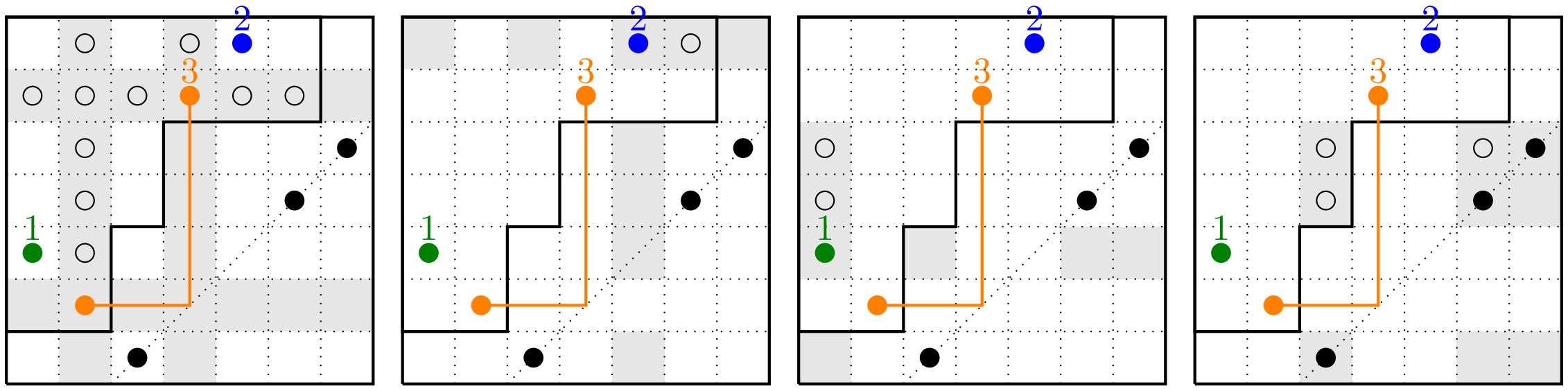

For the proof of Theorem~\ref{thm:bounce3}, we use sub-ordered
linked rook placements.

\begin{definition}[Sub-Ordered Linked Rook Placement]\label{def:SOLRP}
A \emph{Sub-Ordered Linked Rook Placement} (SOLRP) on $\lambda$ is a pair
$(P,\mathcal{K})$, where $P$ is a rook placement on $\lambda$ and
$\mathcal{K}$ specifies a decomposition
\[
P=R_0\sqcup R_1\sqcup R_2\sqcup\cdots\sqcup R_\ell
\]
satisfying the following conditions.
\begin{enumerate}
    \item For each $i\in\{1,\ldots,\ell\}$, the set $R_i$ is a single
    linked rook.  Write $a_i=|R_i|$ for its length.
    \item The ordered linked rooks have weakly increasing lengths:
    $a_i\leq a_j$ whenever $i<j$.
    \item The set $R_0$ is an unranked set of individual rooks; no ordering
    or linking structure is assigned to $R_0$.  The index $0$
    is chosen so that the ordered linked rooks are exactly the $R_j$ with
    $j\geq1$.
\end{enumerate}
We say that $(P,\mathcal{K})$ has \emph{sub-ordered type}
$\beta+k=[\beta_1,\beta_2,\ldots]+k$ if $|R_0|=k$ and $\beta_j$ is the
number of sets $R_i$ of length $j$.  The symbol $\beta+k$ is
formal notation recording an ordered type $\beta$ together with $k$
unranked rooks; it does not denote addition of types.  If
$R_0=\emptyset$, then $(P,\mathcal{K})$ is an OLRP.
\end{definition}

\begin{definition}[The SOLRP statistic and sub-ordered linked $q$-rook number]\label{def:subordered_qrook}
For an ordered type $\beta$ and $k\geq0$, define
\[
u'_{\beta+k,n}(\lambda;q)
:=
\sum_{(P,\mathcal{K})\in\operatorname{SOLRP}(\lambda,\beta+k)}
q^{\operatorname{stat}_{\mathrm{sub}}(P,\mathcal{K})}.
\]
Let
\[
P=R_0\sqcup R_1\sqcup\cdots\sqcup R_\ell
\]
be the decomposition specified by $\mathcal{K}$.  For a cell $c\in\lambda$,
set
\[
n(c):=
\max\Bigl(\{0\}\cup
\{j\geq1:\text{a rook in }R_j\text{ shares a row or column with }c\}\Bigr),
\]
so that the unranked rooks of $R_0$ do not contribute to $n(c)$.  The statistic
$\operatorname{stat}_{\mathrm{sub}}(P,\mathcal{K})$ is the number of unoccupied cells
$c\in\lambda$ satisfying at least one of the following conditions; a cell
satisfying more than one listed condition is counted only once.
\begin{itemize}
    \item $n(c)=0$, and the underlying placement $P$ has either a rook
    below $c$ in the same column or a rook to the left of $c$ in the same
    row.
    \item $n(c)=j>0$, and at least one of the following holds:
    \begin{enumerate}
        \item a rook in $R_j$ lies below $c$ in the same column;
        \item a rook in $R_j$ lies in the same row as $c$ and is not the
        rank $1$ rook of $R_j$;
        \item a rook in $R_j$ lies to the left of $c$ in the same row.
    \end{enumerate}
\end{itemize}
\end{definition}

In each ordered linked rook $R_i$, ranks are measured from its own
rank $1$ rook, even if $R_i$ begins in the middle of a longer
canonical linked rook of $P$.

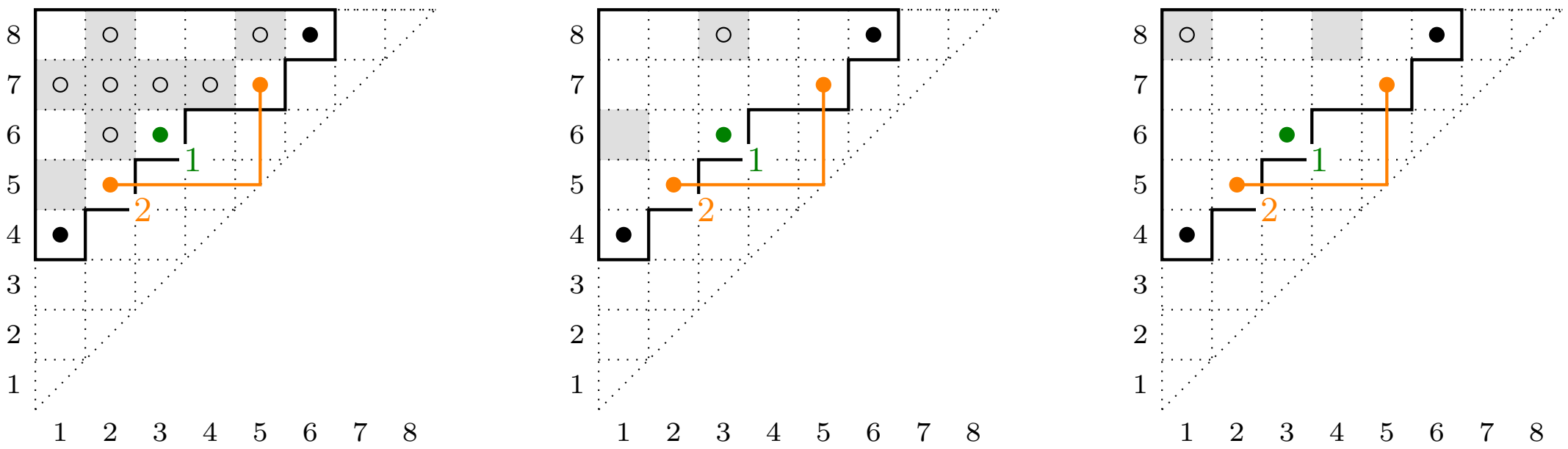
\begin{figure}[!ht]
\centering
\definecolor{darkgreen}{rgb}{0,0.5,0}
\begin{subfigure}{0.32\textwidth}
\centering
\begin{tikzpicture}[scale=.45]
\fill[gray!25] (0,4) rectangle (1,5);
\fill[gray!25] (1,5) rectangle (2,6);
\fill[gray!25] (0,6) rectangle (1,7);
\fill[gray!25] (1,6) rectangle (2,7);
\fill[gray!25] (2,6) rectangle (3,7);
\fill[gray!25] (3,6) rectangle (4,7);
\fill[gray!25] (1,7) rectangle (2,8);
\fill[gray!25] (4,7) rectangle (5,8);
\draw[dotted] (0,0)--(0,8)--(8,8);
\foreach \i in {1,...,8}{
  \node[below,font=\scriptsize] at (\i-0.5,0) {\i};
  \node[left,font=\scriptsize] at (0,\i-0.5) {\i};
  \draw[dotted] (0,\i)--(\i,\i);}
\foreach \i in {1,...,8}
  \draw[dotted] (\i,8)--(\i,\i);
\draw[dotted] (0,0)--(8,8);
\draw[thick] (0,3)--(1,3)--(1,4)--(2,4)--(2,5)--(3,5)--(3,6)--(5,6)--(5,7)--(6,7)--(6,8)--(0,8)--cycle;
\draw[thick,color=orange] (1.5,4.5)--(4.5,4.5)--(4.5,6.5);
\filldraw[orange] (1.5,4.5) circle (4pt) (4.5,6.5) circle (4pt);
\node[orange,font=\small,fill=white,inner sep=1pt] at (2.15,4.0) {$2$};
\filldraw[darkgreen] (2.5,5.5) circle (4pt);
\node[darkgreen,font=\small,fill=white,inner sep=1pt] at (3.15,5.0) {$1$};
\filldraw[black] (0.5,3.5) circle (4pt) (5.5,7.5) circle (4pt);
\draw[black]
(1.5,5.5) circle (4pt)
(0.5,6.5) circle (4pt)
(1.5,6.5) circle (4pt)
(2.5,6.5) circle (4pt)
(3.5,6.5) circle (4pt)
(1.5,7.5) circle (4pt)
(4.5,7.5) circle (4pt);
\end{tikzpicture}
\caption{$n(c)=2$}
\end{subfigure}
\hfill
\begin{subfigure}{0.32\textwidth}
\centering
\begin{tikzpicture}[scale=.45]
\fill[gray!25] (0,5) rectangle (1,6);
\fill[gray!25] (2,7) rectangle (3,8);
\draw[dotted] (0,0)--(0,8)--(8,8);
\foreach \i in {1,...,8}{
  \node[below,font=\scriptsize] at (\i-0.5,0) {\i};
  \node[left,font=\scriptsize] at (0,\i-0.5) {\i};
  \draw[dotted] (0,\i)--(\i,\i);}
\foreach \i in {1,...,8}
  \draw[dotted] (\i,8)--(\i,\i);
\draw[dotted] (0,0)--(8,8);
\draw[thick] (0,3)--(1,3)--(1,4)--(2,4)--(2,5)--(3,5)--(3,6)--(5,6)--(5,7)--(6,7)--(6,8)--(0,8)--cycle;
\draw[thick,color=orange] (1.5,4.5)--(4.5,4.5)--(4.5,6.5);
\filldraw[orange] (1.5,4.5) circle (4pt) (4.5,6.5) circle (4pt);
\node[orange,font=\small,fill=white,inner sep=1pt] at (2.15,4.0) {$2$};
\filldraw[darkgreen] (2.5,5.5) circle (4pt);
\node[darkgreen,font=\small,fill=white,inner sep=1pt] at (3.15,5.0) {$1$};
\filldraw[black] (0.5,3.5) circle (4pt) (5.5,7.5) circle (4pt);
\draw[black]
(2.5,7.5) circle (4pt);
\end{tikzpicture}
\caption{$n(c)=1$}
\end{subfigure}
\hfill
\begin{subfigure}{0.32\textwidth}
\centering
\begin{tikzpicture}[scale=.45]
\fill[gray!25] (0,7) rectangle (1,8);
\fill[gray!25] (3,7) rectangle (4,8);
\draw[dotted] (0,0)--(0,8)--(8,8);
\foreach \i in {1,...,8}{
  \node[below,font=\scriptsize] at (\i-0.5,0) {\i};
  \node[left,font=\scriptsize] at (0,\i-0.5) {\i};
  \draw[dotted] (0,\i)--(\i,\i);}
\foreach \i in {1,...,8}
  \draw[dotted] (\i,8)--(\i,\i);
\draw[dotted] (0,0)--(8,8);
\draw[thick] (0,3)--(1,3)--(1,4)--(2,4)--(2,5)--(3,5)--(3,6)--(5,6)--(5,7)--(6,7)--(6,8)--(0,8)--cycle;
\draw[thick,color=orange] (1.5,4.5)--(4.5,4.5)--(4.5,6.5);
\filldraw[orange] (1.5,4.5) circle (4pt) (4.5,6.5) circle (4pt);
\node[orange,font=\small,fill=white,inner sep=1pt] at (2.15,4.0) {$2$};
\filldraw[darkgreen] (2.5,5.5) circle (4pt);
\node[darkgreen,font=\small,fill=white,inner sep=1pt] at (3.15,5.0) {$1$};
\filldraw[black] (0.5,3.5) circle (4pt) (5.5,7.5) circle (4pt);
\draw[black]
(0.5,7.5) circle (4pt);
\end{tikzpicture}
\caption{$n(c)=0$}
\end{subfigure}

\caption{The SOLRP of sub-ordered type $[1,1]+2$ of $\lambda=(6,5,3,2,1)$ and $n=8$.  In
each panel the gray cells are those with the indicated value of $n(c)$, and the
circled cells are the ones among them counted by
$\operatorname{stat}_{\mathrm{sub}}$.}
\label{fig:solrp_example}
\end{figure}

\begin{lemma}\label{lem:uprime}
Let $\lambda\subseteq\delta_n$ and $k\geq0$.  Suppose either
$b(\lambda)\leq3$ and $\beta=[a,b]$ with $a,b\geq0$, or
$\beta=[0^{j-1},1]$ with $j\geq1$ and no bounce-number restriction.
Then
\begin{equation}\label{eq:uprime_revised}
 u'_{\beta+k,n}(\lambda;q)
 =\sum_{|\alpha|=|\beta|+k}
   \overline A_{\alpha,\beta}(q^{-1})u_{\alpha,n}(\lambda;q),
\end{equation}
The contributing types and $\overline A$ are those of
Definition~\ref{def:pal_hit_algebraic}, and $u_{\alpha,n}$ is given by
\eqref{eq:u_nfc}.
\end{lemma}

\begin{proof}
See Appendix~\ref{sec:extraction_proof}.
\end{proof}

\begin{proof}[Proof of Theorem~\ref{thm:bounce3}]
First suppose $\beta\ne0$.  If $r:=|\beta|>m$, both sides vanish.
Hence assume $r\leq m$ and put $M=m-r$.  Lemma~\ref{lem:uprime} rewrites the algebraic
definition in either case as
\begin{equation}\label{eq:LHit_zero_hit_reduction}
 \overline H^m_{\beta,n}(\lambda;q)
 =\sum_{k=0}^{M}(-1)^k[M-k]_q!\,
       u'_{\beta+k,n}(\lambda;q).
\end{equation}
We evaluate this alternating sum by fixing the ordered linked rooks.

\smallskip
\noindent\emph{Fixing the ordered part.}
Let $\mathbf R=(R_1,\ldots,R_\ell)$ be an OLRP of ordered type
$\beta$ on $\lambda$.  Remove its $r$ rows and $r$ columns from
the containing square.  The remaining cells of $\lambda$ form a
Ferrers board $B_{\mathbf R}$ in an $M\times M$ square, consisting
precisely of the cells with $n(c)=0$.

Let $A(\mathbf R)$ count the cells of
$\lambda\setminus\bigcup_iR_i$ with $n(c)>0$ that are counted by
$\operatorname{stat}_{\mathrm{sub}}$ in
Definition~\ref{def:subordered_qrook}.
For $T\in\mathcal N_k(B_{\mathbf R})$, let
$\operatorname{att}_{B_{\mathbf R}}(T)$ count the unoccupied cells
of $B_{\mathbf R}$ having a rook of $T$ below them in their column
or to their left in their row.  These are precisely the cells with
$n(c)=0$ counted by $\operatorname{stat}_{\mathrm{sub}}(\mathbf R\sqcup T)$.
Hence
\[
 \operatorname{stat}_{\mathrm{sub}}(\mathbf R\sqcup T)
 =A(\mathbf R)+\operatorname{att}_{B_{\mathbf R}}(T).
\]
Put
\begin{equation}\label{eq:dual_rook_polynomial}
 \rho_k(B;q)=\sum_{T\in\mathcal N_k(B)}q^{\operatorname{att}_B(T)}.
\end{equation}
Grouping SOLRPs by their ordered part yields
\begin{equation}\label{eq:fixed_ordered_part}
 u'_{\beta+k,n}(\lambda;q)
 =\sum_{\mathbf R}q^{A(\mathbf R)}\rho_k(B_{\mathbf R};q).
\end{equation}

\smallskip
\noindent\emph{Completing the remaining square.}
For $\pi\in S_M$, let $\pi_h$ be the column of the rook in the
$h$th row from the top, and set
\[
 \operatorname{inv}(\pi)
 :=\#\{(h,k):1\leq h<k\leq M,\ \pi_h>\pi_k\}.
\]
On the full square, the $n(c)=0$ rule in Definition~\ref{def:stat} counts
unoccupied cells with no rook above or to the left, whereas
Definition~\ref{def:q-rook} counts those with no rook below or to
the right; both counts equal $\operatorname{inv}(\pi)$.
For any Ferrers board $B\subseteq M\times M$, we claim that
\begin{equation}\label{eq:hook_zero_hit}
 \sum_{k=0}^{M}(-1)^k[M-k]_q!\rho_k(B;q)
 =\sum_{\substack{\pi\in S_M\\\pi\cap B=\varnothing}}
     q^{\operatorname{inv}(\pi)}.
\end{equation}
We prove \eqref{eq:hook_zero_hit} by induction
on $M$, showing that both sides have the same initial value and
satisfy the same recurrence after deleting the top row.
Write $F_M(B)$ for the left-hand side.  Both sides are $1$ when $M=0$.
Suppose $M\geq1$, let $L$ be the length of the top row of $B$, and
let $B^-$ be obtained by
deleting that row.  For a rook placement $T$ of size $k$ on $B^-$, all $k$
occupied columns meet the top row.  Leaving that row empty adds
$k$ to $\operatorname{att}_{B^-}(T)$.  Alternatively, placing a
rook in the $h$-th unused column among the first $L$ columns adds
$L-h$: the counted cells in the top row are those to its right
and those in previously occupied columns to its left.  Thus the
sum of the extra weights for adding a rook is
\[
 \sum_{h=1}^{L-k}q^{L-h}=q^k[L-k]_q.
\]
Since adding the rook changes the sign in $F_M(B)$, the contribution
of all placements restricting to $T$ is
$(-1)^kq^{\operatorname{att}_{B^-}(T)}$ times
\[
 \begin{aligned}
 q^k[M-k]_q!-q^k[L-k]_q[M-k-1]_q!
 &=q^k[M-k-1]_q!\bigl([M-k]_q-[L-k]_q\bigr)\\
 &=q^L[M-L]_q[M-k-1]_q!.
 \end{aligned}
\]
Here $0\leq k\leq\min\{L,M-1\}$, so all factorials have
nonnegative arguments.  If $L=M$, every contribution is zero,
and there is no $\pi\in S_M$ with $\pi\cap B=\varnothing$.  If $L<M$, then $B^-$ fits in an
$(M-1)\times(M-1)$ square, and summing over $T$ gives
\[
 F_M(B)=q^L[M-L]_qF_{M-1}(B^-).
\]
The right-hand side of \eqref{eq:hook_zero_hit} satisfies this
recurrence as well: its top-row rook must lie in a column
$j\in\{L+1,\ldots,M\}$.  Such a column contains no cell of $B^-$,
so deleting it leaves $B^-$ after renumbering.  The top-row rook
in column $j$ contributes $j-1$ inversions.  Summing over its possible columns
gives $\sum_{j=L+1}^M q^{j-1}=q^L[M-L]_q$.
This proves \eqref{eq:hook_zero_hit} by induction.

Substituting \eqref{eq:fixed_ordered_part}
into \eqref{eq:LHit_zero_hit_reduction} and applying
\eqref{eq:hook_zero_hit} gives
\[
 \overline H^m_{\beta,n}(\lambda;q)
 =\sum_{\mathbf R}\sum_{\substack{\pi\in S_M\\
                    \pi\cap B_{\mathbf R}=\varnothing}}
     q^{A(\mathbf R)+\operatorname{inv}(\pi)}.
\]
Completing $\mathbf R$ by such a permutation $\pi$ gives precisely
an OLRRP $(\sigma,\mathcal K)$ of ordered type $\beta$, since no
additional rook lies in $\lambda$.

It remains to check the weight.  The cells with $n(c)>0$
contribute $A(\mathbf R)$, while the counted cells with $n(c)=0$
in the entire remaining square correspond to inversions of $\pi$.
Thus $\operatorname{stat}(\sigma,\mathcal K)
=A(\mathbf R)+\operatorname{inv}(\pi)$, proving \eqref{eq:LHit_comb}
for $\beta\ne0$.

For $\beta=0$, use \eqref{eq:rank_sum_u}, proved in
Corollary~\ref{cor:finite_field_rank_sum} in
Appendix~\ref{sec:extraction_proof}.  Together with
Definition~\ref{def:pal_hit_algebraic} and \eqref{eq:hook_zero_hit}
with $M=m$ and $B=\lambda$, this gives
\[
 \overline H^m_{0,n}(\lambda;q)
 =\sum_{d=0}^m(-1)^d[m-d]_q!\rho_d(\lambda;q)
 =\sum_{\substack{\sigma\in S_m\\\sigma\cap\lambda=\varnothing}}
       q^{\operatorname{inv}(\sigma)}.
\]
For these OLRRPs every cell has $n(c)=0$, so
Definition~\ref{def:stat} gives
$\operatorname{stat}(\sigma,\mathcal K)=\operatorname{inv}(\sigma)$.
This proves \eqref{eq:LHit_comb} for the empty ordered type without
a bounce-number restriction.
\end{proof}

\begin{theorem}[Palindromicity and center]\label{thm:palindromicity}
\label{thm:palindromicity_b3}\label{thm:single_link_palindromicity}
Let $n\geq1$, $m\geq0$, and suppose that
\begin{equation*}
 \lambda\subseteq\delta_n,\qquad \lambda\subseteq m\times m.
\end{equation*}
Consider either an ordered type $\beta=[a,b]$ with $a,b\geq0$ and
$b(\lambda)\leq3$, or a single-link type $\beta=[0^{j-1},1]$ with
$j\geq1$ and no bounce-number restriction.  Set
\begin{equation*}
 c_\beta=
 \begin{cases}
 \displaystyle\binom{a+b}{2}+b(a+n-1),&\beta=[a,b],\\[1mm]
 (j-1)(n-1),&\beta=[0^{j-1},1],
 \end{cases}
 \qquad
 D_{m,\beta}(\lambda)=|\lambda|+\binom m2-m|\beta|+c_\beta.
\end{equation*}
The two expressions for $c_\beta$ agree on their common types
$\beta=[1]$ and $\beta=[0,1]$.
Then
\begin{equation}\label{eq:Hbar_palindromicity}
 \overline H^m_{\beta,n}(\lambda;q)
 =q^{D_{m,\beta}(\lambda)}
       \overline H^m_{\beta,n}(\lambda;q^{-1}),
\end{equation}
so its center is $D_{m,\beta}(\lambda)/2$.
\end{theorem}

Example~\ref{ex:small_lrp} shows that the linked $q$-rook
polynomial $r_{\alpha,n}(\lambda;q)$ need not be palindromic.
In contrast, the hit transform $\overline H^m_{\beta,n}(\lambda;q)$
is palindromic under the hypotheses of the theorem.

\begin{proof}
Put $D=D_{m,\beta}(\lambda)$.
The case $|\beta|>m$ is zero, so assume $|\beta|\leq m$ and put $M=m-|\beta|$.
We first establish transpose invariance and explain the bijection
that will prove the theorem.

Since transposing $\lambda$ reverses the vertex labels of
$G_\lambda$, \cite[Corollary~2.8]{SW} gives
$X_{\lambda'}(\mathbf x;q)=X_\lambda(\mathbf x;q)$.
The Hall--Littlewood polynomials $P_\mu(\mathbf x;q^{-1})$ form a
basis over $\mathbb Q(q)$, and $\alpha\mapsto\mu(\alpha)$ is injective.
Comparing coefficients in the KLY expansion
\eqref{eq:KLY_expansion} for $\lambda$ and $\lambda'$, and using
$|\lambda'|=|\lambda|$ to cancel the common nonzero factor
$q^{n(\mu(\alpha))-\binom n2+|\lambda|}V_{\mu(\alpha)}(q^{-1})$, gives
\[
 r_{\alpha,n}(\lambda';q)=r_{\alpha,n}(\lambda;q),\qquad
 u_{\alpha,n}(\lambda';q)=u_{\alpha,n}(\lambda;q).
\]
By the algebraic definition of the palindromic linked $q$-hit number,
\[
 \overline H^m_{\beta,n}(\lambda';q)
 =\overline H^m_{\beta,n}(\lambda;q).
\]
We will prove the theorem by summing the weights of paired placements
to obtain
\[
 \overline H^m_{\beta,n}(\lambda;q)
 =q^D\overline H^m_{\beta,n}(\lambda';q^{-1})
 =q^D\overline H^m_{\beta,n}(\lambda;q^{-1}).
\]
By the combinatorial interpretation in Theorem~\ref{thm:bounce3},
it therefore suffices to construct a bijection
\[
 \Phi_\lambda:\operatorname{OLRRP}_m(\lambda,\beta)
 \longrightarrow\operatorname{OLRRP}_m(\lambda',\beta)
\]
such that
\[
 \operatorname{stat}(\sigma,\mathcal K)
 +\operatorname{stat}\bigl(\Phi_\lambda(\sigma,\mathcal K)\bigr)=D.
\]

\smallskip
\noindent\emph{Definition of the bijection.}
Let $(\sigma,\mathcal K)$ be an OLRRP of ordered type $\beta$, put
$R=\sigma\cap\lambda$, and write
$R=R_1\sqcup\cdots\sqcup R_\ell$ for the decomposition specified by
$\mathcal K$.  Delete the rows and columns of $R$ from the containing
square.  The surviving cells of $\lambda$ form a Ferrers board $B_R$.
Reading the remaining rows from top to bottom, record each rook
column by its rank in the increasing list of remaining columns.
This gives a permutation $\pi\in S_M$ with $\pi\cap B_R=\varnothing$.

First define transposition on cells by
$T(i,j)=(n+1-j,n+1-i)$ and on OLRRPs by
\[
 \begin{aligned}
 T:\operatorname{OLRRP}_m(\lambda,\beta)
   &\longrightarrow\operatorname{OLRRP}_m(\lambda',\beta),\\
 (\sigma,\mathcal K)&\longmapsto(T\sigma,\mathcal K'),
 \end{aligned}
\]
where $T\sigma=\{T(r):r\in\sigma\}$ and
$\mathcal K'(T(r))=\mathcal K(r)$ for $r\in R$.

To define the second map, let $B$ be a Ferrers board with row lengths
$L_1\geq\cdots\geq L_M$ for which there exists
$\pi\in S_M$ with $\pi\cap B=\varnothing$.
For such a permutation, let $j_h$ be the rank of its $h$th entry
among the unused columns greater than $L_h$, and put
$c_h=M-h+1-L_h$.  Define $C_B$ by replacing these ranks with
\[
 j_h'=c_h+1-j_h,
\]
and reconstructing a permutation successively for $h=1,\ldots,M$,
choosing the $j_h'$th unused column greater than $L_h$.
For $M=0$, use the empty permutation.
Now define
\[
 \begin{aligned}
 \mathcal C_\lambda:\operatorname{OLRRP}_m(\lambda,\beta)
   &\longrightarrow\operatorname{OLRRP}_m(\lambda,\beta),\\
 (\sigma,\mathcal K)&\longmapsto
       \bigl(R\sqcup C_{B_R}(\pi),\mathcal K\bigr),
 \end{aligned}
\]
where $C_{B_R}(\pi)$ is placed in the remaining rows and columns.

The desired map is the composition
\[
 \Phi_\lambda=\mathcal C_{\lambda'}\circ T,\qquad
 \Phi_\lambda(\sigma,\mathcal K)=(\sigma',\mathcal K').
\]
In particular, $\sigma'$ retains $TR$ and has remaining permutation
\[
 \pi'=C_{B_R'}(\pi^{-1}).
\]

At step $h$, all previously chosen columns exceed $L_h$, so exactly
$c_h=M-h+1-L_h$ unused allowed columns remain, independently of
earlier choices.  Thus reversing the ranks twice restores the
permutation, giving $\mathcal C_\lambda^2=\mathrm{id}$.
Since $T^2=\mathrm{id}$ as well, $\Phi_\lambda$ is a bijection
with inverse $T\circ\mathcal C_{\lambda'}$.

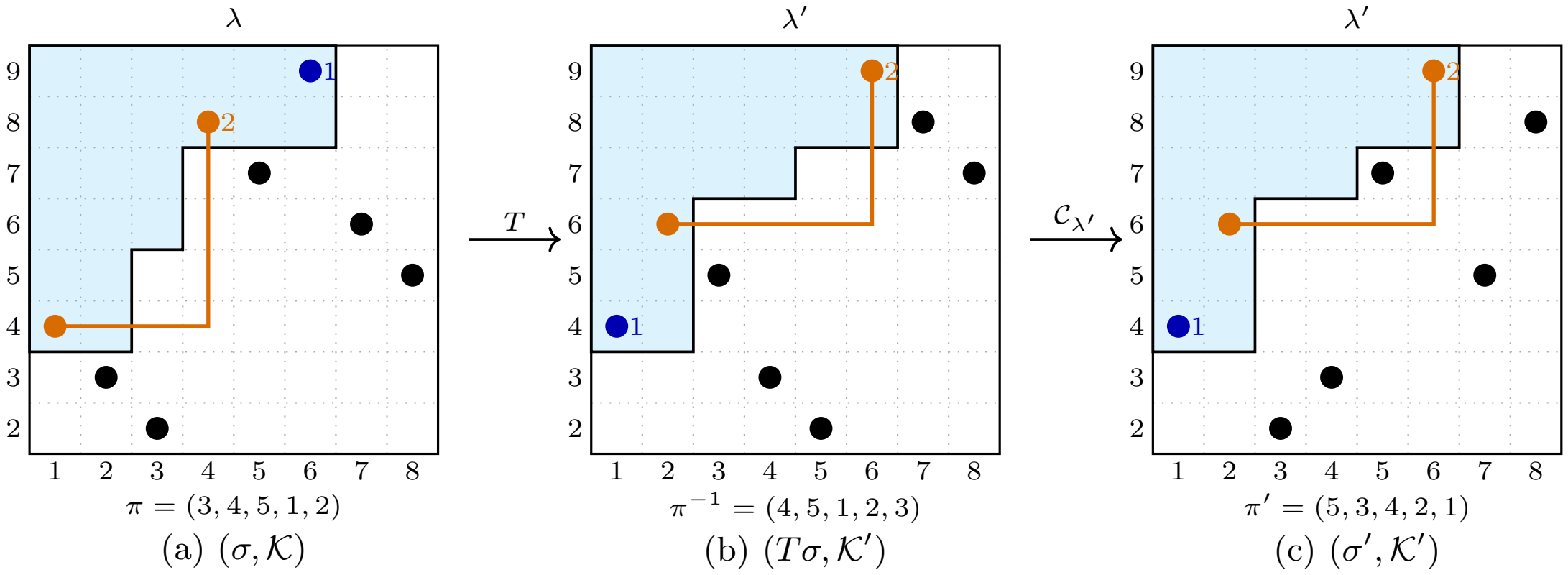
\begin{figure}[htbp]
\centering
\begin{tikzpicture}[x=.47cm,y=.47cm,
  every node/.style={font=\scriptsize},
  palother/.style={circle,fill=black,inner sep=0pt,minimum size=6pt},
  palone/.style={circle,fill=blue!70!black,inner sep=0pt,minimum size=6pt},
  paltwo/.style={circle,fill=orange!85!black,inner sep=0pt,minimum size=6pt}]
\begin{scope}[shift={(0,0)}]
\node[font=\small] at (4,-.9) {(a) $(\sigma,\mathcal K)$};
\node at (4,9.55) {$ \lambda $};
\fill[cyan!12] (0,3)--(2,3)--(2,5)--(3,5)--(3,7)--(6,7)--(6,9)--(0,9) -- cycle;
\foreach \i in {0,...,8} \draw[dotted,gray!65] (\i,1)--(\i,9);
\foreach \j in {1,...,9} \draw[dotted,gray!65] (0,\j)--(8,\j);
\draw[line width=.6pt] (0,1) rectangle (8,9);
\draw[line width=.7pt] (0,3)--(2,3)--(2,5)--(3,5)--(3,7)--(6,7)--(6,9)--(0,9) -- cycle;
\foreach \i in {1,...,8} \node[below,inner sep=2pt] at (\i-.5,1) {\i};
\foreach \j in {2,...,9} \node[left,inner sep=2pt] at (0,\j-.5) {\j};
\node[palother] at (4.5,6.5) {};
\node[palother] at (6.5,5.5) {};
\node[palother] at (7.5,4.5) {};
\node[palother] at (1.5,2.5) {};
\node[palother] at (2.5,1.5) {};
\draw[orange!85!black,line width=1pt] (0.5,3.5)--(3.5,3.5)--(3.5,7.5);
\node[palone] at (5.5,8.5) {};
\node[right,inner sep=3pt,text=blue!70!black] at (5.5,8.5) {$1$};
\node[paltwo] at (0.5,3.5) {};
\node[paltwo] at (3.5,7.5) {};
\node[right,inner sep=3pt,text=orange!85!black] at (3.5,7.5) {$2$};
\node at (4,-.05) {$ \pi=(3,4,5,1,2) $};
\end{scope}
\draw[->,line width=.7pt] (8.6,5.2)--node[above,inner sep=2pt] {$T$}(10.4,5.2);
\begin{scope}[shift={(11,0)}]
\node[font=\small] at (4,-.9) {(b) $(T\sigma,\mathcal K')$};
\node at (4,9.55) {$ \lambda' $};
\fill[cyan!12] (0,3)--(2,3)--(2,6)--(4,6)--(4,7)--(6,7)--(6,9)--(0,9) -- cycle;
\foreach \i in {0,...,8} \draw[dotted,gray!65] (\i,1)--(\i,9);
\foreach \j in {1,...,9} \draw[dotted,gray!65] (0,\j)--(8,\j);
\draw[line width=.6pt] (0,1) rectangle (8,9);
\draw[line width=.7pt] (0,3)--(2,3)--(2,6)--(4,6)--(4,7)--(6,7)--(6,9)--(0,9) -- cycle;
\foreach \i in {1,...,8} \node[below,inner sep=2pt] at (\i-.5,1) {\i};
\foreach \j in {2,...,9} \node[left,inner sep=2pt] at (0,\j-.5) {\j};
\node[palother] at (2.5,4.5) {};
\node[palother] at (3.5,2.5) {};
\node[palother] at (4.5,1.5) {};
\node[palother] at (6.5,7.5) {};
\node[palother] at (7.5,6.5) {};
\draw[orange!85!black,line width=1pt] (1.5,5.5)--(5.5,5.5)--(5.5,8.5);
\node[palone] at (0.5,3.5) {};
\node[right,inner sep=3pt,text=blue!70!black] at (0.5,3.5) {$1$};
\node[paltwo] at (1.5,5.5) {};
\node[paltwo] at (5.5,8.5) {};
\node[right,inner sep=3pt,text=orange!85!black] at (5.5,8.5) {$2$};
\node at (4,-.05) {$ \pi^{-1}=(4,5,1,2,3) $};
\end{scope}
\draw[->,line width=.7pt] (19.6,5.2)--node[above,inner sep=2pt] {$\mathcal C_{\lambda'}$}(21.4,5.2);
\begin{scope}[shift={(22,0)}]
\node[font=\small] at (4,-.9) {(c) $(\sigma',\mathcal K')$};
\node at (4,9.55) {$ \lambda' $};
\fill[cyan!12] (0,3)--(2,3)--(2,6)--(4,6)--(4,7)--(6,7)--(6,9)--(0,9) -- cycle;
\foreach \i in {0,...,8} \draw[dotted,gray!65] (\i,1)--(\i,9);
\foreach \j in {1,...,9} \draw[dotted,gray!65] (0,\j)--(8,\j);
\draw[line width=.6pt] (0,1) rectangle (8,9);
\draw[line width=.7pt] (0,3)--(2,3)--(2,6)--(4,6)--(4,7)--(6,7)--(6,9)--(0,9) -- cycle;
\foreach \i in {1,...,8} \node[below,inner sep=2pt] at (\i-.5,1) {\i};
\foreach \j in {2,...,9} \node[left,inner sep=2pt] at (0,\j-.5) {\j};
\node[palother] at (7.5,7.5) {};
\node[palother] at (4.5,6.5) {};
\node[palother] at (6.5,4.5) {};
\node[palother] at (3.5,2.5) {};
\node[palother] at (2.5,1.5) {};
\draw[orange!85!black,line width=1pt] (1.5,5.5)--(5.5,5.5)--(5.5,8.5);
\node[palone] at (0.5,3.5) {};
\node[right,inner sep=3pt,text=blue!70!black] at (0.5,3.5) {$1$};
\node[paltwo] at (1.5,5.5) {};
\node[paltwo] at (5.5,8.5) {};
\node[right,inner sep=3pt,text=orange!85!black] at (5.5,8.5) {$2$};
\node at (4,-.05) {$ \pi'=(5,3,4,2,1) $};
\end{scope}
\end{tikzpicture}
\caption{The map $\Phi_\lambda$ for $n=9$, $m=8$, and ordered type $[1,1]$.
The shaded boards are $\lambda=(6,6,3,3,2,2)$ in (a) and
$\lambda'=(6,6,4,2,2,2)$ in (b) and (c).
Blue and orange rooks have ordering labels $1$ and $2$, respectively;
black rooks form the remaining permutation displayed below each panel.
The arrows are $T$ and $\mathcal C_{\lambda'}$, respectively.
The second changes only the black rooks, keeping the colored linked
rooks and their ordering labels fixed.}
\label{fig:palindromicity_map}
\end{figure}

\smallskip
\noindent\emph{Verification of the weights.}
As in \eqref{eq:fixed_ordered_part}, let $A_\lambda(R,\mathcal K)$
count the unoccupied cells of $\lambda$ with $n(c)>0$ counted by
$\operatorname{stat}(\sigma,\mathcal K)$.  Then
\begin{equation}\label{eq:pal_stat_split}
 \operatorname{stat}(\sigma,\mathcal K)
 =A_\lambda(R,\mathcal K)+\operatorname{inv}(\pi).
\end{equation}

For $\pi\in S_M$ with $\pi\cap B=\varnothing$, one has
$\pi_k>L_k\geq L_h$ for $k<h$, and $\pi_h>L_h$.
Thus every value in $\{1,\ldots,L_h\}$ occurs after position $h$.
By the definition of $j_h$,
\[
 \#\{k>h:\pi_k<\pi_h\}
 =L_h+\#\{k>h:L_h<\pi_k<\pi_h\}
 =L_h+j_h-1.
\]
The $h$th entry of $C_B(\pi)$ is chosen with rank
$j_h'=c_h+1-j_h$ among the unused columns greater than $L_h$, so
\[
 \#\{k>h:(C_B\pi)_k<(C_B\pi)_h\}
 =L_h+j_h'-1=L_h+c_h-j_h.
\]
Summing these two identities over $h$ and substituting
$c_h=M-h+1-L_h$ gives
\[
 \begin{aligned}
 \operatorname{inv}(\pi)+\operatorname{inv}(C_B\pi)
 &=\sum_{h=1}^M\bigl((L_h+j_h-1)+(L_h+c_h-j_h)\bigr)\\
 &=\sum_{h=1}^M(L_h+M-h)
 =|B|+\binom M2.
 \end{aligned}
\]
Equivalently,
\begin{equation}\label{eq:pal_completion_complement}
 \operatorname{inv}(C_B\pi)
 =|B|+\binom M2-\operatorname{inv}(\pi).
\end{equation}
Since $\pi'=C_{B_R'}(\pi^{-1})$, applying
\eqref{eq:pal_completion_complement} to $\pi^{-1}$ and using
$\operatorname{inv}(\pi^{-1})=\operatorname{inv}(\pi)$ and
$|B_R'|=|B_R|$ gives
\[
 \operatorname{inv}(\pi)+\operatorname{inv}(\pi')
 =|B_R|+\binom M2.
\]

It remains to show that
\begin{equation}\label{eq:pal_ordered_complement}
 A_\lambda(R,\mathcal K)+A_{\lambda'}(TR,\mathcal K')
 =|\lambda|-|B_R|-|\beta|+c_\beta-\binom{|\beta|}{2}.
\end{equation}

The map $\mathcal C_{\lambda'}$ fixes $(TR,\mathcal K')$, so only
transposition affects the two $A$ terms.  The cells of $\lambda$
with $n(c)=0$ are precisely those in $B_R$, and $R$ contains
$|\beta|$ rooks.  Hence there are
\[
 |\lambda|-|B_R|-|\beta|
\]
unoccupied cells $c\in\lambda$ with $n(c)>0$.  We compare whether
$c$ is counted by $A_\lambda(R,\mathcal K)$ and whether $T(c)$ is
counted by $A_{\lambda'}(TR,\mathcal K')$.

The ordering labels are unchanged under $T$, so $c$ and $T(c)$
have the same value of $n(c)$.  Suppose first that exactly one
rook of $R_{n(c)}$ attacks $c$.  Definition~\ref{def:stat} gives
the following counts; the rank $1$ rook after transposition is
the transpose of the last rook before transposition.
\begin{center}
\small
\renewcommand{\arraystretch}{1.1}
\begin{tabular}{@{}lcc@{}}
\hline
Position of $c$ &
\shortstack{Counted in\\$A_\lambda(R,\mathcal K)$} &
\shortstack{Counted in\\$A_{\lambda'}(TR,\mathcal K')$}\\
\hline
Right of the rook & $1$ & $0$\\
Left of the rank $1$ rook & $0$ & $1$\\
Left of a rook of rank greater than $1$ & $1$ & $1$\\
Below the rook & $0$ & $1$\\
Above the last rook & $1$ & $0$\\
Above a rook other than the last & $1$ & $1$\\
\hline
\end{tabular}
\end{center}
For example, a cell to the left of a rook of rank greater than $1$
is counted before transposition.  Its transpose lies above the
transposed rook, so it is counted after transposition as well.

If two rooks of $R_{n(c)}$ attack $c$, write the vertices of this
linked rook as $a_0<\cdots<a_j$ and put $c=(a_{r-1},a_p)$.
Since $c\in\lambda\subseteq\delta_n$ and $c$ is unoccupied,
one has $r<p$.  Thus the row rook has rank $p>1$ and lies to the
right of $c$, while the column rook has rank $r<j$ and lies below
$c$.  Both $A$ terms count the corresponding cell once.  Each
statistic counts a cell at most once, even when several of its
conditions hold.

Consequently, every unoccupied cell with $n(c)>0$ is counted at
least once in the sum of the two $A$ terms.  It is counted twice
exactly when it lies to the left of a rook of $R_{n(c)}$ other than
its rank $1$ rook, or above a rook of $R_{n(c)}$ other than its
last rook.  If both conditions hold, the additional count is
still one.  Thus, after counting all $|\lambda|-|B_R|-|\beta|$
cells once, we must add the size of the union of these two sets.
To prove \eqref{eq:pal_ordered_complement}, it remains to show
that this union has size $c_\beta-\binom{|\beta|}{2}$.

For a single linked rook on $a_0<\cdots<a_j$, the cells to the
left of rooks other than the rank $1$ rook number
$\sum_{r=1}^{j-1}(a_r-1)$, and those above rooks other than the
last rook number $\sum_{r=1}^{j-1}(n-a_r)$.
All these cells lie in $\lambda$ because $\lambda$ is a partition.
Their intersection consists of the $\binom j2$ cells
\[
 (a_{r-1},a_p),\qquad 1\leq r<p\leq j.
\]
There are no other labels, so their union has size
\[
 \sum_{r=1}^{j-1}\bigl((a_r-1)+(n-a_r)\bigr)-\binom j2
 =(j-1)(n-1)-\binom j2
 =c_\beta-\binom{|\beta|}{2}.
\]
This proves \eqref{eq:pal_ordered_complement} for a single linked
rook of arbitrary length.

For $\beta=[a,b]$, the rank $1$ rook of a length-$1$ linked rook
is also its last rook, so it contributes no cells to this union.
For a length-$2$ linked rook
\[
 R_i=\{(a_0,u),(u,a_2)\},
\]
the cells to the left of its rank $2$ rook number $u-1$, and those
above its rank $1$ rook number $n-u$.  The two sets meet only at
$(a_0,a_2)$, so their union has size
\[
 (u-1)+(n-u)-1=n-2.
\]
Only cells with $n(c)=i$ are counted for $R_i$; any cell attacked
by a linked rook with a larger label must therefore be excluded.  Since the ordered lengths are weakly
increasing, all such linked rooks have length $2$.

Write one of them as
\[
 R_s=\{(v_0,v_1),(v_1,v_2)\},\qquad s>i.
\]
Nonattacking implies $u\notin\{v_0,v_1,v_2\}$, and
$b(\lambda)\leq3$ forces $v_0<u<v_2$.
Indeed, because $\lambda$ is a partition, $u<v_0$ implies
$(u,v_1)\in\lambda$, giving a length-$3$ linked rook on
$a_0,u,v_1,v_2$; similarly, $u>v_2$ implies $(v_2,a_2)\in\lambda$,
giving one on $v_0,v_1,v_2,a_2$.  Either would give an independent
set of size $4$, contrary to $b(\lambda)\leq3$ and the equality
between the maximum independent-set size and the bounce number
recalled in Section~\ref{sec:kly_expansion}.

On row $a_2$, the excluded cells have columns in $\{v_0,v_1\}$
less than $u$; in column $a_0$, they have rows in $\{v_1,v_2\}$
greater than $u$.  Their number is therefore
\[
 \begin{aligned}
 &\#\{v\in\{v_0,v_1\}:v<u\}
  +\#\{v\in\{v_1,v_2\}:v>u\}\\
 &\qquad=
 \begin{cases}
  1+2=3,&u<v_1,\\
  2+1=3,&v_1<u.
 \end{cases}
 \end{aligned}
\]
Exclusions from different larger labels do not overlap: their
columns on row $a_2$ and their rows in column $a_0$ are distinct,
and no later rook can attack the intersection $(a_0,a_2)$.
Each pair of length-$2$ linked rooks therefore removes three cells
from the count for the smaller label.  Summing over all $b$ such
linked rooks gives
\[
 b(n-2)-3\binom b2
 =c_{[a,b]}-\binom{a+2b}{2},
\]
which proves \eqref{eq:pal_ordered_complement} for $\beta=[a,b]$.
For the empty ordered type, $R=\varnothing$ and $B_R=\lambda$,
so both sides of \eqref{eq:pal_ordered_complement} are zero.

Combining \eqref{eq:pal_stat_split}--\eqref{eq:pal_ordered_complement}
for the input and output gives
\begin{align*}
 &\operatorname{stat}(\sigma,\mathcal K)
 +\operatorname{stat}\bigl(\Phi_\lambda(\sigma,\mathcal K)\bigr)\\
 &\quad=\left(|\lambda|-|B_R|-|\beta|+c_\beta-\binom{|\beta|}{2}\right)
       +\left(|B_R|+\binom{m-|\beta|}{2}\right)\\
 &\quad=|\lambda|+\binom m2-m|\beta|+c_\beta=D.
\end{align*}
This is the required identity, so the argument at the beginning
of the proof establishes \eqref{eq:Hbar_palindromicity}.
If the least and greatest exponents of a nonzero polynomial are
$l$ and $h$, this identity gives $l+h=D$, and hence the stated center.
\end{proof}

\begin{conjecture}[Unimodality]\label{conj:LHit_unimodality}
Under the hypotheses of Theorem~\ref{thm:palindromicity},
$\overline H^m_{\beta,n}(\lambda;q)$ is unimodal in $q$.
\end{conjecture}

\begin{remark}\label{rem:outside_containment}
If $\lambda\not\subseteq m\times m$, coefficientwise nonnegativity,
palindromicity, and unimodality can each fail, even when
$b(\lambda)\leq3$.  For example,
\begin{align*}
 \overline H^2_{[1],4}((3,2);q)&=-q-q^2-q^3,\\
 \overline H^2_{[2],5}((3,2,1);q)&=1+4q+6q^2+3q^3,\\
 \overline H^3_{[1],6}((5,1);q)&=q+q^2+q^4+q^5.
\end{align*}
The first polynomial has negative coefficients, the second is not
palindromic, and the third is nonnegative and palindromic but not
unimodal.

\end{remark}

\section{$e$-expansion}\label{sec:e_expansion}

We give the hook expansion and the structural expansion for
$b(\lambda)\leq3$.  In both formulas, $\lambda$ is contained in the
square used by the hit numbers.  The proofs use independent-set
deletion and the linked-hit relations.

\subsection{Palindromic linked-hit expansions}

\begin{theorem}[Palindromic linked-hit $e$-expansions]
\label{thm:e-expansion}\label{thm:hook-expansion}
Let $\lambda\subseteq\delta_n$.
\begin{enumerate}
\item Suppose $n\geq3$, $1\leq k\leq n-2$, and
$\lambda\subseteq(n-2)\times(n-2)$.  Then
\begin{align}
 [e_{n-k,1^k}]X_\lambda(\mathbf x;q)
 ={}&q^{n-2-|\lambda|}\Bigl(
 q[n-k-1]_q\overline H^{n-2}_{[0^{k-1},1],n}(\lambda;q)\nonumber\\
 &\hspace{25mm}
 +[n-k]_q\overline H^{n-2}_{[0^k,1],n}(\lambda;q)\Bigr).
 \label{eq:hook_expansion_q}
\end{align}

\item Suppose $n\geq1$,
\[
 n-r-s\geq r\geq s\geq0,\qquad m:=n-r-1,
\]
and assume $b(\lambda)\leq3$ and $\lambda\subseteq m\times m$.
If $r>s$, then
\begin{align}
 &[e_{n-r-s,r,s}]X_{\lambda}(\mathbf x;q)\nonumber\\
 ={}&q^{-|\lambda|+(r+1)(n-r-1)-rs+\binom{s}{2}}
 [n-2r-s]_{q^{-1}}
 \overline H^{m}_{[r-s,s],n}(\lambda;q)\nonumber\\
 &+q^{-|\lambda|+n(r+1)-3\binom{r+1}{2}-s-1}
 [n-r-2s]_{q^{-1}}
 \overline H^{m}_{[0,r],n}(\lambda;q)\nonumber\\
 &+\sum_{\substack{a\geq0,\ b\geq s\\a+b<r,\ r+s\leq a+2b}}
 (-1)^{r-a-b}
 q^{-|\lambda|+n(r+1)-3r-s-1+a(a+1)+2ab
       +3\binom{b+1}{2}-r(2a+3b)}\nonumber\\[-1mm]
 &\qquad\times[n-r-2s]_{q^{-1}}[n-2r-s]_{q^{-1}}
 \frac{[n-a-2b-s-1]_{q^{-1}}!}{[n-r-s-b]_{q^{-1}}!}\nonumber\\[-1mm]
 &\qquad\times
 \frac{[r-s]_q[r-b-1]_q![b-s-1]_q!}
 {[r-a-b]_q![a]_q![r-a-b-1]_q![a+2b-r-s]_q!}
 \overline H^{m}_{[a,b],n}(\lambda;q).
 \label{eq:e_expansion_main}
\end{align}
If $r=s$, then
\begin{equation*}
 [e_{n-2r,r,r}]X_{\lambda}(\mathbf x;q)
 =q^{-|\lambda|+(r+1)(n-r-1)-\binom{r+1}{2}}
 [n-3r]_{q^{-1}}
 \overline H^{n-r-1}_{[0,r],n}(\lambda;q).
\end{equation*}
\end{enumerate}
Both expansions are co-palindromic.
\end{theorem}

After multiplication by $q^{|\lambda|}$, the coefficients of the
hit numbers in part (2) belong to $\mathbb Z[q]$, as follows by
expressing the factorial quotients in terms of $q$-binomial
coefficients.

\begin{remark}\label{rem:expansion_positivity}
Under the square-containment assumptions of the theorem, part (1) gives
\[
 [e_{n-k,1^k}]X_\lambda(\mathbf x;q)\in\mathbb N[q]
 \qquad(1\leq k\leq n-2).
\]
Part (2) also gives
\[
 [e_{n-r-s,r,s}]X_\lambda(\mathbf x;q)\in\mathbb N[q]
 \qquad(r=s\text{ or }r=s+1),
\]
since the expansion has no negative signs in these cases.
This recovers Wang's positivity results
\cite[Theorems~3.9 and~3.10]{Wang2026InverseKostka}
under the additional square-containment assumption.
Because of the alternating signs, positivity is not immediate
from the formula in part (2).
\end{remark}

\begin{example}[Coefficient of $e_{n-2,2}$]\label{ex:e_n-2_2}
Assume $n\geq6$, $b(\lambda)\leq3$, and
$\lambda\subseteq(n-3)\times(n-3)$.  Put $m=n-3$.
For $r=2,s=0$, the sum in \eqref{eq:e_expansion_main} contains
only $(a,b)=(0,1)$, so
\begin{align*}
 q^{|\lambda|}[e_{n-2,2}]X_\lambda(\mathbf x;q)
 ={}&q^{2n-4}[n-4]_q\overline H^m_{[2],n}(\lambda;q)\nonumber\\
 &+q^{2n-7}[n-2]_q\overline H^m_{[0,2],n}(\lambda;q)\nonumber\\
 &-q^{n-2}[2]_q[n-2]_q[n-4]_q
                     \overline H^m_{[0,1],n}(\lambda;q).
\end{align*}
\end{example}

\subsection{Independent-set deletion and elementary coefficients}
\label{sec:elementary_coefficient_recursions}

In this section, we introduce a recursion obtained by deleting
independent sets from the graph $G_\lambda$.  We explain how to use it to
calculate elementary coefficients of $X_\lambda$ from known ones,
first for hook coefficients and then for the case $b(\lambda)\leq3$.

A subset $I\subseteq[n]$ is an \emph{independent set} in the
graph $G_\lambda$ if no two distinct vertices of $I$ are adjacent.
Let $\mathcal I_j(G_\lambda)$ be the collection of independent sets
of size $j$.  For $I\subseteq[n]$, let $\lambda_I$ denote the board
of $G_\lambda-I$ after the remaining vertices are relabelled in
increasing order.  Put
\begin{equation*}
 \operatorname{asc}_{G_\lambda}(I)
 :=\#\{(u,v):u<v,\ \{u,v\}\in E(G_\lambda),\ u\in I,\ v\notin I\}.
\end{equation*}

We use $h_j^\perp$ for the adjoint of multiplication by $h_j$
with respect to the Hall inner product.

\begin{proposition}[Hwang {\cite[Theorem~4.14]{Hwang2023}}]\label{prop:q_hperp_deletion}
For $\lambda\subseteq\delta_n$ and $0\leq j\leq n$,
\begin{equation}\label{eq:normalized_q_hperp_deletion}
 h_j^\perp X_\lambda
 =\sum_{I\in\mathcal I_j(G_\lambda)}q^{\operatorname{asc}_{G_\lambda}(I)}X_{\lambda_I}.
\end{equation}
\end{proposition}

\begin{proof}
For completeness, we give a short proof.
Write $G=G_\lambda$ and order two alphabets with $\mathbf x$
before $\mathbf y$.  Separating the vertices by the alphabet
of their colors gives
\[
 X_G(\mathbf x+\mathbf y;q)
 =\sum_{S\subseteq[n]}q^{\operatorname{asc}_G(S)}
       X_{G[S]}(\mathbf x;q)X_{G-S}(\mathbf y;q).
\]
An edge between the two sets is an ascent precisely when its
smaller endpoint is in $S$.  Taking the Hall inner product in
$\mathbf x$ with $h_j(\mathbf x)$ selects $|S|=j$, and
\[
 \bigl\langle X_{G[S]}(\mathbf x;q),h_j(\mathbf x)\bigr\rangle_{\mathbf x}
 =[m_{(j)}]X_{G[S]}(\mathbf x;q)
 =\mathbf1_{\{S\in\mathcal I_j(G)\}}.
\]
For $|S|=j$, this pairing counts proper colorings of $G[S]$
using one fixed color.  On the left of the first displayed identity,
the Hall-inner-product coproduct rule gives $h_j^\perp X_G(\mathbf y;q)$.
Increasing relabelling of the remaining vertices gives
\eqref{eq:normalized_q_hperp_deletion}.
\end{proof}

For elementary products, we have
\begin{equation}\label{eq:elementary_hperp_positions}
 h_j^\perp\prod_{i=1}^{\ell}e_{\eta_i}
 =\sum_{\substack{A\subseteq[\ell]\\|A|=j}}
      \prod_{i=1}^{\ell}e_{\eta_i-\mathbf1_{i\in A}},\qquad e_0=1.
\end{equation}
Positions with equal parts are counted separately.

\subsubsection{Hook coefficients}\label{sec:hook_coefficient_recovery}

Assume $n\geq3$ and $\lambda\subseteq(n-2)\times(n-2)$.
For $1\leq k\leq n-3$, set $j=k+1$ in
\eqref{eq:normalized_q_hperp_deletion} and take the coefficient
of $e_{n-k-1}$ on both sides.  By
\eqref{eq:elementary_hperp_positions},
\begin{align}
 &[e_{n-k,1^k}]X_\lambda+[e_{n-k-1,1^{k+1}}]X_\lambda\nonumber\\*
 &\qquad=\sum_{I\in\mathcal I_{k+1}(G_\lambda)}q^{\operatorname{asc}_{G_\lambda}(I)}[e_{n-k-1}]X_{\lambda_I}.
 \label{eq:hook_coefficient_deletion}
\end{align}
On the other hand, setting $j=n-1$ in
\eqref{eq:normalized_q_hperp_deletion} and taking the coefficient of $e_1$ gives
\begin{equation}\label{eq:hook_coefficient_initial}
 [e_{2,1^{n-2}}]X_\lambda+n[e_{1^n}]X_\lambda
 =\sum_{I\in\mathcal I_{n-1}(G_\lambda)}q^{\operatorname{asc}_{G_\lambda}(I)}[e_1]X_{\lambda_I}.
\end{equation}
Since the vertices $1,2$ are adjacent, $[e_{1^n}]X_\lambda=0$,
so \eqref{eq:hook_coefficient_initial} determines
$[e_{2,1^{n-2}}]X_\lambda$.
The remaining hook coefficients follow from
\eqref{eq:hook_coefficient_deletion}, for $1\leq k\leq n-3$
in decreasing order of $k$, by subtracting the previously computed
coefficient from the known sum of one-part coefficients on smaller graphs.

\subsubsection{Coefficients when $b(\lambda)\leq3$}
\label{sec:three_part_coefficient_recovery}

Assume $b(\lambda)\leq3$, so only products of at most three
elementary functions occur in $X_\lambda$.
Let $n-r-s\geq r\geq s\geq0$, set $m=n-r-1$, and assume
$\lambda\subseteq m\times m$.
If $n-r-s=r\geq1$, the first $r+1$ vertices form a clique,
so $X_\lambda$ vanishes on $r$ variables.  Since
$e_1,\ldots,e_r$ are algebraically independent in $r$ variables,
$[e_{r,r,s}]X_\lambda=0$.

For $n-r-s>r$ and $s\geq1$, set $j=3$ in
\eqref{eq:normalized_q_hperp_deletion} and take the coefficient
of $e_{n-r-s-1,r-1,s-1}$ on both sides.  By
\eqref{eq:elementary_hperp_positions},
\begin{equation}\label{eq:fixed_three_coefficient}
 [e_{n-r-s,r,s}]X_\lambda
 =\sum_{I\in\mathcal I_3(G_\lambda)}q^{\operatorname{asc}_{G_\lambda}(I)}[e_{n-r-s-1,r-1,s-1}]X_{\lambda_I}.
\end{equation}
For $r\geq2$ and $n>2r$, set $j=2$ and take the coefficient
of $e_{n-r-1,r-1}$.  Solving for $[e_{n-r,r}]X_\lambda$ gives
\begin{align}
 [e_{n-r,r}]X_\lambda
 ={}&\sum_{I\in\mathcal I_2(G_\lambda)}q^{\operatorname{asc}_{G_\lambda}(I)}[e_{n-r-1,r-1}]X_{\lambda_I}\nonumber\\*
 &-(1+\mathbf1_{\{r=2\}})
       [e_{n-r,r-1,1}]X_\lambda\nonumber\\*
 &-[e_{n-r-1,r,1}]X_\lambda.
 \label{eq:fixed_two_coefficient}
\end{align}
The factor $1+\mathbf1_{\{r=2\}}$ counts the two factors $e_1$
when $r=2$; at $n=2r+1$, the last coefficient vanishes by
the boundary case above.

Starting with the known values of $[e_n]X_\lambda$ and the hook
coefficients from Section~\ref{sec:hook_coefficient_recovery},
compute in increasing order of $n$.
Equation~\eqref{eq:fixed_three_coefficient} first determines
$[e_{n-r-s,r,s}]X_\lambda$ from coefficients on smaller graphs.
Subtracting the resulting terms from the sum in
\eqref{eq:fixed_two_coefficient} then determines $[e_{n-r,r}]X_\lambda$.

\noindent\begin{minipage}{\linewidth}
\begin{example}\label{ex:recursive_e_coefficient}
Let $n=8$, $b(\lambda)\leq3$, and $\lambda\subseteq5\times5$.
First, \eqref{eq:fixed_three_coefficient} gives
\begin{align*}
 [e_{6,1,1}]X_\lambda
 &=\sum_{I\in\mathcal I_3(G_\lambda)}q^{\operatorname{asc}_{G_\lambda}(I)}[e_5]X_{\lambda_I},\\*
 [e_{5,2,1}]X_\lambda
 &=\sum_{I\in\mathcal I_3(G_\lambda)}q^{\operatorname{asc}_{G_\lambda}(I)}[e_{4,1}]X_{\lambda_I}.
\end{align*}
Then \eqref{eq:fixed_two_coefficient} gives
\[
 \begin{aligned}
 [e_{6,2}]X_\lambda
 ={}&\sum_{I\in\mathcal I_2(G_\lambda)}q^{\operatorname{asc}_{G_\lambda}(I)}[e_{5,1}]X_{\lambda_I}\\
 &-2[e_{6,1,1}]X_\lambda-[e_{5,2,1}]X_\lambda.
 \end{aligned}
\]
\end{example}
\end{minipage}\par

For arbitrary $\lambda\subseteq\delta_n$, the same identities
give a recursive procedure for every elementary coefficient once
the elementary expansions on smaller graphs are known.
For $\nu=(\nu_1,\ldots,\nu_\ell)\vdash n$, set $j=\ell$ in
\eqref{eq:normalized_q_hperp_deletion} and take the coefficient of
$e_{\nu_1-1}\cdots e_{\nu_\ell-1}$.
By \eqref{eq:elementary_hperp_positions}, $e_\nu$ is the only
elementary product with at most $\ell$ factors that contributes
to this coefficient, and its contribution has multiplicity $1$.
Starting with $\ell=n$ and decreasing $\ell$ therefore determines
$[e_\nu]X_\lambda$ by subtracting the contributions of coefficients
already computed.
We do not need this general procedure below and omit further details.

\subsection{Relations for the palindromic linked $q$-hit numbers}
\label{sec:expansion_hit_relations}

For $j\geq2$, an independent set $I=\{a_0<\cdots<a_{j-1}\}$
in the graph $G_\lambda$ corresponds to the linked rook
$\{(a_0,a_1),\ldots,(a_{j-2},a_{j-1})\}$ on $\lambda$.
The deletion defining $\lambda_I$ removes all $j$ vertices of
this linked rook.
We derive recursions for $\overline H$ under this independent-set
deletion.  In Section~\ref{sec:e_expansion_proof}, we compare them
with the coefficient recursions of
Section~\ref{sec:elementary_coefficient_recursions} to prove
Theorem~\ref{thm:e-expansion}.
We also give the Hall--Littlewood branching calculations and
the square-size relation needed for this comparison.

\subsubsection{Hall--Littlewood branching}\label{sec:hall_littlewood_branching}

We compare the $P_\rho(\mathbf x;q^{-1})$-coefficients of
$h_j^\perp X_\lambda$ to obtain a coefficient relation for
Propositions~\ref{prop:empty_hit_deletion} and~\ref{prop:hbar_delete_q}.

For any $\mu\vdash n$, use its multiplicities
$m_i=m_i(\mu)=\mu'_i-\mu'_{i+1}$ and write
\begin{equation}\label{eq:general_HL_normalization}
 c_i=\mu'_i,\qquad d=n-\ell(\mu)=n-c_1,\qquad
 \mathcal N_\mu=q^{n(\mu)+d}\prod_{i\geq1}[m_i(\mu)]_{q^{-1}}!.
\end{equation}
The KLY expansion, \eqref{eq:u_nfc}, and the palindromicity of
$X_\lambda$ give
\begin{equation}\label{eq:general_normalized_KLY}
 X_\lambda
 =q^{-|\lambda|}\sum_{\alpha}
       \mathcal N_{\mu(\alpha)}u_{\alpha,n}(\lambda;q)
       P_{\mu(\alpha)}(\mathbf x;q^{-1}).
\end{equation}
For the hit-number deletion relations, put
\begin{equation}\label{eq:q_deletion_weight}
 w_\lambda(I)=\operatorname{asc}_{G_\lambda}(I)+|\lambda|-|\lambda_I|.
\end{equation}
For a type $\alpha$ on $n$ vertices and a type $\gamma$ on
$n-j$ vertices, put $\mu=\mu(\alpha)$ and $\rho=\mu(\gamma)$.
Define $\mathcal N_\rho$ using degree $n-j$ and put
\begin{equation*}
 c^{(j)}_{\alpha,\gamma}
 :=\frac{\mathcal N_\mu}{\mathcal N_\rho}
       [P_\rho]h_j^\perp P_\mu.
\end{equation*}
Here and below the Hall--Littlewood parameter is $q^{-1}$.
The identity $h_j^\perp f(\mathbf x)=[z^j]f(\mathbf x+z)$
and the branching rule
\cite[Chapter~III, (5.5$'$) and (5.14$'$)]{Macdonald1995}
give, when $\mu/\rho$ is a horizontal strip of size $j$,
\[
 [P_\rho]h_j^\perp P_\mu
 =\prod_{\{i:\delta_i=0,\ \delta_{i+1}=1\}}
       (1-q^{\rho'_{i+1}-\rho'_i}),
 \qquad \delta_i=c_i-\rho'_i\in\{0,1\}.
\]
Set $\delta_i=0$ for $i>\mu_1$.  The coefficient is zero
unless $\mu/\rho$ is a horizontal strip of size $j$.
Since
\[
 n(\mu)-n(\rho)=\sum_i\delta_i(c_i-1),\qquad
 d(\mu)-d(\rho)=j-\delta_1,
\]
the normalization gives
\begin{equation}\label{eq:general_strip_weight}
 c^{(j)}_{\alpha,\gamma}
 =q^{\sum_i\delta_i c_i-\delta_1}
   \prod_{\{i:\delta_i=1,\delta_{i+1}=0\}}[m_i]_{q^{-1}}
   \prod_{\{i:\delta_i=0,\delta_{i+1}=1\}}(1-q^{-1}).
\end{equation}
Indeed,
$m_i(\rho)=m_i-\delta_i+\delta_{i+1}$, so the factorial
ratio is $[m_i]_{q^{-1}}$ when $(\delta_i,\delta_{i+1})=(1,0)$.
When $(\delta_i,\delta_{i+1})=(0,1)$, its product with the
branching factor is
$(1-q^{-m_i-1})/[m_i+1]_{q^{-1}}=1-q^{-1}$.
If $\rho'$ is not weakly decreasing, some
$(\delta_i,\delta_{i+1})=(1,0)$ has $m_i=0$, so this product
is zero.  We may therefore sum \eqref{eq:general_strip_weight}
over all $\delta_1,\ldots,\delta_{\mu_1}\in\{0,1\}$ with
$\sum_i\delta_i=j$.

Since
$q^{\operatorname{asc}_{G_\lambda}(I)}q^{-|\lambda_I|}
=q^{-|\lambda|}q^{w_\lambda(I)}$,
substituting \eqref{eq:general_normalized_KLY} into
\eqref{eq:normalized_q_hperp_deletion} and comparing
$P_\rho$-coefficients gives, for a type $\gamma$ on $n-j$ vertices,
\begin{equation}\label{eq:general_u_deletion}
 \sum_{I\in\mathcal I_j(G_\lambda)}q^{w_\lambda(I)}
       u_{\gamma,n-j}(\lambda_I;q)
 =\sum_{\alpha}c^{(j)}_{\alpha,\gamma}
       u_{\alpha,n}(\lambda;q).
\end{equation}

\subsubsection{Independent-set deletion}\label{sec:empty_type_deletion}

\begin{proposition}\label{prop:empty_hit_deletion}
Let $\lambda\subseteq\delta_n$, $2\leq j<n$, and $m\geq0$.
Suppose that $\lambda\subseteq(m+j-1)\times(m+j-1)$.  Then
\begin{align}
 &\sum_{I\in\mathcal I_j(G_\lambda)}q^{w_\lambda(I)}
       \overline H^m_{0,n-j}(\lambda_I;q)\nonumber\\*
 &\quad=q^{n-1}\overline H^{m+j-1}_{[0^{j-2},1],n}(\lambda;q)\nonumber\\*
 &\qquad\quad+(q^{m+j-1}+q^{n-1})\overline H^{m+j-1}_{[0^{j-1},1],n}(\lambda;q)\nonumber\\*
 &\qquad\quad+q^{m+j-1}\overline H^{m+j-1}_{[0^j,1],n}(\lambda;q).
 \label{eq:empty_hit_deletion}
\end{align}
\end{proposition}

\begin{proof}
For each fixed type $\alpha$, put $\mu=\mu(\alpha)$ and sum
\eqref{eq:general_strip_weight} separately over $\delta_1=1$
and $\delta_1=0$.  We then combine the two sums with the signs
and factorials in $\overline H^m_{0,n-j}$.
Put
\[
 S_0=n,\qquad S_h=\sum_{i>h}c_i=S_h(\alpha)\quad(h\geq1),
 \qquad d=S_1.
\]
Write these two sums as $a_j$ and $b_j$, respectively.
Extend $c_i=0$ for $i>\mu_1$.
For $0\leq i\leq \mu_1$, define
\[
 \begin{aligned}
 w_i(z)={}&\sum_{\delta_{i+1},\ldots,\delta_{\mu_1}\in\{0,1\}}
 z^{\sum_{r=i+1}^{\mu_1}\delta_r}
 q^{\sum_{r=i+1}^{\mu_1}\delta_rc_r}\\
 &\quad\times
 \prod_{\substack{i\leq r\leq \mu_1\\\delta_r=0,\ \delta_{r+1}=1}}
       (1-q^{-1})
 \prod_{\substack{i<r\leq \mu_1\\\delta_r=1,\ \delta_{r+1}=0}}
       [m_r]_{q^{-1}},
 \qquad \delta_i=\delta_{\mu_1+1}=0.
 \end{aligned}
\]
For $\delta_1=0$ this is the product in
\eqref{eq:general_strip_weight}.  For $\delta_1=1$, $w_0$
has an additional factor $1-q^{-1}$ at $r=0$ and omits the
factor $q^{-1}$ in \eqref{eq:general_strip_weight}.  Thus
\[
 b_j=[z^j]w_1,\qquad
 (q-1)a_j=[z^j](w_0-w_1).
\]
If $\delta_a=\cdots=\delta_b=1$ and
$\delta_{a-1}=\delta_{b+1}=0$, their factor in $w_i$ is
\[
 z^{b-a+1}q^{c_a+\cdots+c_b}(1-q^{-1})[m_b]_{q^{-1}}
 =z^{b-a+1}q^{c_a+\cdots+c_{b-1}}
       (q^{c_b}-q^{c_{b+1}}).
\]
Set $w_{\mu_1}=w_{\mu_1+1}=1$.  For $0\leq i<\mu_1$, separating
$\delta_{i+1}=0$, $(\delta_{i+1},\delta_{i+2})=(1,0)$, and
$(\delta_{i+1},\delta_{i+2})=(1,1)$ gives
\begin{align*}
 w_i
 &=w_{i+1}+z(q^{c_{i+1}}-q^{c_{i+2}})w_{i+2}
       +zq^{c_{i+1}}(w_{i+1}-w_{i+2})\\*
 &=(1+zq^{c_{i+1}})w_{i+1}-zq^{c_{i+2}}w_{i+2}.
\end{align*}
Consequently
\[
 w_i-zq^{c_{i+1}}w_{i+1}
 =w_{i+1}-zq^{c_{i+2}}w_{i+2}
 =\cdots=1-z.
\]
Repeated substitution in $w_i=1-z+zq^{c_{i+1}}w_{i+1}$ gives
\[
 [z^h]w_i
 =q^{\sum_{r=i+1}^{i+h}c_r}
  -q^{\sum_{r=i+1}^{i+h-1}c_r}
 \qquad(h\geq1).
\]
In particular,
\begin{align*}
 b_j&=q^{d-S_{j+1}}-q^{d-S_j},\nonumber\\*
 a_j&=\frac{q^{n-S_j}-q^{n-S_{j-1}}-b_j}{q-1}.
\end{align*}
Writing these differences as $q$-integers gives
\begin{align*}
 b_j&=(q-1)q^{d-1}
       \bigl([S_j]_{q^{-1}}-[S_{j+1}]_{q^{-1}}\bigr),\\
 a_j&=q^{n-1}
       \bigl([S_{j-1}]_{q^{-1}}-[S_j]_{q^{-1}}\bigr)
       -\frac{b_j}{q-1}.
\end{align*}
Since $[m+j-d]_q+(q-1)^{-1}=q^{m+j-d}/(q-1)$, we obtain
\begin{equation}\label{eq:empty_strip_kernel}
 a_j-[m+j-d]_qb_j
 =q^{n-1}[S_{j-1}]_{q^{-1}}
 -(q^{m+j-1}+q^{n-1})[S_j]_{q^{-1}}+q^{m+j-1}[S_{j+1}]_{q^{-1}}.
\end{equation}

Substituting \eqref{eq:general_u_deletion} into
Definition~\ref{def:pal_hit_algebraic} gives
\[
 \begin{aligned}
 &\sum_{I\in\mathcal I_j(G_\lambda)}q^{w_\lambda(I)}
       \overline H^m_{0,n-j}(\lambda_I;q)\\
 &\quad=\sum_{|\gamma|\leq m}(-1)^{|\gamma|}[m-|\gamma|]_q!
       \sum_\alpha c^{(j)}_{\alpha,\gamma}
       u_{\alpha,n}(\lambda;q).
 \end{aligned}
\]
The board condition $\lambda\subseteq(m+j-1)\times(m+j-1)$ gives
$u_{\alpha,n}(\lambda;q)=0$ for $d>m+j-1$.
For $\mu=\mu(\alpha)$ and $\rho=\mu(\gamma)$,
\[
 |\gamma|=d(\rho)=(n-j)-\ell(\rho)=d-j+\delta_1.
\]
For $j-1\leq d\leq m+j-1$, $\delta_1=1$ contributes
$(-1)^{d-j+1}[m+j-1-d]_q!a_j$, whereas $\delta_1=0$ contributes
$(-1)^{d-j}[m+j-d]_q!b_j$.
Thus the coefficient of $u_{\alpha,n}$ is
\[
 (-1)^{d-j+1}[m+j-1-d]_q!
        \bigl(a_j-[m+j-d]_qb_j\bigr).
\]
Substituting \eqref{eq:empty_strip_kernel}, the three terms contain,
respectively,
\[
 (-1)^{d-j+1}[S_{j-1}]_{q^{-1}},\qquad
 (-1)^{d-j}[S_j]_{q^{-1}},\qquad
 (-1)^{d-j-1}[S_{j+1}]_{q^{-1}}.
\]
By \eqref{eq:hook_H_definition}, these give the three transforms in
\eqref{eq:empty_hit_deletion}.
If $d<j-1$, then $\mu_1\leq d+1<j$, so no horizontal strip
of size $j$ exists and all three $S$-factors vanish.
No factorial with a negative argument is used.
\end{proof}

\begin{samepage}
\begin{proposition}\label{prop:hbar_delete_q}
Let $\lambda\subseteq\delta_n$ with $b(\lambda)\leq3$,
$a,b,m\geq0$, and $a+2b\leq m$.
For $n>2$ and $\lambda\subseteq(m+1)\times(m+1)$,
\begin{align}
 \sum_{I\in\mathcal I_2(G_\lambda)}q^{w_\lambda(I)}
       \overline H^m_{[a,b],n-2}(\lambda_I;q)
 ={}&q^{n-b-1}\overline H^{m+1}_{[a+1,b],n}(\lambda;q)\nonumber\\*
 &+(q^{m+1}+q^{n-a-b-1})\overline H^{m+1}_{[a,b+1],n}(\lambda;q)\nonumber\\*
 &-[a]_q(q^{n-a-b}+q^{2b+1})
       \overline H^{m+1}_{[a-1,b+1],n}(\lambda;q).
 \label{eq:hbar_delete2_q}
\end{align}
The last term is omitted for $a=0$.  For $n>3$ and
$\lambda\subseteq(m+2)\times(m+2)$,
\begin{equation}\label{eq:hbar_delete3_q}
 \sum_{I\in\mathcal I_3(G_\lambda)}q^{w_\lambda(I)}
       \overline H^m_{[a,b],n-3}(\lambda_I;q)
 =q^{n-1}\overline H^{m+2}_{[a,b+1],n}(\lambda;q).
\end{equation}
\end{proposition}
\end{samepage}

We first derive the corresponding relations for $u$.
\begin{lemma}\label{lem:q_u_vertex_recursion}
Suppose $\lambda\subseteq\delta_n$ and $b(\lambda)\leq3$.
For $n>2$, $x,y\geq0$ and
$2x+3y\leq n-2$, put $d=x+2y$ and $z=n-2-2x-3y$.  Then
\begin{align}
 \sum_{I\in\mathcal I_2(G_\lambda)}q^{w_\lambda(I)}
       u_{[x,y],n-2}(\lambda_I;q)
 ={}&q^{n-y-1}[x+1]_{q^{-1}} u_{[x+1,y],n}(\lambda;q)\nonumber\\*
 &+q^{n-x-y-1}(1-q^{-1})[z+1]_{q^{-1}}[y+1]_{q^{-1}}
       u_{[x-1,y+1],n}(\lambda;q)\nonumber\\*
 &+q^{d+2}(1-q^{-1})[y+1]_{q^{-1}} u_{[x,y+1],n}(\lambda;q).
 \label{eq:q_u_delete2}
\end{align}
When $x=0$, the term containing $u_{[x-1,y+1],n}$ is omitted.
For $n>3$ and $2x+3y\leq n-3$,
\begin{equation}\label{eq:q_u_delete3}
 \sum_{I\in\mathcal I_3(G_\lambda)}q^{w_\lambda(I)}
       u_{[x,y],n-3}(\lambda_I;q)
 =q^{n-1}[y+1]_{q^{-1}} u_{[x,y+1],n}(\lambda;q).
\end{equation}
\end{lemma}

\begin{proof}
For a type $\alpha=[x',y']$ on $n$ vertices, put
$d'=x'+2y'$ and $z'=n-2x'-3y'$.
For the corresponding partition $\mu(\alpha)$,
\eqref{eq:general_HL_normalization} gives
\[
 (c_1,c_2,c_3)=(x'+y'+z',x'+y',y').
\]
In \eqref{eq:general_strip_weight}, choose two of these columns
for $j=2$ and all three for $j=3$.  For types $\gamma$ on
$n-j$ vertices, the resulting coefficients are
\begin{equation*}
\begin{array}{c|c|c}
 j&\gamma&c^{(j)}_{\alpha,\gamma}\\\hline
 2&[x'-1,y']&q^{n-y'-1}[x']_{q^{-1}}\\
 2&[x'+1,y'-1]
   &q^{n-x'-y'-1}(1-q^{-1})[z']_{q^{-1}}[y']_{q^{-1}}\\
 2&[x',y'-1]&q^{d'}(1-q^{-1})[y']_{q^{-1}}\\
 3&[x',y'-1]&q^{n-1}[y']_{q^{-1}}.
\end{array}
\end{equation*}
Rows that do not give a type on $n-j$ vertices are omitted.
The rook counts decrease by $1,1,2,2$, respectively.

For a fixed type $\gamma=[x,y]$ on $n-2$ vertices, the only types
on $n$ vertices that can contribute to \eqref{eq:general_u_deletion}
are
\[
 [x+1,y],\qquad [x-1,y+1],\qquad [x,y+1].
\]
Substituting these values into the first three rows gives
\eqref{eq:q_u_delete2}, with $d=x+2y$ and $z=n-2-2x-3y$.
For a type $\gamma=[x,y]$ on $n-3$ vertices, only
$\alpha=[x,y+1]$ contributes, and the last row gives
\eqref{eq:q_u_delete3}.
\end{proof}

\begin{proof}[Proof of Proposition~\ref{prop:hbar_delete_q}]
Vertex deletion cannot increase the maximum independent-set size,
so $b(\lambda_I)\leq b(\lambda)\leq3$ by
Section~\ref{sec:kly_expansion}.  Put $p=a+2b$.
For $n'=n-2$ or $n-3$, Definition~\ref{def:pal_hit_algebraic} gives
\begin{equation*}
 \overline H^m_{[a,b],n'}
 =\sum_{\substack{x\geq0,\ y\geq b\\2x+3y\leq n'\\p\leq d=x+2y\leq m}}
 (-1)^{d-p}[m-d]_q!
 \Bigl(\prod_{i=0}^{b-1}[y-i]_{q^{-1}}\Bigr)
 \Bigl(\prod_{i=0}^{a-1}[d-2b-i]_{q^{-1}}\Bigr)u_{[x,y],n'}.
\end{equation*}
We substitute Lemma~\ref{lem:q_u_vertex_recursion} and compare
the coefficients of each $u_{[x',y'],n}$.

For three vertices, substitute \eqref{eq:q_u_delete3} and put
$x'=x$, $y'=y+1$, $d'=d+2$.  Then
\begin{align*}
 \Bigl(\prod_{i=0}^{b-1}[y-i]_{q^{-1}}\Bigr)[y+1]_{q^{-1}}
 &=\prod_{i=0}^{b}[y'-i]_{q^{-1}},\\
 \prod_{i=0}^{a-1}[d-2b-i]_{q^{-1}}
 &=\prod_{i=0}^{a-1}[d'-2(b+1)-i]_{q^{-1}},\\
 [m-d]_q!&=[m+2-d']_q!,\\
 (-1)^{d-p}&=(-1)^{d'-a-2(b+1)}.
\end{align*}
The conditions become $y'\geq b+1$, $p+2\leq d'\leq m+2$ and
$2x'+3y'\leq n$, exactly the summation conditions for the transform on the
right of \eqref{eq:hbar_delete3_q}.  This proves that identity.

For two vertices, fix $x',y'\geq0$ with
$2x'+3y'\leq n$.  Write $d'=x'+2y'$ and $z'=n-2x'-3y'$.
For $d'\leq m+1$, both sides have zero coefficient if $y'<b$ or
$d'\leq p$, so assume $y'\geq b$ and $d'\geq p+1$.
Set $s=d'-2b$, $v=y'-b$.
The deleted types are $[x'-1,y']$, $[x'+1,y'-1]$ and $[x',y'-1]$,
with rook counts $d'-1,d'-1,d'-2$.
After removing the common factor $\varepsilon[m+1-d']_q!$,
where $\varepsilon=(-1)^{d'-p}$, their combined coefficient is
\begin{align}
 \kappa={}&-q^{n-y'-1}[x']_{q^{-1}}
 \Bigl(\prod_{i=0}^{b-1}[y'-i]_{q^{-1}}\Bigr)
 \Bigl(\prod_{i=0}^{a-1}[s-1-i]_{q^{-1}}\Bigr)\nonumber\\*
 &-q^{n-x'-y'-1}(1-q^{-1})[z']_{q^{-1}}
 \Bigl(\prod_{i=0}^{b}[y'-i]_{q^{-1}}\Bigr)
 \Bigl(\prod_{i=0}^{a-1}[s-1-i]_{q^{-1}}\Bigr)\nonumber\\*
 &+q^{d'}(1-q^{-1})[m+2-d']_q
 \Bigl(\prod_{i=0}^{b}[y'-i]_{q^{-1}}\Bigr)
 \Bigl(\prod_{i=0}^{a-1}[s-2-i]_{q^{-1}}\Bigr).
 \label{eq:hbar_delete2_coefficient_raw}
\end{align}
Here $[x']_{q^{-1}}$, $[z']_{q^{-1}}$ and the factor
$[y']_{q^{-1}}$ in the last two products remove nonexistent
deleted types.  Use
\begin{align*}
 q^{n-x'-y'-1}(1-q^{-1})[z']_{q^{-1}}
 &=q^{n-x'-y'-1}-q^{d'-1},\\
 q^{d'}(1-q^{-1})[m+2-d']_q&=q^{m+1}-q^{d'-1},\\
 q^{n-y'-1}[x']_{q^{-1}}+q^{n-x'-y'-1}[v]_{q^{-1}}
 &=q^{n-b-1}([s]_{q^{-1}}-[v]_{q^{-1}}).
\end{align*}
The last equality follows from $x'=s-2v$ and
$[x']_{q^{-1}}+q^{-x'}[v]_{q^{-1}}=[s-v]_{q^{-1}}$.

For $a\geq1$, factor
\[
 \Bigl(\prod_{i=0}^{b-1}[y'-i]_{q^{-1}}\Bigr)
 \Bigl(\prod_{i=0}^{a-2}[s-2-i]_{q^{-1}}\Bigr)
\]
from \eqref{eq:hbar_delete2_coefficient_raw}.  Using
\begin{align*}
 [s-1]_{q^{-1}}&=[a]_{q^{-1}}+q^{-a}[s-a-1]_{q^{-1}},\\
 [s-1]_{q^{-1}}-[s-a-1]_{q^{-1}}
 &=q^{a+1-s}[a]_{q^{-1}},
\end{align*}
and $d'-s=2b$, the remaining scalar reduces to
\[
 \begin{aligned}
 &-q^{n-b-1}[s]_{q^{-1}}[s-1]_{q^{-1}}\\
 &\quad+[v]_{q^{-1}}\Bigl(
 (q^{m+1}+q^{n-a-b-1})[s-a-1]_{q^{-1}}
 +[a]_{q^{-1}}(q^{n-b-1}+q^{a+2b})\Bigr).
 \end{aligned}
\]
Multiplying back the explicit products therefore gives
\begin{align}
 \kappa={}&-q^{n-b-1}\overline A_{[x',y'],[a+1,b]}(q^{-1})\nonumber\\*
 &+(q^{m+1}+q^{n-a-b-1})\overline A_{[x',y'],[a,b+1]}(q^{-1})\nonumber\\*
 &+[a]_{q^{-1}}(q^{n-b-1}+q^{a+2b})
       \overline A_{[x',y'],[a-1,b+1]}(q^{-1}).
 \label{eq:hbar_delete2_coefficient_final}
\end{align}
For $a=1$ the second common product is empty; all its factors
otherwise have positive arguments because $s\geq a+1$.
For $a=0$, the products indexed by $a$ in
\eqref{eq:hbar_delete2_coefficient_raw} are empty, and the same
three elementary identities give directly
\[
 \kappa=-q^{n-b-1}\overline A_{[x',y'],[1,b]}(q^{-1})
 +(q^{m+1}+q^{n-b-1})\overline A_{[x',y'],[0,b+1]}(q^{-1}).
\]
The three type sizes in \eqref{eq:hbar_delete2_coefficient_final}
are $p+1,p+2,p+1$, so their transform signs are
$-\varepsilon,\varepsilon,-\varepsilon$.
Restoring $\varepsilon[m+1-d']_q!$ and using
\[
 [a]_{q^{-1}}(q^{n-b-1}+q^{a+2b})
 =[a]_q(q^{n-a-b}+q^{2b+1})
\]
gives \eqref{eq:hbar_delete2_q} for $d'\leq m+1$, with the last
term omitted for $a=0$.

The only remaining count is $d'=m+2$, arising from $[x',y'-1]$.
Its contribution is
\[
 (-1)^{m+2-a-2b}q^{m+2}(1-q^{-1})
 \sum_{\substack{x',y'\geq0\\2x'+3y'\leq n\\x'+2y'=m+2}}
 \overline A_{[x',y'],[a,b+1]}(q^{-1})u_{[x',y'],n}(\lambda;q).
\]
It vanishes because $\lambda\subseteq(m+1)\times(m+1)$ admits
no rook placement of size $m+2$.  This completes the proof of
\eqref{eq:hbar_delete2_q}.
\end{proof}

\subsubsection{Changing the square size}

\begin{lemma}\label{lem:expansion_board_size}
Suppose $b(\lambda)\leq3$, $\lambda\subseteq m\times m$, and
$p=a+2b\leq m$.  Then
\begin{equation}\label{eq:expansion_board_size}
 \overline H^{m+1}_{[a,b],n}(\lambda;q)
 =[m+1-p]_q\overline H^m_{[a,b],n}(\lambda;q)
  +q^{m-p}\overline H^m_{[a+1,b],n}(\lambda;q).
\end{equation}
Types with more than $m$ rooks have zero transform on this board.
\end{lemma}

\begin{proof}
For $\gamma=[x,y]$, write $k=x+2y$.
Definition~\ref{def:pal_hit_algebraic} gives
\[
 \overline A_{\gamma,[a+1,b]}(q^{-1})
 =[k-p]_{q^{-1}}\overline A_{\gamma,[a,b]}(q^{-1}).
\]
For $p\leq k\leq m$,
\begin{align*}
 [m+1-p]_q-q^{m-p}[k-p]_{q^{-1}}
 &=[m+1-p]_q-q^{m-k+1}[k-p]_q\\
 &=[m+1-k]_q.
\end{align*}
Thus the coefficient of $u_{\gamma,n}$ on the right-hand side is
\[
 (-1)^{k-p}\overline A_{\gamma,[a,b]}(q^{-1})[m-k]_q!
 \bigl([m+1-p]_q-q^{m-p}[k-p]_{q^{-1}}\bigr)
 =(-1)^{k-p}\overline A_{\gamma,[a,b]}(q^{-1})[m+1-k]_q!,
\]
which is its coefficient on the left.
\end{proof}

\subsection{Proof of Theorem~\ref{thm:e-expansion}}\label{sec:e_expansion_proof}

We now compare the coefficient recursions of
Section~\ref{sec:elementary_coefficient_recursions} with the
hit-number relations of Section~\ref{sec:expansion_hit_relations}.

\begin{proof}[Proof of Part (1) of Theorem~\ref{thm:e-expansion}]
Let $n\geq3$, $\lambda\subseteq\delta_n$, and
$\lambda\subseteq(n-2)\times(n-2)$.
Proposition~\ref{prop:empty_hit_deletion} applies with
$m=n-j-1$ by the containment hypothesis.  For $2\leq j<n$,
it gives
\begin{equation}\label{eq:hook_empty_deletion_special}
\begin{aligned}
 &\sum_{I\in\mathcal I_j(G_\lambda)}q^{w_\lambda(I)}
       \overline H^{n-j-1}_{0,n-j}(\lambda_I;q)\\
 &\quad=q^{n-2}\Bigl(q\overline H^{n-2}_{[0^{j-2},1],n}(\lambda;q)
       +(1+q)\overline H^{n-2}_{[0^{j-1},1],n}(\lambda;q)
       +\overline H^{n-2}_{[0^j,1],n}(\lambda;q)\Bigr).
\end{aligned}
\end{equation}

To evaluate the coefficients $[e_{n-j}]X_{\lambda_I}$, we use
\begin{equation}\label{eq:hook_endpoints}
 q^{|\lambda|}[e_n]X_\lambda
 =q^{|\lambda|}[n]_q\widetilde h^{n-1}_0(\lambda;q)
 =[n]_q\overline H^{n-1}_{0,n}(\lambda;q),
\end{equation}
valid for every $n\geq1$ and $\lambda\subseteq\delta_n$.
Here $\widetilde h^{n-1}_0$ is the classical $q$-hit number in the
normalization of \cite[Section~4]{AN}.
The first equality follows from \cite[Corollary~7.2]{SW}; the second
follows from Theorem~\ref{thm:bounce3} for the empty ordered type.

Substitute \eqref{eq:hook_endpoints} into
\eqref{eq:hook_coefficient_deletion} and multiply by $q^{|\lambda|}$.
By \eqref{eq:q_deletion_weight},
\[
 q^{|\lambda|}q^{\operatorname{asc}_{G_\lambda}(I)}
 q^{-|\lambda_I|}=q^{w_\lambda(I)}.
\]
For $1\leq k\leq n-3$, \eqref{eq:hook_empty_deletion_special} gives
\begin{align}
 &q^{|\lambda|}\bigl([e_{n-k,1^k}]X_\lambda
                   +[e_{n-k-1,1^{k+1}}]X_\lambda\bigr)\nonumber\\*
 &\qquad=[n-k-1]_q\sum_{I\in\mathcal I_{k+1}(G_\lambda)}q^{w_\lambda(I)}
       \overline H^{n-k-2}_{0,n-k-1}(\lambda_I;q)\nonumber\\*
 &\qquad=q^{n-2}[n-k-1]_q
       \bigl(q\overline H^{n-2}_{[0^{k-1},1],n}(\lambda;q)+(1+q)\overline H^{n-2}_{[0^k,1],n}(\lambda;q)
                           +\overline H^{n-2}_{[0^{k+1},1],n}(\lambda;q)\bigr).
 \label{eq:hook_coefficient_recursion}
\end{align}

At $k=n-2$, use \eqref{eq:hook_coefficient_initial} and
$[e_{1^n}]X_\lambda=0$.  The transforms $\overline H^{n-2}_{[0^{n-2},1],n}(\lambda;q)$ and
$\overline H^{n-2}_{[0^{n-1},1],n}(\lambda;q)$ are zero by the board-size cutoff in their
definitions.  Equations~\eqref{eq:hook_endpoints} and
\eqref{eq:hook_empty_deletion_special}
therefore give the initial value
\[
 q^{|\lambda|}[e_{2,1^{n-2}}]X_\lambda=q^{n-1}\overline H^{n-2}_{[0^{n-3},1],n}(\lambda;q).
\]
Starting from this initial value, subtract the expression already
obtained for $k+1$ from \eqref{eq:hook_coefficient_recursion},
successively for $k=n-3,n-4,\ldots,1$:
\begin{align*}
 &q^{|\lambda|}[e_{n-k,1^k}]X_\lambda\\
 &\quad=q^{n-2}[n-k-1]_q\Bigl(
 q\overline H^{n-2}_{[0^{k-1},1],n}(\lambda;q)
 +(1+q)\overline H^{n-2}_{[0^k,1],n}(\lambda;q)
 +\overline H^{n-2}_{[0^{k+1},1],n}(\lambda;q)\Bigr)\\
 &\qquad\quad-q^{n-2}\Bigl(
 q[n-k-2]_q\overline H^{n-2}_{[0^k,1],n}(\lambda;q)
 +[n-k-1]_q\overline H^{n-2}_{[0^{k+1},1],n}(\lambda;q)\Bigr)\\
 &\quad=q^{n-2}\Bigl(
 q[n-k-1]_q\overline H^{n-2}_{[0^{k-1},1],n}(\lambda;q)
 +[n-k]_q\overline H^{n-2}_{[0^k,1],n}(\lambda;q)\Bigr).
\end{align*}
Division by $q^{|\lambda|}$ proves \eqref{eq:hook_expansion_q}.

For the common center, Theorem~\ref{thm:palindromicity} with
$m=n-2$ gives the center
\[
 \frac{D_{n-2,[0^{j-1},1]}(\lambda)}2
 =\frac12\left(|\lambda|+\binom{n-2}{2}-n+j+1\right)
\]
for $\overline H^{n-2}_{[0^{j-1},1],n}(\lambda;q)$.
The two scalar factors in \eqref{eq:hook_expansion_q} are
palindromic with centers
\[
 \frac{3n-k-4-2|\lambda|}{2},\qquad
 \frac{3n-k-5-2|\lambda|}{2},
\]
respectively.  Adding the center of $\overline H^{n-2}_{[0^{k-1},1],n}(\lambda;q)$ or
$\overline H^{n-2}_{[0^k,1],n}(\lambda;q)$ gives the same center for both summands:
\[
 \frac12\left(2n-3+\binom{n-2}{2}-|\lambda|\right)
 =\frac12\left(\binom n2-|\lambda|\right).\qedhere
\]
\end{proof}

\begin{proof}[Proof of Part (2) of Theorem~\ref{thm:e-expansion}]
Our goal is
\begin{equation}\label{eq:fixed_hit_expansion}
 q^{|\lambda|}[e_{n-r-s,r,s}]X_\lambda
 =\sum_{a,b\geq0}C_{n;r,s}(a,b;q)
                 \overline H^{m}_{[a,b],n}(\lambda;q),
 \qquad m=n-r-1,
\end{equation}
where $C_{n;r,s}(a,b;q)$ is $q^{|\lambda|}$ times the scalar factor
multiplying $\overline H^m_{[a,b],n}(\lambda;q)$ in the stated expansion.
We prove this identity by induction on $n$, first checking the
boundary and the containment of the deleted boards, and then
comparing the elementary-coefficient recursions with the deletion
relations for $\overline H$.
For $s=0$, write $C_{n,r}(a,b;q)=C_{n;r,0}(a,b;q)$.
For $n\geq1$, we have $C_{n,0}(0,0;q)=[n]_q$, and all other
entries are zero.  We set $C_{0,0}(a,b;q)=0$ for all $a,b$.
For $r\geq1$ and $n\geq2r$, we have
\begin{align}
 C_{n,r}(r,0;q)&=q^{r(n-r)}[n-2r]_q,\nonumber\\
 C_{n,r}(0,r;q)&=q^{r(n-r)-\binom{r+1}{2}}[n-r]_q.
 \label{eq:explicit_C_leading}
\end{align}
For $a,b\geq0$ with $p=r-a-b\geq1$ and $c=a+2b-r\geq0$,
we have
\begin{align}
 C_{n,r}(a,b;q)
 ={}&(-1)^p q^{(a+b)(n-r-b)+\binom b2+\binom{p+1}{2}}
 [n-r]_q[n-2r]_q\nonumber\\
 &\times\frac{[n-r-b+p-1]_q!}{[n-r-b]_q!}
 \frac{[r]_q[a+p-1]_q![b-1]_q!}
 {[p]_q![a]_q![p-1]_q![c]_q!}.
 \label{eq:explicit_C_interior}
\end{align}
All remaining entries, including negative coordinates, are zero.
For $n-r-s\geq r\geq s\geq0$, we have
\begin{equation}\label{eq:explicit_C_s_shift}
 C_{n;r,s}(a,b;q)
 =\begin{cases}
 q^{s(n-1)-3\binom s2}C_{n-3s,r-s}(a,b-s;q),&b\geq s,\\
 0,&b<s.
 \end{cases}
\end{equation}

The theorem includes $n-r-s=r$, whereas
\eqref{eq:fixed_three_coefficient} and \eqref{eq:fixed_two_coefficient}
are used when $n-r-s>r$.
We therefore first verify \eqref{eq:fixed_hit_expansion} for
$n-r-s=r\geq1$ by showing that both sides are zero.
Section~\ref{sec:three_part_coefficient_recovery} gives
$[e_{r,r,s}]X_\lambda=0$.
On the right-hand side of \eqref{eq:fixed_hit_expansion},
\eqref{eq:explicit_C_s_shift} and the formulas for $C_{n,r}$ give
\[
 C_{n;r,s}(a,b;q)\ne0
 \quad\Longrightarrow\quad a+2b\geq r+s=m+1.
\]
Thus every term with a nonzero scalar factor has
$\overline H^m_{[a,b],n}(\lambda;q)=0$, so the sum in
\eqref{eq:fixed_hit_expansion} is also zero.

\begin{samepage}
Before using the induction hypothesis, we check that the deleted
boards satisfy its containment and bounce-number conditions.
Since $\lambda\subseteq m\times m$ and $m=n-r-1$, any two vertices in either
$\{1,\ldots,r+1\}$ or $\{n-r,\ldots,n\}$ are adjacent.
An independent set $I$ of size $j$ meets each set in at most one
vertex, so its deletion removes at least $j-1$ row indices and
$j-1$ column indices from the containing square.
Deletion also cannot increase the maximum independent-set size, so
\[
 \lambda_I\subseteq(m-j+1)\times(m-j+1),
 \qquad b(\lambda_I)\leq b(\lambda)\leq3
 \qquad(j=2,3).
\]
The indices and square sizes used in
\eqref{eq:fixed_three_coefficient} and \eqref{eq:fixed_two_coefficient} are
\begin{center}
\renewcommand{\arraystretch}{1.15}
\begin{tabular}{@{}ccc@{}}
Deletion & Indices $(n',r',s')$ & Square size used\\
\hline
Two vertices & $(n-2,r-1,0)$ & $m-1$\\
Three vertices & $(n-3,r-1,s-1)$ & $m-2$\\
Three vertices, first correction & $(n-3,r-2,0)$ & $m-1$\\
Three vertices, second correction & $(n-3,r-1,0)$ & $m-2$
\end{tabular}
\end{center}
The last two rows apply \eqref{eq:fixed_three_coefficient} to
the two corrections in \eqref{eq:fixed_two_coefficient}, respectively.
Each square in the table therefore contains $\lambda_I$.
\end{samepage}

The starting cases $r=s=0$ and $(r,s)=(1,0)$ with $n\geq3$
follow from \eqref{eq:hook_endpoints} and part (1) with $k=1$,
respectively.  For $s\geq1$, we prove
\eqref{eq:fixed_hit_expansion} using the induction hypothesis
on $n-3$ vertices.  Substitute it into
\eqref{eq:fixed_three_coefficient} and multiply by $q^{|\lambda|}$.
Using
\[
 q^{|\lambda|}q^{\operatorname{asc}_{G_\lambda}(I)}
 q^{-|\lambda_I|}=q^{w_\lambda(I)},
\]
equation~\eqref{eq:hbar_delete3_q} gives
\begin{align*}
 &q^{|\lambda|}[e_{n-r-s,r,s}]X_\lambda\\
 &\quad=\sum_{a,b\geq0}C_{n-3;r-1,s-1}(a,b;q)
       \sum_{I\in\mathcal I_3(G_\lambda)}q^{w_\lambda(I)}
       \overline H^{m-2}_{[a,b],n-3}(\lambda_I;q)\\
 &\quad=\sum_{a,b\geq0}q^{n-1}C_{n-3;r-1,s-1}(a,b;q)
       \overline H^m_{[a,b+1],n}(\lambda;q).
\end{align*}
Reindex $b+1$ as $b$.  For $b\geq s$,
\eqref{eq:explicit_C_s_shift} gives
\begin{align*}
 &q^{n-1}C_{n-3;r-1,s-1}(a,b-1;q)\\
 &\quad=q^{n-1+(s-1)(n-4)-3\binom{s-1}{2}}
       C_{n-3s,r-s}(a,b-s;q)\\
 &\quad=q^{s(n-1)-3\binom s2}C_{n-3s,r-s}(a,b-s;q)\\
 &\quad=C_{n;r,s}(a,b;q).
\end{align*}
For $b<s$, both scalar factors are zero.  Thus
\eqref{eq:fixed_hit_expansion} holds for $s\geq1$, including $r=s$.

It remains to prove \eqref{eq:fixed_hit_expansion} for $s=0$ and
$r\geq2$.  Substitute the induction hypothesis into the two-vertex
sum in \eqref{eq:fixed_two_coefficient} and multiply by $q^{|\lambda|}$.
Equation~\eqref{eq:hbar_delete2_q} expresses this sum using hit
numbers with square size $m$.
To compute the two subtracted coefficients in
\eqref{eq:fixed_two_coefficient}, apply \eqref{eq:fixed_three_coefficient}
before using the induction hypothesis on $n-3$ vertices.
Equation~\eqref{eq:hbar_delete3_q} puts
$q^{|\lambda|}[e_{n-r-1,r,1}]X_\lambda$ on size $m$, whereas
$q^{|\lambda|}[e_{n-r,r-1,1}]X_\lambda$ gives size $m+1$.
At $n=2r+1$, $[e_{n-r-1,r,1}]X_\lambda=0$, since its
coefficients after deleting three vertices are
$[e_{r-1,r-1}]X_{\lambda_I}=0$ by the boundary case in
Section~\ref{sec:three_part_coefficient_recovery}.
To combine all terms on square size $m$, apply
\eqref{eq:expansion_board_size} to the size-$m+1$ terms with
$a+2b+2\leq m$:
\[
 \overline H^{m+1}_{[a,b+1],n}
 =[m-a-2b-1]_q\overline H^m_{[a,b+1],n}
  +q^{m-a-2b-2}\overline H^m_{[a+1,b+1],n}.
\]
The remaining task is to check that the scalar factor of each
$\overline H^m_{[a,b],n}$ agrees with $C_{n,r}(a,b;q)$.
For $a+2b\leq m$, this is the following identity:
\begin{align}
 C_{n,r}(a,b;q)
 ={}&q^{n-b-1}C_{n-2,r-1}(a-1,b;q)\nonumber\\
 &+(q^m+q^{n-a-b})C_{n-2,r-1}(a,b-1;q)\nonumber\\
 &-[a+1]_q(q^{n-a-b}+q^{2b-1})C_{n-2,r-1}(a+1,b-1;q)\nonumber\\
 &-q^{n-1}C_{n-3,r-1}(a,b-1;q)\nonumber\\
 &-(1+\mathbf1_{\{r=2\}})q^{n-1}
 \Bigl([m+1-a-2b]_q C_{n-3,r-2}(a,b-1;q)\nonumber\\
 &\hspace{39mm}
       +q^{m-a-2b+1}C_{n-3,r-2}(a-1,b-1;q)\Bigr).
 \label{eq:explicit_C_recursion}
\end{align}
Substituting \eqref{eq:explicit_C_leading} and
\eqref{eq:explicit_C_interior} into \eqref{eq:explicit_C_recursion}
verifies the case $r=2$, including the zero coefficient at $[1,1]$.
For $r\geq3$, the interior terms satisfy the identity after
simplification using $[j]_q=(1-q^j)/(1-q)$ whenever the cancelled
factors are nonzero.
Cases where a cancelled factor is zero and the two coefficients at
$(a,b)=(r,0),(0,r)$ are checked by direct substitution.
When $a+b=r$ with $a,b>0$, the possible nonzero contributions at
$(r-1,1)$ and $(1,r-1)$ cancel; all remaining terms vanish by
the support conditions.
The condition $a+2b\leq m$ ensures the required square-size bounds
for the smaller-graph terms in \eqref{eq:explicit_C_recursion}.
When $n'=2r'$, a nonzero scalar requires at least $r'$ rooks,
whereas its square has size $r'-1$, so the corresponding hit
number is zero.

Thus \eqref{eq:explicit_C_recursion} holds for every required
$(a,b)$, completing the $s=0$ step and the induction for
\eqref{eq:fixed_hit_expansion}.

Having established \eqref{eq:fixed_hit_expansion}, we next show
$C_{n;r,s}(a,b;q)\in\mathbb Z[q]$ and then verify the common
center of the summands in part (2).  For the interior formula,
$[n-r-b+p-1]_q!/[n-r-b]_q!$ is a product of $p-1$ consecutive
$q$-integers, and the remaining quotient satisfies
\begin{align*}
 \frac{[r]_q[a+p-1]_q![b-1]_q!}
      {[p]_q![a]_q![p-1]_q![c]_q!}
 ={}&\begin{bmatrix}a+p\\a\end{bmatrix}_q
       \begin{bmatrix}c+p-1\\c\end{bmatrix}_q\\
 &+q^{a+p}\begin{bmatrix}a+p-1\\a\end{bmatrix}_q
       \begin{bmatrix}c+p\\c\end{bmatrix}_q.
\end{align*}
This follows by putting both terms over the displayed denominator
and using $[a+p]_q+q^{a+p}[c+p]_q=[r]_q$.
The powers of $q$ in both leading and interior formulas are
nonnegative, so $C_{n;r,s}(a,b;q)\in\mathbb Z[q]$.

Finally, we verify the common center
${\frac12(\binom n2-|\lambda|)}$ of the summands in part (2).  Put
\[
 J_{n,r}(a,b)=\binom n2-\binom m2+m(a+2b)
                 -\binom{a+b}{2}-b(a+n-1).
\]
Then
\begin{equation}\label{eq:scalar_palindromicity}
 C_{n;r,s}(a,b;q)
 =q^{J_{n,r}(a,b)}C_{n;r,s}(a,b;q^{-1}).
\end{equation}
For $s=0$, this follows from the displayed products and
\[
 [j]_{q^{-1}}=q^{1-j}[j]_q,\qquad
 [j]_{q^{-1}}!=q^{-\binom j2}[j]_q!.
\]
For the nonzero coefficients $C_{n-3s,r-s}(a,b-s;q)$ in
\eqref{eq:explicit_C_s_shift}, we have
\[
 J_{n,r}(a,b)-J_{n-3s,r-s}(a,b-s)
 =2s(n-1)-6\binom s2.
\]
Since $q^{s(n-1)-3\binom s2}$ has center $s(n-1)-3\binom s2$,
$C_{n;r,s}(a,b;q)$ has center $J_{n,r}(a,b)/2$.

\begin{samepage}
Theorem~\ref{thm:palindromicity} gives the center
\[
 \frac12\left(|\lambda|+\binom m2-m(a+2b)
             +\binom{a+b}{2}+b(a+n-1)\right)
\]
for the hit number.
By \eqref{eq:scalar_palindromicity},
$q^{-|\lambda|}C_{n;r,s}(a,b;q)$ has center
${J_{n,r}(a,b)/2-|\lambda|}$.
Adding these centers gives the common center of all nonzero
summands:
\[
 \frac12\left(\binom n2-|\lambda|\right).\qedhere
\]
\end{samepage}
\end{proof}

\appendix
\section{Proof of Lemma~\ref{lem:uprime}}\label{sec:finite_field}\label{sec:extraction_proof}

The common inputs for the two cases of Lemma~\ref{lem:uprime} are
Gagnon's unipotent realization and the KLY expansion
\eqref{eq:KLY_expansion}.  We derive the matrix counts and
compare elimination with $\operatorname{stat}_{\mathrm{sub}}$ in
Definition~\ref{def:subordered_qrook}, then treat the two families
of ordered types using these calculations.

\subsection{Jordan types, matrix counts, and elimination}\label{sec:finite_field_common}

There is no bounce-number restriction in this subsection.  We use
$u_{\alpha,n}$ from \eqref{eq:u_nfc} and the type--partition
correspondence $\mu(\alpha)$ of Section~\ref{sec:kly_expansion}.
For $d=|\alpha|$, one has $\ell(\mu(\alpha))=n-d$.
A linked rook of length $r$ has $r+1$ vertices, corresponding to the
size of a nilpotent Jordan block.  This correspondence
forgets rook positions.  All matrices are counted in the fixed
standard basis, not up to conjugacy.  The cell $(i,j)$ is in column
$i$ and row $j$ and corresponds to the matrix entry $T_{ji}$.

For $\lambda\subseteq\delta_n$ and a prime power $Q$, let
\[
 \mathcal I_\lambda(\mathbb F_Q)
 =\{T\in\operatorname{Mat}_n(\mathbb F_Q):
       T_{ji}=0\text{ unless }(i,j)\in\lambda\}.
\]
Write $h_j=\lambda_{n+1-j}$, appending zero parts.  The allowed columns
of row $j$ are $1,\ldots,h_j$, where $h_j<j$ and the $h_j$ are weakly
increasing.  These matrices are strictly lower triangular and hence
nilpotent.  Left multiplication by a lower triangular matrix combines
row $j$ only with rows of index at most $j$; right multiplication
combines column $i$ only with columns of index at least $i$.
Both operations preserve this support condition.  In particular,
conjugation by any invertible lower triangular matrix preserves
$\mathcal I_\lambda$.

Put $G=\mathrm{GL}_n(\mathbb F_Q)$ and
$U_\lambda=I+\mathcal I_\lambda(\mathbb F_Q)^{\mathsf T}$, an upper
unitriangular subgroup of order $Q^{|\lambda|}$.  For $\mu\vdash n$,
let $C_\mu\subseteq G$ be the unipotent conjugacy class with Jordan
block sizes $\mu$, and let $\delta_\mu$ be its indicator function:
$\delta_\mu(g)=1$ for $g\in C_\mu$ and $0$ otherwise.  The nilpotent
matrix $T$ and the unipotent matrix $I+T^{\mathsf T}$ have the same
Jordan block sizes.  Write
\[
 n(\mu)=\sum_i\binom{\mu_i'}2,\qquad
 V_\mu(t)=\prod_{r\geq1}[m_r(\mu)]_t!,
\]
where $m_r(\mu)$ is the multiplicity of the part $r$.

\begin{theorem}[Gagnon {\cite[Theorem~3.1 and (3.4)]{Gagnon2024}}]
\label{thm:finite_field_Gagnon}
Let $\Phi$ be the linear isomorphism from complex class functions on $G$
supported on unipotent elements to symmetric functions of degree $n$
specified by
\[
 \Phi(\delta_\mu)=Q^{-n(\mu)}P_\mu(\mathbf x;Q^{-1}).
\]
Then
\begin{equation}\label{eq:hook_Gagnon}
 \Phi\left(\operatorname{Ind}_{U_\lambda}^{G}\mathbf1\right)
 =(Q-1)^nX_\lambda(\mathbf x;Q).
\end{equation}
\end{theorem}

We use this theorem as an input.  The induced character is the
permutation character on $G/U_\lambda$: its value at $g$ counts the
cosets fixed by $g$.  Consequently, its expansion in the indicators
$\delta_\mu$ records its values on the individual unipotent classes.
This explains why taking a Hall--Littlewood coefficient in
\eqref{eq:hook_Gagnon} determines a Jordan-type count.

We combine \eqref{eq:hook_Gagnon} with the KLY expansion
\eqref{eq:KLY_expansion} in the next lemma.

\begin{lemma}[Jordan-type enumeration]\label{lem:hook_matrix_count}
For $\mu=\mu(\alpha)$ and $d=|\alpha|$, one has
\begin{equation}\label{eq:hook_matrix_count}
 \#\{T\in\mathcal I_\lambda(\mathbb F_Q):
                 \operatorname{JType}(T)=\mu\}
 =(Q-1)^d u_{\alpha,n}(\lambda;Q).
\end{equation}
\end{lemma}

\begin{proof}
Let $c_\mu$ denote the count on the left and put $\eta=n(\mu)$.
For $g_\mu\in C_\mu$, write
$z_\mu(Q)=|C_G(g_\mu)|$.  The induced-character formula gives
\begin{align}
 \left(\operatorname{Ind}_{U_\lambda}^G\mathbf1\right)(g_\mu)
 &=\frac{\#\{x\in G:x^{-1}g_\mu x\in U_\lambda\}}{|U_\lambda|}
 \nonumber\\
 &=\frac{z_\mu(Q)c_\mu}{Q^{|\lambda|}}.
 \label{eq:finite_field_induced_count}
\end{align}
Indeed, each element of $C_\mu\cap U_\lambda$ has exactly $z_\mu(Q)$
conjugating elements, and $T\mapsto I+T^{\mathsf T}$ identifies this
intersection with the matrices counted by $c_\mu$.

On the other hand, comparing the coefficient of
$P_\mu(\mathbf x;Q^{-1})$ in \eqref{eq:hook_Gagnon} using
\eqref{eq:KLY_expansion} and
$X_\lambda(\mathbf x;Q)=Q^{\binom n2-|\lambda|}
X_\lambda(\mathbf x;Q^{-1})$ gives
\[
 Q^{-\eta}\left(\operatorname{Ind}_{U_\lambda}^G\mathbf1\right)(g_\mu)
 =(Q-1)^nQ^\eta V_\mu(Q^{-1})r_{\alpha,n}(\lambda;Q^{-1}).
\]
The centralizer order is
\begin{align*}
 z_\mu(Q)
 &=Q^{n+2\eta}\prod_{r\geq1}\prod_{s=1}^{m_r(\mu)}(1-Q^{-s})\\
 &=Q^{d+2\eta}(Q-1)^{n-d}V_\mu(Q^{-1}).
\end{align*}
For completeness, regard the underlying vector space as the
$\mathbb F_Q[x]$-module
$\bigoplus_r(\mathbb F_Q[x]/(x^r))^{m_r(\mu)}$.
Its endomorphism algebra has dimension
$\sum_i(\mu_i')^2=n+2\eta$, and its quotient by the Jacobson radical
is $\prod_r\operatorname{Mat}_{m_r(\mu)}(\mathbb F_Q)$.
An endomorphism is invertible exactly when its image in this quotient
is invertible; using
$|\mathrm{GL}_s(\mathbb F_Q)|=Q^{s^2}\prod_{i=1}^s(1-Q^{-i})$
gives the first equality.  The second uses
$\sum_r m_r(\mu)=n-d$ and
$1-Q^{-s}=Q^{-1}(Q-1)[s]_{Q^{-1}}$.
Substitution into \eqref{eq:finite_field_induced_count} now yields
\[
 c_\mu=(Q-1)^dQ^{|\lambda|-d}r_{\alpha,n}(\lambda;Q^{-1}),
\]
which is \eqref{eq:hook_matrix_count}.
\end{proof}

\begin{lemma}[Ferrers-board rank enumeration {\cite{Haglund_1998}}]
\label{lem:finite_field_rank}
Let $B$ be a Ferrers board in a rectangle.  Use $\rho_d(B;q)$ from
\eqref{eq:dual_rook_polynomial}, whose statistic counts unoccupied
cells having a rook below them in the same column or to their left
in the same row.  Then
\begin{equation}\label{eq:hook_ordinary_rank}
 \#\{M:\operatorname{supp}(M)\subseteq B,\ \operatorname{rank}M=d\}
 =(Q-1)^d\rho_d(B;Q).
\end{equation}
\end{lemma}

This is the usual rank enumeration in the dual rook normalization;
the attack directions in the definition of $\rho_d$ fix its convention.
We set $\rho_0(B;q)=1$ and $\rho_d(B;q)=0$ when no rook placement of size $d$
exists.  Empty rows and columns may be retained.

\begin{corollary}\label{cor:finite_field_rank_sum}
For every $\lambda\subseteq\delta_n$ and $d\geq0$,
\begin{equation}\label{eq:rank_sum_u}
 \sum_{|\alpha|=d}u_{\alpha,n}(\lambda;q)=\rho_d(\lambda;q).
\end{equation}
\end{corollary}

\begin{proof}
Sum \eqref{eq:hook_matrix_count} over the types $\alpha$ with $|\alpha|=d$.
The resulting count is the left-hand side of
\eqref{eq:hook_ordinary_rank} with $B=\lambda$.  Cancelling
$(Q-1)^d$ proves \eqref{eq:rank_sum_u} at every prime power $Q$,
and hence as a polynomial identity.
\end{proof}

For a nonzero vector $w$, let
$\ell(w)=\min\{i:w_i\ne0\}$ denote its leading coordinate index.
If $T^jv\ne0$, strict lower triangularity implies
\[
 a_s:=\ell(T^sv),\qquad a_0<a_1<\cdots<a_j.
\]
Moreover, $(a_{s-1},a_s)\in\lambda$: a nonzero summand in coordinate
$a_s$ of $T(T^{s-1}v)$ uses an allowed column at least $a_{s-1}$,
and the row contains every smaller column.  Thus these indices specify
a length-$j$ linked rook.  All vectors satisfying $T^jv\ne0$ are
counted; no particular Jordan basis or distinguished choice of $v$
is made.  In particular, one matrix may give different linked rooks
for different $v$.

\begin{lemma}[Elimination and the cell statistic]
\label{lem:finite_field_elimination}
\leavevmode
\begin{enumerate}
\item Let $j\geq1$ and
$R=\{(a_0,a_1),\ldots,(a_{j-1},a_j)\}\subseteq\lambda$.
Delete rows $a_1,\ldots,a_j$ and columns $a_0,\ldots,a_{j-1}$,
retaining their order, to obtain the Ferrers board $B_R$.  Put
\begin{equation}\label{eq:hook_marked_A}
 A_\lambda(R)=\sum_{s=1}^j(n-a_s)+(h_{a_1}-a_0)
                    +\sum_{s=2}^j(h_{a_s}-s).
\end{equation}
The number of pairs $(T,v)$ with $T\in\mathcal I_\lambda(\mathbb F_Q)$,
$\operatorname{rank}T=d$, and $\ell(T^sv)=a_s$ for $0\leq s\leq j$ is
\begin{equation}\label{eq:hook_pairs_chain}
 (Q-1)^{d+1}Q^{A_\lambda(R)+n-1}\rho_{d-j}(B_R;Q).
\end{equation}
If $R$ is the ordered linked rook of largest label in a SOLRP, then
$A_\lambda(R)$ is exactly the contribution to
$\operatorname{stat}_{\mathrm{sub}}$ of the unoccupied cells sharing
a row or column with $R$.

\item Let $B$ have $r$ rows and $s$ columns, with row lengths
$h_1\leq\cdots\leq h_r$, and let $c=(i,j)\in B$.  For pairs
$(M,v)$ with $v\in\mathbb F_Q^s$, $\operatorname{supp}(M)\subseteq B$,
$\operatorname{rank}M=d$, $\ell(v)=i$, and $\ell(Mv)=j$, the count is
\begin{equation}\label{eq:finite_field_rect_pair}
 (Q-1)^{d+1}Q^{s-1+A_B(c)}\rho_{d-1}(B_c;Q),
 \qquad A_B(c)=(r-j)+(h_j-i),
\end{equation}
where $B_c$ is obtained by deleting column $i$ and row $j$.
Here $A_B(c)$ counts the cells above $c$ in its column and to its
right in its row, the contribution of a highest-labelled length-$1$
linked rook to $\operatorname{stat}_{\mathrm{sub}}$ in
Definition~\ref{def:subordered_qrook}.
\end{enumerate}
\end{lemma}

\begin{proof}
For (1), write $v_s=T^sv$.  Fixing their leading indices leaves
\[
 (Q-1)^{j+1}Q^{\sum_{s=0}^j(n-a_s)}
\]
choices of the vectors $v_0,\ldots,v_j$: their leading entries are
nonzero, later entries are arbitrary, and earlier entries are zero.
Let $g$ have column $v_s$ in position $a_s$ and column $e_i$ in every
other position.  This is invertible lower triangular.  For this fixed
tuple of vectors, conjugation by $g$ is a bijection on
$\mathcal I_\lambda$ and changes $Tv_{s-1}=v_s$ into
\[
 (g^{-1}Tg)e_{a_{s-1}}=e_{a_s}\qquad(1\leq s\leq j).
\]
The $j$ indicated columns are unit columns.  In row $a_s$, exactly
$s$ of the specified columns are allowed, so the other $h_{a_s}-s$
entries are arbitrary.  Once these rows and columns are deleted,
the remaining matrix is any matrix supported on $B_R$ of rank $d-j$.
Indeed, the unit columns span the deleted row-coordinate space;
subtracting their multiples from the other columns leaves this
remaining matrix.  Lemma~\ref{lem:finite_field_rank} therefore gives
the pair count
\[
 (Q-1)^{d+1}
 Q^{\sum_{s=0}^j(n-a_s)+\sum_{s=1}^j(h_{a_s}-s)}
 \rho_{d-j}(B_R;Q).
\]

We now apply Definition~\ref{def:subordered_qrook} to the cells
sharing a row or column with $R$, accounting for overlaps.
The cells above
the rook in column $a_{s-1}$ number $n-a_s$.  They all lie in
$\lambda$ because row lengths increase upward, and they are
unoccupied by the nonattacking condition.  The columns are distinct,
so their total is $\sum_{s=1}^j(n-a_s)$.  In the row of the rank $1$
rook, $\operatorname{stat}_{\mathrm{sub}}$ counts just the
$h_{a_1}-a_0$ cells to its right.
None is in the preceding column count: later marked columns have
their rooks above this row.  In row $a_s$ for $s\geq2$,
$\operatorname{stat}_{\mathrm{sub}}$ counts every unoccupied cell,
giving $h_{a_s}-1$ cells initially.
Of these, the $s-1$ cells
\[
 (a_0,a_s),(a_1,a_s),\ldots,(a_{s-2},a_s)
\]
were already counted above earlier marked rooks.  This leaves
$h_{a_s}-s$ additional cells.  Adding these disjoint contributions
gives \eqref{eq:hook_marked_A}.  The exponent in the matrix count satisfies
\begin{align*}
 \sum_{s=0}^j(n-a_s)+\sum_{s=1}^j(h_{a_s}-s)-A_\lambda(R)
 &=(n-a_0)+(h_{a_1}-1)-(h_{a_1}-a_0)\\
 &=n-1,
\end{align*}
which proves \eqref{eq:hook_pairs_chain}.
When $R$ has the largest label, every cell sharing its row or column
has $n(c)$ equal to that label, regardless of the other rooks.  Thus
the preceding calculation uses precisely the three alternatives in
Definition~\ref{def:subordered_qrook}.

For (2), fix $v$ and $w=Mv$ with leading indices $i,j$.
There are $(Q-1)^2Q^{s-i+r-j}$ choices.  Use independently an
invertible lower triangular change of basis in the domain with
column $i$ equal to $v$, and one in the codomain with column $j$
equal to $w$.  These preserve the Ferrers support and make column
$i$ the unit column $e_j$.  Row $j$ has $h_j-1$ other arbitrary
entries.  Deleting row $j$ and column $i$ leaves any rank-$(d-1)$
matrix on $B_c$.  The exponent before this residual rank count is
\[
 s-i+r-j+h_j-1=(s-1)+(r-j)+(h_j-i).
\]
This proves \eqref{eq:finite_field_rect_pair}.  For a marked rook
of rank $1$, $\operatorname{stat}_{\mathrm{sub}}$ counts precisely
the cells above it and to its right; these sets are disjoint and
have sizes $r-j$ and
$h_j-i$.
\end{proof}

For one marked linked rook $R$ and a residual rook placement $P_0$
on $B_R$, the case $n(c)=0$ in
Definition~\ref{def:subordered_qrook} gives
\begin{equation}\label{eq:finite_field_single_stat}
 \operatorname{stat}_{\mathrm{sub}}(R\sqcup P_0,R)
 =A_\lambda(R)+\operatorname{att}_{B_R}(P_0).
\end{equation}

\subsection{Proof of the extraction lemma}\label{sec:finite_field_extraction}

\begin{proof}[Proof of Lemma~\ref{lem:uprime}]
Fix a prime power $Q$ and put $d=|\beta|+k$.  We count rank-$d$
matrices with ordered vectors by Jordan type and by elimination;
the vector conditions and normalizations are specified in each case.

\medskip
\noindent\textit{Case (1): $\beta=[a,b]$ and $b(\lambda)\leq3$.}
Here $d=a+2b+k$.
The assumption $b(\lambda)\leq3$ implies that $\lambda$ contains no
linked rook of length $3$.  To see this from the bounce construction,
let $0=t_0<t_1<\cdots<t_c=n$ be the bounce indices, where
$c=b(\lambda)$ and $t_{r+1}=n-\lambda'_{t_r+1}$.
If $t_r<i<j\leq t_{r+1}$, then
$n-\lambda'_i\geq t_{r+1}\geq j$, whereas $(i,j)\in\lambda$ requires
$j>n-\lambda'_i$.  Thus successive vertices of a linked rook lie in
strictly increasing bounce intervals, giving length at most $c-1$.
In particular, there are no indices
$i_0<i_1<i_2<i_3$ with all three successive cells in $\lambda$.
The argument below uses only this absence, which is preserved when
vertex indices are deleted.
Thus every $T\in\mathcal I_\lambda(\mathbb F_Q)$ satisfies $T^3=0$:
every summand of an entry of $T^3$ would require these three cells.
We index these matrices by the types
$\alpha=[x,y]$ with $x,y\geq0$ and $2x+3y\leq n$.
For $\operatorname{JType}(T)=\mu(\alpha)$, one has
\[
 \operatorname{rank}T=x+2y=d,\qquad \operatorname{rank}T^2=y.
\]

Put $V=\mathbb F_Q^n$.  Let $\mathcal E^{a,b}_{n,d}(\lambda)$ consist
of tuples
\[
 (T;v_1,\ldots,v_b;w_1,\ldots,w_a)
\]
such that $T\in\mathcal I_\lambda(\mathbb F_Q)$ has rank $d$,
the vectors $T^2v_1,\ldots,T^2v_b$ are linearly independent, and
the classes of $Tw_1,\ldots,Tw_a$ are linearly independent in
$\operatorname{im}T/U$, where
\[
 U=\operatorname{span}\{Tv_i,T^2v_i:1\leq i\leq b\}.
\]
Here $\dim U=2b$: applying $T$ to a relation among these $2b$
vectors first makes the coefficients of the $Tv_i$ vanish, and
then independence of the $T^2v_i$ makes the other coefficients vanish.
The vectors $v_i$ correspond to the length-$2$ linked rooks labelled
$a+i$, and the $w_j$ to the length-$1$ linked rooks labelled $j$.

For fixed $T$ with $\operatorname{rank}T^2=y$, after $i$ independent
images under $T^2$ have been chosen, the inverse image of their span
has $Q^{n-y+i}$ elements.  After $j$ independent classes modulo $U$
have been chosen, the inverse image under $T$ of their span together
with $U$ has $Q^{n-d+2b+j}$ elements.  Consequently the number of
ordered vectors for this fixed $T$ is
\begin{align}
 &\prod_{i=0}^{b-1}(Q^n-Q^{n-y+i})
   \prod_{j=0}^{a-1}(Q^n-Q^{n-d+2b+j})\nonumber\\
 &\qquad=Q^{(a+b)(n-1)}(Q-1)^{a+b}
     \overline A_{[x,y],[a,b]}(Q^{-1}).
 \label{eq:multilink_vector_count}
\end{align}
The equality uses
$Q^n-Q^{n-t}=Q^{n-1}(Q-1)[t]_{Q^{-1}}$ on each factor.
There are no such tuples if $y<b$ or $d-2b<a$.
Define the normalized count
\begin{equation}\label{eq:multilink_normalized_count}
 F^{a,b}_{n,d}(\lambda;Q)
 :=\frac{|\mathcal E^{a,b}_{n,d}(\lambda)|}
 {Q^{(a+b)(n-1)}(Q-1)^{d+a+b}}.
\end{equation}
Lemma~\ref{lem:hook_matrix_count} and
\eqref{eq:multilink_vector_count} give
\begin{equation}\label{eq:multilink_first_count}
 F^{a,b}_{n,d}(\lambda;Q)
 =\sum_{\substack{x+2y=d\\y\geq b}}
 \overline A_{[x,y],[a,b]}(Q^{-1})u_{[x,y],n}(\lambda;Q).
\end{equation}

\medskip
\noindent\textit{Removing the largest-labelled length-$2$ linked rook.}
Suppose $b>0$.  Process $v_b$ first and set
\[
 p_0=\ell(v_b),\qquad p_1=\ell(Tv_b),\qquad
 p_2=\ell(T^2v_b),\qquad
 R=\{(p_0,p_1),(p_1,p_2)\}.
\]
We have $p_0<p_1<p_2$ and $R\subseteq\lambda$.
Row $p_0$ of $\lambda$ is empty: a cell $(i,p_0)$ would extend $R$
to length $3$.  Column $p_2$ is empty for the same reason.
Delete the three vertex indices $p_0,p_1,p_2$ and retain the order of
the other indices, obtaining $\lambda_R\subseteq\delta_{n-3}$.
It still contains no length-$3$ linked rook.  The board $B_R$ of
Lemma~\ref{lem:finite_field_elimination}(1) differs from $\lambda_R$
only by the empty row $p_0$ and empty column $p_2$.

Let $W=\operatorname{span}(v_b,Tv_b,T^2v_b)$.  Since $T^3=0$ and
$T^2v_b\ne0$, these three vectors are independent and $W$ is
$T$-invariant.  We need the precise intersections
\begin{equation}\label{eq:multilink_intersections}
 W\cap\operatorname{im}T=TW,
 \qquad W\cap\operatorname{im}T^2=T^2W.
\end{equation}
To prove the first, write an element of $W\cap\operatorname{im}T$ as
$c_0v_b+c_1Tv_b+c_2T^2v_b$ and apply $T^2$.
It is killed by $T^2$ because it lies in $\operatorname{im}T$, so
$c_0=0$.  The reverse inclusion is immediate.
For the second, an element of $\operatorname{im}T^2$ is killed by
$T$; applying $T$ to the displayed expression gives $c_0=c_1=0$.

Let $S$ be the induced operator on $V/W$.  In the coordinates supplied
by Lemma~\ref{lem:finite_field_elimination}(1), it is the submatrix
on the indices not in $\{p_0,p_1,p_2\}$, supported on $\lambda_R$.
The intersections in \eqref{eq:multilink_intersections} imply
\[
 \operatorname{rank}S=d-2,\qquad
 \operatorname{rank}S^2=y-1.
\]
For fixed $v_b,Tv_b,T^2v_b$, the normalization in that lemma fixes
columns $p_0,p_1$ to $e_{p_1},e_{p_2}$, while column $p_2$ is zero.
Row $p_1$ has $h_{p_1}-1$ further arbitrary entries and row $p_2$
has $h_{p_2}-2$.  Therefore, for each fixed residual matrix $S$,
the choices of $v_b,Tv_b,T^2v_b$ and of these entries number
\[
 (Q-1)^3Q^{A_\lambda(R)+n-1}.
\]

The conditions on the remaining vectors descend exactly to those
defining $\mathcal E^{a,b-1}_{n-3,d-2}(\lambda_R)$.
Indeed, by the second intersection in
\eqref{eq:multilink_intersections}, independence of
$T^2v_1,\ldots,T^2v_{b-1},T^2v_b$ is equivalent to independence of
$S^2\bar v_1,\ldots,S^2\bar v_{b-1}$ in $V/W$.
Also, $TW\subseteq U$ and $U\cap W=TW$, so
\[
 \operatorname{im}T/U\ \cong\
 \operatorname{im}S/
 \operatorname{span}\{S\bar v_i,S^2\bar v_i:1\leq i<b\}.
\]
This proves the equivalence of the conditions on the $w_j$.
Every quotient vector has $Q^3$ lifts.  Changing a lift of a $v_i$
adds to $T^2v_i$ only a multiple of $T^2v_b$ and changes the generators
of $U$ only by vectors already in $TW$; changing a lift of a $w_j$ changes its
image by a vector of $TW$.  Hence all lifts are allowed independently,
giving $Q^{3(a+b-1)}$ choices for the remaining vectors.  We obtain
\begin{equation*}
 |\mathcal E^{a,b}_{n,d}(\lambda)|
 =\sum_R (Q-1)^3Q^{A_\lambda(R)+n-1+3(a+b-1)}
       |\mathcal E^{a,b-1}_{n-3,d-2}(\lambda_R)|.
\end{equation*}
The leading indices at later removals are taken in these successive
quotients; they are not all read simultaneously in the original basis.

Dividing by \eqref{eq:multilink_normalized_count}, the residual
normalization contributes $Q^{(a+b-1)(n-4)}(Q-1)^{d+a+b-3}$.
Thus the exponent of $Q-1$ cancels, and the exponent of $Q$ is
\begin{align*}
 &A_\lambda(R)+(n-1)+3(a+b-1)+(a+b-1)(n-4)-(a+b)(n-1)\\
 &\qquad=A_\lambda(R)+(n-1)+(a+b-1)(n-1)-(a+b)(n-1)\\
 &\qquad=A_\lambda(R).
\end{align*}
Consequently
\begin{equation}\label{eq:multilink_F_recurrence}
 F^{a,b}_{n,d}(\lambda;Q)
 =\sum_R Q^{A_\lambda(R)}
       F^{a,b-1}_{n-3,d-2}(\lambda_R;Q).
\end{equation}

\medskip
\noindent\textit{The recurrence for $u'_{[a,b]+k,n}$.}
For a SOLRP of type $[a,b]+k$, let $R=R_{a+b}$.
No other rook uses any of its three vertices: rows $p_1,p_2$ and
columns $p_0,p_1$ are occupied by $R$, while row $p_0$ and column
$p_2$ are empty in the board.  Deletion of these vertices therefore
gives a SOLRP $(P',\mathcal K')$ of type $[a,b-1]+k$ on $\lambda_R$,
and insertion is unique for each fixed $R$.

Every unoccupied cell sharing a row or column with $R$ has
$n(c)=a+b$, since this is the largest label.  By
Lemma~\ref{lem:finite_field_elimination}(1), these cells contribute
$A_\lambda(R)$, independently of the lower-labelled linked rooks.

For each remaining cell, $R$ shares neither its row nor its column.
The labels of all surviving ordered linked rooks and the ranks
within them are unchanged.  If its label is positive, the same
three alternatives in Definition~\ref{def:subordered_qrook} apply.
If its label is zero, the removed rooks cannot attack it, and the
relations ``below'' and ``to the left'' among surviving cells are
preserved.  Hence, cell by cell,
\begin{equation*}
 \operatorname{stat}_{\mathrm{sub}}(P,\mathcal K)
 =A_\lambda(R)+\operatorname{stat}_{\mathrm{sub}}(P',\mathcal K').
\end{equation*}
It follows that
\begin{equation}\label{eq:multilink_uprime_recurrence}
 u'_{[a,b]+k,n}(\lambda;Q)
 =\sum_R Q^{A_\lambda(R)}u'_{[a,b-1]+k,n-3}(\lambda_R;Q),
\end{equation}
which agrees with \eqref{eq:multilink_F_recurrence}.

\medskip
\noindent\textit{Length-$1$ linked rooks and the initial case.}
It remains to prove the equality when $b=0$, for every $a$.
Deleting one marked row and column need not leave an endomorphism
on the same vertex set.  We therefore use rectangular matrices.
For a Ferrers board $B$ with $r$ rows and $s$ columns, let
$\mathcal D^a_d(B)$ consist of
\[
 (M;w_1,\ldots,w_a),\qquad
 \operatorname{supp}(M)\subseteq B,\quad \operatorname{rank}M=d,
\]
where the $Mw_i$ are independent, and put
\[
 G^a_d(B;Q)=\frac{|\mathcal D^a_d(B)|}
                 {Q^{a(s-1)}(Q-1)^{d+a}}.
\]
When $a>0$, process $w_a$ first, with
$i=\ell(w_a)$, $j=\ell(Mw_a)$, and $c=(i,j)$.
Lemma~\ref{lem:finite_field_elimination}(2) supplies the vector-pair
factor and the arbitrary row entries.  The remaining matrix acts
from $\mathbb F_Q^s/\langle w_a\rangle$ to
$\mathbb F_Q^r/\langle Mw_a\rangle$ and has rank $d-1$.
The other images are independent modulo $\langle Mw_a\rangle$
exactly when all $a$ original images are independent.
Each of the $a-1$ remaining domain vectors has $Q$ lifts; all are
allowed because their images change only by multiples of $Mw_a$.
Thus
\[
 |\mathcal D^a_d(B)|
 =\sum_{c\in B}(Q-1)^2Q^{s-1+A_B(c)+a-1}
          |\mathcal D^{a-1}_{d-1}(B_c)|.
\]
The residual board has $s-1$ columns.  The exponents after
normalization are
\[
 \begin{aligned}
 &(s-1)+A_B(c)+(a-1)+(a-1)(s-2)-a(s-1)=A_B(c),\\
 &2+(d-1)+(a-1)-(d+a)=0
 \quad\text{for the exponent of }Q-1.
 \end{aligned}
\]
Therefore
\begin{equation}\label{eq:multilink_rect_recurrence}
 G^a_d(B;Q)=\sum_{c\in B}Q^{A_B(c)}G^{a-1}_{d-1}(B_c;Q).
\end{equation}

On the rook side, consider $d$ nonattacking rooks in $B$, of which
$a$ are individually labelled $1,\ldots,a$ and the other $d-a$
are unranked.  Use $\operatorname{stat}_{\mathrm{sub}}$ from
Definition~\ref{def:subordered_qrook}, regarding each labelled rook
as a length-$1$ linked rook.  Its definition applies in a rectangle
without any identification of row and column indices.
For the rook $c$ with largest label, the only counted cells in its
row or column are those above it and those to its right.  Their
number is exactly $A_B(c)$.  For the remaining cells, the conditions
in Definition~\ref{def:subordered_qrook} are unchanged, by the
definition of $n(c)$ and preservation of the row and column orders.
Their generating
function consequently satisfies \eqref{eq:multilink_rect_recurrence}.
At $a=0$ it is $\rho_d(B;Q)$, and
Lemma~\ref{lem:finite_field_rank} gives $G^0_d(B;Q)=\rho_d(B;Q)$.
Induction on $a$ proves equality for every such rectangle.
Taking $B=\lambda$ with $n$ rows and $n$ columns gives
\[
 F^{a,0}_{n,d}(\lambda;Q)=u'_{[a]+(d-a),n}(\lambda;Q).
\]
Now induction on $b$, using
\eqref{eq:multilink_F_recurrence} and
\eqref{eq:multilink_uprime_recurrence}, proves
\[
 F^{a,b}_{n,d}(\lambda;Q)=u'_{[a,b]+k,n}(\lambda;Q).
\]
All recurrences use zero for impossible ranks or numbers of marked
rooks; the empty board with no rooks contributes $1$.
Together with \eqref{eq:multilink_first_count}, this proves
\eqref{eq:uprime_revised} at $q=Q$ in case (1).

\medskip
\noindent\textit{Case (2): $\beta=[0^{j-1},1]$, with no bounce restriction.}
Here $d=j+k$.  Fix a type $\alpha$ with $|\alpha|=d$.
For a matrix $T$ with $\operatorname{JType}(T)=\mu(\alpha)$,
a Jordan block of size $r+1$ contributes
$\max(r+1-j,0)$ to the rank of the $j$th power.  Consequently
$\operatorname{rank}T^j=S_j(\alpha)$, with $S_j$ defined in
\eqref{eq:hook_S}.  Count
\[
 \mathcal E_{j,d}
 =\{(T,v):T\in\mathcal I_\lambda(\mathbb F_Q),\
      \operatorname{rank}T=d,\ v\in\mathbb F_Q^n,\ T^jv\ne0\}.
\]
For fixed $T$ with $\operatorname{JType}(T)=\mu(\alpha)$, the kernel of $T^j$ has dimension
$n-S_j(\alpha)$, so
\[
 \#\{v:T^jv\ne0\}
 =Q^n-Q^{n-S_j(\alpha)}
 =Q^{n-1}(Q-1)[S_j(\alpha)]_{Q^{-1}}.
\]
There is no condition $T^{j+1}v=0$: the marked linked rook need not
be maximal in the underlying placement.  By
Lemma~\ref{lem:hook_matrix_count},
\begin{equation}\label{eq:hook_pairs_Jordan}
 |\mathcal E_{j,d}|
 =Q^{n-1}(Q-1)^{d+1}
 \sum_{|\alpha|=d}[S_j(\alpha)]_{Q^{-1}}u_{\alpha,n}(\lambda;Q).
\end{equation}
Alternatively, classify the pairs by the leading coordinates of
$v,Tv,\ldots,T^jv$, which specify a length-$j$ linked rook $R$.
Lemma~\ref{lem:finite_field_elimination}(1) gives
\[
 |\mathcal E_{j,d}|
 =Q^{n-1}(Q-1)^{d+1}
   \sum_R Q^{A_\lambda(R)}\rho_{d-j}(B_R;Q).
\]
By \eqref{eq:finite_field_single_stat}, the sum is exactly
$u'_{[0^{j-1},1]+(d-j),n}(\lambda;Q)$: the marked rows and columns
contribute $A_\lambda(R)$ and the unranked rooks contribute the
ordinary attack statistic on $B_R$.  Cancelling the common
normalization and comparing with \eqref{eq:hook_pairs_Jordan} gives
\eqref{eq:uprime_revised} at $q=Q$ in case (2), since
$\overline A_{\alpha,[0^{j-1},1]}(Q^{-1})=[S_j(\alpha)]_{Q^{-1}}$.

In both cases, the two sides of \eqref{eq:uprime_revised} are Laurent
polynomials in $q$.  Their equality at every prime power therefore
proves the identity for indeterminate $q$.
\end{proof}

\newcommand{\etalchar}[1]{$^{#1}$}


\begin{thebibliography}{GMR{\etalchar{+}}25}

\bibitem[AN21]{AN}
Alex Abreu and Antonio Nigro.
\newblock Chromatic symmetric functions from the modular law.
\newblock {\em J. Combin. Theory Ser. A}, 180:Paper No. 105407, 30, 2021.

\bibitem[AP18]{AP}
Per Alexandersson and Greta Panova.
\newblock {LLT} polynomials, chromatic quasisymmetric functions and graphs with
  cycles.
\newblock {\em Discrete Mathematics}, 341(12):3453--3482, 2018.

\bibitem[BC18]{BrosnanChow2018}
Patrick Brosnan and Timothy~Y. Chow.
\newblock Unit interval orders and the dot action on the cohomology of regular
  semisimple {Hessenberg} varieties.
\newblock {\em Adv. Math.}, 329:955--1001, 2018.

\bibitem[BEPS25]{BlasiakEtAl2025Posets}
Jonah Blasiak, Holden Eriksson, Pavlo Pylyavskyy, and Isaiah Siegl.
\newblock Noncommutative {Schur} functions for posets.
\newblock {\em Selecta Math. (N.S.)}, 31:Paper No. 21, 2025.

\bibitem[Dwo98]{Dworkin_1998}
Morris Dworkin.
\newblock An interpretation for {Garsia} and {Remmel}'s $q$-hit numbers.
\newblock {\em Journal of Combinatorial Theory, Series A}, 81(2):149--175,
  February 1998.

\bibitem[Gag24]{Gagnon2024}
Lucas Gagnon.
\newblock A unipotent realization of the chromatic quasisymmetric function.
\newblock {\em Algebra \& Number Theory}, 18:1737--1766, 2024.

\bibitem[GMR{\etalchar{+}}25]{Griffin2025}
Sean~T. Griffin, Anton Mellit, Marino Romero, Kevin Weigl, and Joshua~Jeishing
  Wen.
\newblock {On Macdonald expansions of $q$-chromatic symmetric functions and the
  Stanley-Stembridge Conjecture}.
\newblock {\it Preprint},
  \href{https://arxiv.org/abs/2504.06936}{arXiv:2504.06936}, 2025.

\bibitem[GP16]{GuayPaquet2016Hopf}
Mathieu Guay-Paquet.
\newblock A second proof of the {Shareshian--Wachs} conjecture, by way of a new
  {Hopf} algebra.
\newblock \href{https://arxiv.org/abs/1601.05498}{arXiv:1601.05498}, 2016.

\bibitem[GR86]{Garsia_1986}
A.M Garsia and J.B Remmel.
\newblock {$q$}-counting rook configurations and a formula of {Frobenius}.
\newblock {\em Journal of Combinatorial Theory, Series A}, 41(2):246--275,
  March 1986.

\bibitem[Hag98]{Haglund_1998}
James Haglund.
\newblock {$q$}-rook polynomials and matrices over finite fields.
\newblock {\em Advances in Applied Mathematics}, 20(4):450--487, May 1998.

\bibitem[Hik24]{Hikita:2024aa}
Tatsuyuki Hikita.
\newblock A proof of the {Stanley--Stembridge} conjecture.
\newblock \href{https://arxiv.org/abs/2410.12758}{arXiv:2410.12758}, 2024.

\bibitem[Hwa23]{Hwang2023}
Byung-Hak Hwang.
\newblock Noncommutative symmetric functions and skewing operators.
\newblock arXiv:2305.08132, 2023.

\bibitem[Hwa24]{Hwang2024PSymmetric}
Byung-Hak Hwang.
\newblock Chromatic quasisymmetric functions and noncommutative {$P$}-symmetric
  functions.
\newblock {\em Trans. Amer. Math. Soc.}, 377(4):2855--2896, 2024.

\bibitem[KLY25]{Kim:2025aa}
Jang~Soo Kim, Seung~Jin Lee, and Meesue Yoo.
\newblock {Hall--Littlewood} expansions of chromatic quasisymmetric functions
  using linked rook placements.
\newblock \href{https://arxiv.org/abs/2506.23082}{arXiv:2506.23082}, 2025.

\bibitem[Lee21]{LeeSJ}
Seung~Jin Lee.
\newblock Linear relations on {LLT} polynomials and their k-{S}chur positivity
  for {$k=2$}.
\newblock {\em J. Algebraic Combin.}, 53(4):973--990, 2021.

\bibitem[Mac95]{Macdonald1995}
I.~G. Macdonald.
\newblock {\em Symmetric Functions and Hall Polynomials}.
\newblock Oxford University Press, 2 edition, 1995.

\bibitem[{Ope}26]{OpenAI2026ElementaryPositivity}
{OpenAI}.
\newblock {Elementary positivity of chromatic quasisymmetric functions}.
\newblock
  \href{https://github.com/openai/math/blob/main/preprints/Elementary-Positivity-of-Chromatic-Quasisymmetric-Functions-September-24-2026/paper.pdf}{OpenAI
  Math Release preprint}, 2026.
\newblock September 24, 2026.

\bibitem[SS93]{SS}
R.~P. Stanley and J.~R. Stembridge.
\newblock On immanants of {J}acobi-{T}rudi matrices and permutations with
  restricted position.
\newblock {\em J. Combin. Theory Ser. A}, 62(2):261--279, 1993.

\bibitem[Sta89]{Stanley1989Lefschetz}
Richard~P. Stanley.
\newblock Log-concave and unimodal sequences in algebra, combinatorics, and
  geometry.
\newblock {\em Ann. New York Acad. Sci.}, 576(1):500--535, 1989.

\bibitem[Sta95]{S1}
R.~P. Stanley.
\newblock A symmetric function generalization of the chromatic polynomial of a
  graph.
\newblock {\em Adv. Math.}, 111(1):166--194, 1995.

\bibitem[SW16]{SW}
John Shareshian and Michelle~L. Wachs.
\newblock Chromatic quasisymmetric functions.
\newblock {\em Adv. Math.}, 295:497--551, 2016.

\bibitem[Wan26]{Wang2026InverseKostka}
Shiyun Wang.
\newblock {$e$-positivity of chromatic quasisymmetric functions of bounce
  number three via the inverse Kostka matrix}.
\newblock \href{https://arxiv.org/abs/2210.07567v3}{arXiv:2210.07567v3}, 2026.
\newblock Version 3, September 25, 2026.

\end{thebibliography}
\end{document}